\documentclass[11pt,letterpaper]{article}
\usepackage[utf8]{inputenc}

\usepackage{amsfonts,amsmath,amssymb}
\usepackage{amsthm}
\usepackage{amstext}
\usepackage{graphicx}
\usepackage{mathtools}
\usepackage{enumitem}
\usepackage{float}
\usepackage{array}
\usepackage{latexsym}
\usepackage{hyperref,color,authblk,soul}
\usepackage[normalem]{ulem}
\usepackage{comment}
\usepackage{cancel}
\usepackage[left=2.5cm,right=2.5cm,top=2.5cm,bottom=2.5cm]{geometry}
\usepackage[dvipsnames]{xcolor}
\usepackage{tikz}

\usepackage{pgfplots}
\pgfplotsset{compat=newest}
\usepackage[T1]{fontenc} 
\usepackage[utf8]{inputenc} 
\usepackage{scrextend}
\usepackage{multicol} 
\usetikzlibrary{arrows.meta,calc,patterns,patterns.meta}
\usepackage{float}

\graphicspath{{images/}}
\usepackage{hyperref} 
\usepackage{colortbl}
\usepackage{booktabs}

\newcommand{\R}{\mathbb{R}}

\newcommand{\conv}{\operatorname{conv}}

\newcommand{\dist}{\operatorname{dist}}

\definecolor{nuevo}{rgb}{0.0,0.5,0.5}

\theoremstyle{plain}
\newtheorem{theorem}{Theorem}[section]
\newtheorem{lemma}[theorem]{Lemma}
\newtheorem{corollary}[theorem]{Corollary}
\newtheorem{proposition}[theorem]{Proposition}

\theoremstyle{definition}
\newtheorem{definition}[theorem]{Definition}

\theoremstyle{remark}

\definecolor{morado}{rgb}{0.45, 0.31, 0.59}
\definecolor{verdeclaro}{rgb}{0.53, 0.66, 0.42}
\definecolor{verdementa}{rgb}{0.59, 0.78, 0.64}
\definecolor{azulobscuro}{rgb}{0.0, 0.45, 0.73}
\definecolor{lavanda}{rgb}{0.84, 0.79, 0.87}
\definecolor{lila}{rgb}{0.78, 0.64, 0.78}
\definecolor{oro}{rgb}{1.0, 0.75, 0.0}
\definecolor{coral}{rgb}{1.0, 0.44, 0.37}
\definecolor{moradobrillante}{rgb}{0.82, 0.62, 0.91}
\definecolor{verdebosque}{rgb}{0.0, 0.42, 0.24}
\definecolor{azulcielo}{rgb}{0.45, 0.66, 0.76}

\colorlet{partA}{azulobscuro}
\colorlet{partB}{coral}
\colorlet{partC}{verdebosque}
\colorlet{partD}{oro!80!black}
\colorlet{partE}{morado}
\tikzset{
	figstyle/.style={line cap=round, line join=round, font=\footnotesize},
	figdot/.style={circle, fill=black, draw=none, inner sep=0pt, minimum size=3.6pt},
	figseg/.style={line width=1.2pt},
	fighull/.style={line width=0.8pt},
	figaux/.style={black!45, densely dashed, line width=0.5pt},
	figedge/.style={black!50, line width=0.6pt},
	figvertex/.style={draw=black!25, fill=white, rounded corners=2pt, line width=0.4pt},
}

\PassOptionsToPackage{table}{xcolor}
\begin{document}

\title{On $k$-Crossing-Free Partition Graphs}
	
\author{Sergio Gerardo Gómez-Galicia \thanks{{\tt sgomez@math.cinvestav.mx}}}
\affil{Departamento de Matemáticas, CINVESTAV, México}
   
\author{Gerardo L. Maldonado\thanks{{\tt gmaldonado@im.unam.mx}}}
    
\author{Deborah Oliveros\thanks{{\tt doliveros@im.unam.mx}}}
\affil{Instituto de Matem\'aticas, UNAM, México}
    
\author{Antonio J. Torres \thanks{{\tt atorres-hernandez@csub.edu}}}
\affil{California State University, Bakersfield, USA}
	\maketitle

	\begin{abstract}
		\noindent In 2025, the $k$-Tverberg partition graph was introduced to study the space of partitions of a set $S$ of $n$ points into $k$ nonempty parts whose convex hulls share a common point. In this paper, we introduce and study an analogous graph, the crossing-free $k$-partition graph $G_k(S)$, whose vertices are partitions of $S$ into $k$ nonempty parts with pairwise disjoint convex hulls. Two partitions are adjacent if one can be obtained from the other by moving a single point from one part to another. We investigate the connectivity of these graphs, establish upper bounds on their diameter, and construct an infinite family of examples containing isolated vertices for every dimension $d\geq 3$ and every integer $k\geq 6$.

	\end{abstract}
	
	
	\section{Introduction}\label{sect_intr}

Generally speaking, a configuration graph encodes the space of admissible configurations of a mathematical system, together with the elementary transformations between them. In discrete geometry and combinatorics, configuration graphs are closely related to reconfiguration graphs, transformation graphs, flip graphs, and partition graphs. Each vertex represents an admissible configuration, and two vertices are adjacent if their corresponding configurations differ by an elementary transformation. These graphs provide a natural framework for investigating the interplay between local transformations and the global structure of the configuration space. They have provided valuable insights into the structural properties and computational complexity of various reconfiguration problems, including those involving Latin tableaux, triangulations, spanning trees, and sliding puzzles. See, for instance, \cite{KarpmanRoldan21, HNU99, HHMMN99, AF96, Wil74}.

The notion of a partition graph was formally introduced in \cite{ORST25} as a purely combinatorial graph. For $1< k<n$, the partition graph $G(n,k)$ has as its vertex set the family of all partitions of $[n]:=\{1,2,\dots, n\}$ into $k$ parts. Two distinct partitions $\mathcal P$ and $\mathcal Q$ are adjacent if and only if there exists an element $x\in [n]$ such that $\mathcal P\setminus\{x\}=\mathcal Q\setminus\{x\}$ and both have $k$ parts. Here $\mathcal{P}\setminus \{x\}$ denotes the partition induced by $\mathcal{P}$ on $[n]\setminus\{x\}$. Although some properties of these graphs had previously been studied in the context of bioinformatics \cite{AF99}, \cite{KLB05}, and data mining \cite{Gus02}, their combinatorial structure is of independent interest.

Partition graphs provide a natural framework for studying partitions of finite point sets whose convex hulls satisfy prescribed geometric intersection properties. Of particular interest are those arising in connection with Radon’s theorem, Tverberg’s theorem, intersection graphs, and nerves of families of convex sets.

One of the central results in combinatorial geometry is Tverberg’s theorem, which states that any finite set $S\subset\mathbb{R}^d$ with 
at least ${T_v}(d,k):=(d+1)(k-1)+1$ points can be partitioned into $k$ nonempty parts whose convex hulls have a point in common. The number $T_v(d,k)$ is known as the Tverberg number, and the case $k=2$ corresponds to Radon’s theorem.

Inspired by this theorem, the authors of \cite{ORST25} investigated structural properties of the space of Tverberg partitions of a finite point set $S\subset\mathbb{R}^d$, including the case where the cardinality of $S$ exceeds the Tverberg number. To this end, they introduced the Tverberg 
$k$-partition graph of $S$, denoted by $G_T[S,k]$, whose vertices are the Tverberg partitions of $S$ into $k$ parts. Two distinct partitions $\mathcal{P}$ and $\mathcal{Q}$ are adjacent if and only if there exists an element $x\in S$ such that the partitions induced by $\mathcal{P}$ and $\mathcal{Q}$ coincide on $S\setminus\{x\}$. Equivalently, two Tverberg partitions are adjacent if one can be obtained from the other by transferring a single point from one part to another. When $k=2$, the resulting graph is called the Radon partition graph of $S$.

Given a simplicial complex $\mathcal{K}$ on $k$ vertices, it is natural to define $G_{\mathcal{K}}(S,k)$ as the induced subgraph of $G(n,k)$ (where $n=|S|$) whose vertices are all partitions $\mathcal{P}=\{P_1,P_2, \dots,P_k\}$ of $S$ into $k$ nonempty parts for which the nerve of the family of their convex hulls satisfies

$$
\mathcal{N}\big(\{\operatorname{conv}(P_i)\}_{i=1}^{k}\big)\cong\mathcal{K}
$$

(see \cite{Oliv26} and the references therein). In particular, when $\mathcal{K}=\Delta^{k-1}$ is the $(k-1)$-dimensional simplex, the graph $G_{\mathcal{K}}(S,k)$ coincides with the Tverberg partition graph $G_T[S,k]$.

In this paper, we focus on the case where the prescribed nerve $\mathcal{K}=\mathcal{N}_k$ is the edgeless graph on $k$ vertices, regarded as a zero-dimensional simplicial complex. A partition $\mathcal{P}=\{P_1,P_2,\dots,P_k\}$ of $S$ with this nerve is called crossing-free. Equivalently, a partition is crossing-free if
\[
\operatorname{conv}(P_i)\cap\operatorname{conv}(P_j)=\emptyset
\quad\text{for all }i\neq j,
\]
that is, if the convex hulls of its parts are pairwise disjoint.

In 1999, Alon and Onn \cite{AO1999} studied the number of crossing-free partitions in arbitrary dimension $d$. They showed that the maximum number of $k$-crossing-free partitions that a set with $n$ points can attain is of order $\Theta(n^{d\binom{k}{2}})$. They also improved their count for some fixed values. Before them, in 1972, Kreweras \cite{Kre72} studied crossing-free partitions of point sets in convex position in the plane, showing that the number of such partitions of a set of $n$ points into $k$ parts is given by the Narayana number $\frac{1}{n}\binom{n}{k}\binom{n}{k-1}$, see \cite{Pet15}. Later, Razen and Welzl \cite{RW13} proved that, among all sets of $n$ points in general position in the plane, those in convex position minimize the number of crossing-free partitions into $k$ parts whenever $k\leq 3$ or $k\geq n-3$. They further conjectured that this holds for every $k$.
\medskip

By establishing a connection with token graphs \cite{MFHUW12}, we obtain a detailed characterization of crossing-free partition graphs in dimension one. More precisely, we show that $G_{\mathcal{N}_k}(S,k)$ is a connected bipartite graph with $\binom{n-1}{k-1}$ vertices, $\binom{n-3}{k-2}(n-2)$ edges, and diameter $(k-1)(n-k)$ (see Corollary \ref{cor:dim1_token}).

In arbitrary dimension, we determine the clique number $\omega(G_{\mathcal{N}_k}(S,k))$ whenever $S$ contains no three collinear points. In the plane, we establish that crossing-free partition graphs are always connected (Theorem \ref{thm:plane_conn}). Moreover, we obtain a quadratic upper bound, $O(n^2)$, on their diameter, which improves to a linear bound, $O(n)$, when the underlying set contains no three collinear points.

On connectivity for arbitrary dimensions, the following theorem is of particular interest.

\noindent {\bf Theorem A. \ref{thm:reduction}} Let $k\geq 2$ be an integer. The graph $G_{\mathcal{N}_k}(S,k)$ is connected for every finite set $S\subset\R^d$ and every $d\geq 1$ if and only if $G_{\mathcal{N}_k}(T,k)$ is connected for every finite set $T\subset\R^{\binom{k}{2}}$.

On the other hand, by constructing suitable crossing-free partitions of point sets in general position, we show that connectivity is not guaranteed in higher dimensions. More precisely, we establish the following result:

\noindent {\bf Theorem B. \ref{cor:gp-all-d}} For every integer $k\geq 6$ and every dimension $d\geq 3$, there exists a finite set $S\subset\R^d$ in general position such that the crossing-free partition graph $G_{\mathcal{N}_k}(S,k)$ contains an isolated vertex.
\medskip

We also introduce radial $k$-partitions as a special class of crossing-free $k$-partitions. A crossing-free partition is called radial if the hyperplanes separating each pair of parts can be chosen to pass through a common point, which we call a radial point. Such partitions arise as a special case of those studied by Hwang and Rothblum \cite{HR11}, who investigated bounds on the number of $k$-partitions for which the separating hyperplanes can be chosen to contain a prescribed set $E$. Radial $k$-partitions correspond to the particular case in which $E=\{p\}$, where $p$ is a radial point.

We show that, when the dimension is sufficiently large relative to $k$, every crossing-free $k$-partition is radial. This allows us to relate the connectivity of general crossing-free partition graphs to that of radial partition graphs. In particular, the constructions in Theorem B yield examples of disconnected radial $k$-partition graphs in sufficiently high dimensions.

In contrast, although Theorem B establishes the existence of crossing-free $k$-partition graphs with isolated vertices in dimension three, we prove that radial $k$-partition graphs with a fixed radial point are always connected in this dimension for generic radial points. Moreover, connectivity is preserved when we consider the graph of all radial $k$-partitions.

\medskip

The structure of this paper is organized as follows.

\medskip

In Section \ref{section:crossing_free}, we introduce the basic definitions and concepts used throughout the paper, establish our results in dimension one, and provide tight bounds on the clique number in arbitrary dimensions.

In Section \ref{section:dim2}, we focus on the connectivity of crossing-free partition graphs in the plane. As a consequence, we derive upper bounds on their diameter. We also show how connectivity in the planar case can be used to establish Theorem A.

In Section \ref{sec:immovable}, we prove Theorem B by developing a construction of immovable partitions and extending it to higher dimensions. We also present an algorithm for identifying immovable points.

In Section \ref{sec:radial}, we investigate the relationship between the connectivity of crossing-free and radial partition graphs. Then we focus in connectivity for dimension three. We establish that radial $k$-partition graphs with a fixed generic radial point are always connected. Also, we show that the graph containing all radial partitions for a fixed set is always connected. 

Finally, in Section \ref{Sec_6}, we present our conclusions and pose several open questions for future research.

In the appendix, we investigate crossing-free partition graphs of planar point sets in convex position. In particular, we obtain an improved upper bound on their diameter.

	\section{Crossing-Free Partition Graphs}\label{section:crossing_free}

    Let $S$ be a finite set with $n$ elements. A partition $\mathcal{P} = \{P_1, \dots, P_k\}$ of $S$ is a collection of nonempty, pairwise disjoint subsets of $S$ whose union is all of $S$. We define the \emph{partition graph} $G(n,k)$ as the graph whose vertices are the partitions of $S$ into $k$ parts, and two partitions $\mathcal{P}$ and $\mathcal{Q}$ are adjacent if and only if there is an element $x\in S$, with $\mathcal{P}-x = \mathcal{Q}-x$. Notice that the edge condition is equivalent to saying that $\mathcal{Q}$ can be obtained from $\mathcal{P}$ by moving $x$ to another part. Also, $G(n,k)$ only depends on the size of $S$.
    
	Let $d$ be a positive integer and let $S \subset \R^{d}$ be a finite set.  A partition is called \emph{crossing-free} if $\conv(P_i) \cap \conv(P_j) = \emptyset$ for all $i \neq j$. When $\mathcal{P}$ consists of exactly $k$ nonempty parts, we specifically call it a \emph{$k$-crossing-free partition}. In this setting we define our object of study.
	
	\begin{definition}\label{def:k_cross_free_graph}
		Let $d$, $k$ and $n$ be positive integers and let $S=\{x_1,\dots,x_n\} \subset \R^{d}$. The \emph{$k$-crossing-free partition graph} $G_k(S):=G_{\mathcal{N}_k}(S,k)$ is the induced subgraph of $G(n, k)$ whose vertex set consists of all the $k$-crossing-free partitions of $S$.
	\end{definition}
	
	For a partition $\mathcal{P}=\{P_1,\dots,P_k\}$ in $V(G_k(S))$ and an element $x\in P_i$, we obtain an adjacent partition $\mathcal{Q}\in V(G_k(S))$ to $\mathcal{P}$ by moving $x$ to a part $P_j$, with $j\neq i$, if and only if
	\[\conv(P_j\cup\{x\}) \cap \conv(P_l\setminus\{x\})=\emptyset,\]
	for all $l\neq j$. In this case we say that $x$ is \emph{movable} in $\mathcal{P}$. If there is no part in which we can add $x$ without generating crossings or if $\{x\}$ is a part, we say that $x$ is \emph{immovable} in $\mathcal{P}$. If all elements of $S$ are immovable in a partition $\mathcal{P}$, we say that it is immovable. In fact, immovable partitions are isolated vertices of $G_k(S)$.
	
	It is worth noting that if $k=n$, then $G_k(S)$ has a single vertex. Similarly, if $k=1$ there is exactly one partition (the whole set $S$) and again $G_k(S)$ has a single vertex. As a consequence, in order to simplify the reading, we assume that $1 < k < n$ throughout.
	
	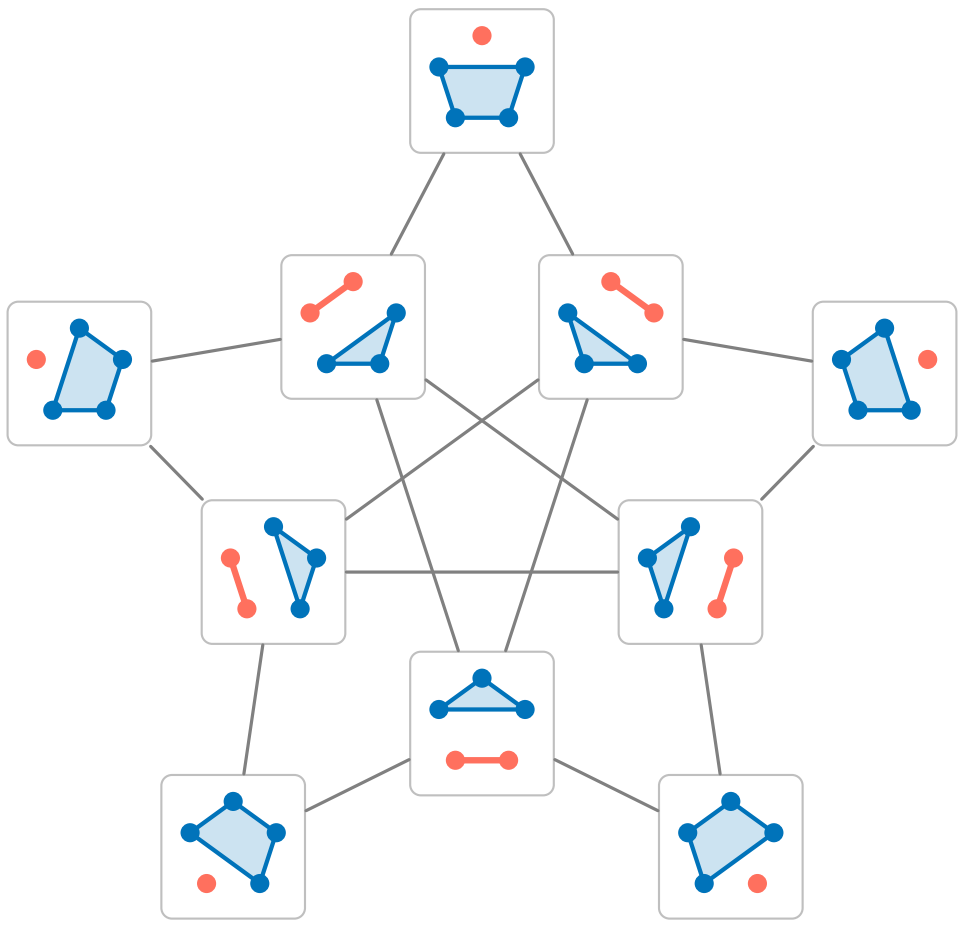
\begin{figure}[H]
		\centering
		\begin{tikzpicture}[figstyle]
			\foreach \i in {0,...,4} {
				\node[figvertex, minimum size=0.95cm] (A\i) at ({90-72*\i}:2.8) {};
				\node[figvertex, minimum size=0.95cm] (B\i) at ({54-72*\i}:1.45) {};
			}
			\foreach \i in {0,...,4} {
				\pgfmathtruncatemacro{\j}{mod(\i+4,5)}
				\pgfmathtruncatemacro{\k}{mod(\i+2,5)}
				\draw[figedge] (A\i) -- (B\i);
				\draw[figedge] (A\i) -- (B\j);
				\draw[figedge] (B\i) -- (B\k);
			}
			\begin{scope}[shift={(A0)}]
				\filldraw[fill=partA!20, draw=partA, fighull] (0.285,0.093) -- (0.176,-0.243) -- (-0.176,-0.243) -- (-0.285,0.093) -- cycle;
				\node[figdot, fill=partA] at (0.285,0.093) {};
				\node[figdot, fill=partA] at (0.176,-0.243) {};
				\node[figdot, fill=partA] at (-0.176,-0.243) {};
				\node[figdot, fill=partA] at (-0.285,0.093) {};
				\node[figdot, fill=partB] at (0,0.3) {};
			\end{scope}
			\begin{scope}[shift={(A1)}]
				\filldraw[fill=partA!20, draw=partA, fighull] (0.176,-0.243) -- (-0.176,-0.243) -- (-0.285,0.093) -- (0,0.3) -- cycle;
				\node[figdot, fill=partA] at (0.176,-0.243) {};
				\node[figdot, fill=partA] at (-0.176,-0.243) {};
				\node[figdot, fill=partA] at (-0.285,0.093) {};
				\node[figdot, fill=partA] at (0,0.3) {};
				\node[figdot, fill=partB] at (0.285,0.093) {};
			\end{scope}
			\begin{scope}[shift={(A2)}]
				\filldraw[fill=partA!20, draw=partA, fighull] (-0.176,-0.243) -- (-0.285,0.093) -- (0,0.3) -- (0.285,0.093) -- cycle;
				\node[figdot, fill=partA] at (-0.176,-0.243) {};
				\node[figdot, fill=partA] at (-0.285,0.093) {};
				\node[figdot, fill=partA] at (0,0.3) {};
				\node[figdot, fill=partA] at (0.285,0.093) {};
				\node[figdot, fill=partB] at (0.176,-0.243) {};
			\end{scope}
			\begin{scope}[shift={(A3)}]
				\filldraw[fill=partA!20, draw=partA, fighull] (-0.285,0.093) -- (0,0.3) -- (0.285,0.093) -- (0.176,-0.243) -- cycle;
				\node[figdot, fill=partA] at (-0.285,0.093) {};
				\node[figdot, fill=partA] at (0,0.3) {};
				\node[figdot, fill=partA] at (0.285,0.093) {};
				\node[figdot, fill=partA] at (0.176,-0.243) {};
				\node[figdot, fill=partB] at (-0.176,-0.243) {};
			\end{scope}
			\begin{scope}[shift={(A4)}]
				\filldraw[fill=partA!20, draw=partA, fighull] (0,0.3) -- (0.285,0.093) -- (0.176,-0.243) -- (-0.176,-0.243) -- cycle;
				\node[figdot, fill=partA] at (0,0.3) {};
				\node[figdot, fill=partA] at (0.285,0.093) {};
				\node[figdot, fill=partA] at (0.176,-0.243) {};
				\node[figdot, fill=partA] at (-0.176,-0.243) {};
				\node[figdot, fill=partB] at (-0.285,0.093) {};
			\end{scope}
			\begin{scope}[shift={(B0)}]
				\filldraw[fill=partA!20, draw=partA, fighull] (0.176,-0.243) -- (-0.176,-0.243) -- (-0.285,0.093) -- cycle;
				\draw[partB, figseg] (0,0.3) -- (0.285,0.093);
				\node[figdot, fill=partA] at (0.176,-0.243) {};
				\node[figdot, fill=partA] at (-0.176,-0.243) {};
				\node[figdot, fill=partA] at (-0.285,0.093) {};
				\node[figdot, fill=partB] at (0,0.3) {};
				\node[figdot, fill=partB] at (0.285,0.093) {};
			\end{scope}
			\begin{scope}[shift={(B1)}]
				\filldraw[fill=partA!20, draw=partA, fighull] (-0.176,-0.243) -- (-0.285,0.093) -- (0,0.3) -- cycle;
				\draw[partB, figseg] (0.285,0.093) -- (0.176,-0.243);
				\node[figdot, fill=partA] at (-0.176,-0.243) {};
				\node[figdot, fill=partA] at (-0.285,0.093) {};
				\node[figdot, fill=partA] at (0,0.3) {};
				\node[figdot, fill=partB] at (0.285,0.093) {};
				\node[figdot, fill=partB] at (0.176,-0.243) {};
			\end{scope}
			\begin{scope}[shift={(B2)}]
				\filldraw[fill=partA!20, draw=partA, fighull] (-0.285,0.093) -- (0,0.3) -- (0.285,0.093) -- cycle;
				\draw[partB, figseg] (0.176,-0.243) -- (-0.176,-0.243);
				\node[figdot, fill=partA] at (-0.285,0.093) {};
				\node[figdot, fill=partA] at (0,0.3) {};
				\node[figdot, fill=partA] at (0.285,0.093) {};
				\node[figdot, fill=partB] at (0.176,-0.243) {};
				\node[figdot, fill=partB] at (-0.176,-0.243) {};
			\end{scope}
			\begin{scope}[shift={(B3)}]
				\filldraw[fill=partA!20, draw=partA, fighull] (0,0.3) -- (0.285,0.093) -- (0.176,-0.243) -- cycle;
				\draw[partB, figseg] (-0.176,-0.243) -- (-0.285,0.093);
				\node[figdot, fill=partA] at (0,0.3) {};
				\node[figdot, fill=partA] at (0.285,0.093) {};
				\node[figdot, fill=partA] at (0.176,-0.243) {};
				\node[figdot, fill=partB] at (-0.176,-0.243) {};
				\node[figdot, fill=partB] at (-0.285,0.093) {};
			\end{scope}
			\begin{scope}[shift={(B4)}]
				\filldraw[fill=partA!20, draw=partA, fighull] (0.285,0.093) -- (0.176,-0.243) -- (-0.176,-0.243) -- cycle;
				\draw[partB, figseg] (-0.285,0.093) -- (0,0.3);
				\node[figdot, fill=partA] at (0.285,0.093) {};
				\node[figdot, fill=partA] at (0.176,-0.243) {};
				\node[figdot, fill=partA] at (-0.176,-0.243) {};
				\node[figdot, fill=partB] at (-0.285,0.093) {};
				\node[figdot, fill=partB] at (0,0.3) {};
			\end{scope}
		\end{tikzpicture}
		\caption{The graph $G_2(S)$ with $S$ the vertices of a regular pentagon in the plane.}
		\label{fig:G2Gamma5}
	\end{figure}
	
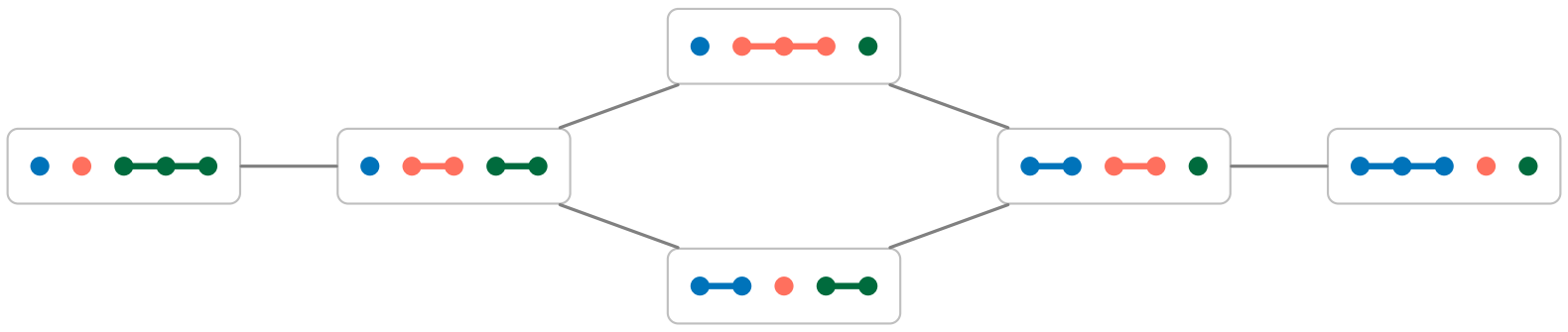
\begin{figure}[h!]
		\centering
		\begin{tikzpicture}[figstyle]
			\foreach \name/\x/\y in {12/0/0, 13/2.2/0, 14/4.4/0.8, 23/4.4/-0.8, 24/6.6/0, 34/8.8/0}
			\node[figvertex, minimum width=1.55cm, minimum height=0.5cm] (v\name) at (\x,\y) {};
			\foreach \u/\v in {12/13, 13/14, 13/23, 14/24, 23/24, 24/34}
			\draw[figedge] (v\u) -- (v\v);
			\begin{scope}[shift={(v12)}]
				\draw[partC, figseg] (0,0) -- (0.56,0);
				\node[figdot, fill=partA] at (-0.56,0) {};
				\node[figdot, fill=partB] at (-0.28,0) {};
				\node[figdot, fill=partC] at (0,0) {};
				\node[figdot, fill=partC] at (0.28,0) {};
				\node[figdot, fill=partC] at (0.56,0) {};
			\end{scope}
			\begin{scope}[shift={(v13)}]
				\draw[partB, figseg] (-0.28,0) -- (0,0);
				\draw[partC, figseg] (0.28,0) -- (0.56,0);
				\node[figdot, fill=partA] at (-0.56,0) {};
				\node[figdot, fill=partB] at (-0.28,0) {};
				\node[figdot, fill=partB] at (0,0) {};
				\node[figdot, fill=partC] at (0.28,0) {};
				\node[figdot, fill=partC] at (0.56,0) {};
			\end{scope}
			\begin{scope}[shift={(v14)}]
				\draw[partB, figseg] (-0.28,0) -- (0.28,0);
				\node[figdot, fill=partA] at (-0.56,0) {};
				\node[figdot, fill=partB] at (-0.28,0) {};
				\node[figdot, fill=partB] at (0,0) {};
				\node[figdot, fill=partB] at (0.28,0) {};
				\node[figdot, fill=partC] at (0.56,0) {};
			\end{scope}
			\begin{scope}[shift={(v23)}]
				\draw[partA, figseg] (-0.56,0) -- (-0.28,0);
				\draw[partC, figseg] (0.28,0) -- (0.56,0);
				\node[figdot, fill=partA] at (-0.56,0) {};
				\node[figdot, fill=partA] at (-0.28,0) {};
				\node[figdot, fill=partB] at (0,0) {};
				\node[figdot, fill=partC] at (0.28,0) {};
				\node[figdot, fill=partC] at (0.56,0) {};
			\end{scope}
			\begin{scope}[shift={(v24)}]
				\draw[partA, figseg] (-0.56,0) -- (-0.28,0);
				\draw[partB, figseg] (0,0) -- (0.28,0);
				\node[figdot, fill=partA] at (-0.56,0) {};
				\node[figdot, fill=partA] at (-0.28,0) {};
				\node[figdot, fill=partB] at (0,0) {};
				\node[figdot, fill=partB] at (0.28,0) {};
				\node[figdot, fill=partC] at (0.56,0) {};
			\end{scope}
			\begin{scope}[shift={(v34)}]
				\draw[partA, figseg] (-0.56,0) -- (0,0);
				\node[figdot, fill=partA] at (-0.56,0) {};
				\node[figdot, fill=partA] at (-0.28,0) {};
				\node[figdot, fill=partA] at (0,0) {};
				\node[figdot, fill=partB] at (0.28,0) {};
				\node[figdot, fill=partC] at (0.56,0) {};
			\end{scope}
		\end{tikzpicture}
		\caption{The $3$-crossing-free partition graph of $5$ points in $\R^{1}$.}
		\label{fig:graphdim1}
	\end{figure}

	In the case $d=1$, all the graphs $G_k(S)$ are well known for any $S\subset \R$. In fact, enumerating the elements of $S = \{x_1,\dots,x_n\}$ such that $x_i < x_j \iff i < j$, we can see that for any nonempty $P\subset S$ its convex hull $\conv(P)$ is a segment $[x_i,x_j]$, with $i\le j$. As a consequence, we can think of a partition $\mathcal{P}\in V(G_k(S))$ as $k$ nonintersecting segments $[x_{i_1},x_{j_1}],\dots,[x_{i_k},x_{j_k}]$ ordered by levels in $\R$ (see Figure \ref{fig:graphdim1}). This is equivalent to visualizing them as $k$ segments separated by numbers $y_1,\dots,y_{k-1}$, such that $x_{j_l} < y_l < x_{i_{l+1}}$. Notice that there are no two separators such that $x_{j_l} < y_l, y_{l'} < x_{i_{l+1}}$.
	
	Now, for any $k$-crossing-free partition $\mathcal{P}$ and a movable point $x\in [x_{i_l},x_{j_l}]$, we have that $x$ must be equal to $x_{i_l}$ or $x_{j_l}$ to not generate crossings after being moved. Moreover, it can only move to an adjacent segment depending on whether it is the lower or the upper endpoint. Assume that $x = x_{i_l}$. After $x$ is moved, the separator $y_{l-1}$ is replaced by another number $x_{i_l} < y'_{l-1} < x_{i_l + 1}$ in the new partition. The case $x = x_{j_l}$ is analogous. 
	
	Therefore, the vertices of $G_k(S)$ are fully determined by the positions of the separators $y_1,\dots,y_{k-1}$ with respect to their corresponding pair of consecutive indices. Also, the edges are obtained by replacing one separator with another on the opposite side for one of their corresponding indices. This is in fact a description of the token graph of a path.
	
	\begin{proposition}\label{prop:dim1_token}
		Let $S\subset\R$ be a set with $n$ points. The graphs $G_k(S)$ and $F_{k-1}(P_{n-1})$ are isomorphic.  
	\end{proposition}
	
	\begin{corollary}\label{cor:dim1_token}
		Let $S\subset\R$ be a set with $n$ points and $1 < k < n$ a positive integer. The graph $G_k(S)$ is a connected bipartite graph on $\binom{n-1}{k-1}$ vertices and $\binom{n-3}{k-2}(n-2)$ edges, and has diameter $(k-1)(n-k)$.  
	\end{corollary}
	
	It is worth noting that in the $1$-dimensional case $k$-crossing-free partition graphs do depend only on the size of $S$, since all their elements are distinct.

\begin{figure}[H]
\centering
\begin{tikzpicture}[figstyle, x=0.0145cm, y=-0.0145cm, scale=.55]
    \draw[black!20, line width=0.4pt] (66.7,120) -- (66.7,580)  (308.4,120) -- (308.4,580)
		(457.5,120) -- (457.5,580)  (641.6,120) -- (641.6,580);
	\filldraw[fill=partA!12, draw=partA, fighull] (-16.2,283.4) -- (-75.8,324.7) -- (18.6,424.4) -- (48.3,368.3) -- cycle;
	\filldraw[fill=partB!12, draw=partB, fighull] (200.4,398.5) -- (115.7,447.2) -- (85.1,472.6) -- (184.9,504.4) -- (279.9,492.3) -- (291.1,467.1) -- cycle;
	\filldraw[fill=partD!12, draw=partD, fighull] (422.8,146.0) -- (325.6,319.4) -- (421.2,419.5) -- cycle;
	\filldraw[fill=partC!12, draw=partC, fighull] (592.3,382.2) -- (502.1,425.7) -- (492.2,486.9) -- (536.8,507.7) -- (606.6,507.7) -- (630.6,492.3) -- cycle;
	\filldraw[fill=partE!12, draw=partE, fighull] (764.5,214.3) -- (663.5,295.3) -- (652.5,472.0) -- (741.7,500.1) -- (783.3,386.3) -- cycle;
	\draw[black!60, line width=0.6pt, -{Stealth[length=5pt]}] (-110,560) -- (830,560)
		node[right, text=black] {$w$};
	\foreach \a/\b/\c in {-75.8/48.3/partA, 85.1/291.1/partB, 325.6/422.8/partD, 492.2/630.6/partC, 652.5/783.3/partE}{
		\draw[\c, figseg] (\a,560) -- (\b,560);
		\node[figdot, fill=\c] at (\a,560) {};
		\node[figdot, fill=\c] at (\b,560) {};
	}
\end{tikzpicture}
\caption{Example of a partition preserved through a linear functional from $\R^2$ to $\R$.}
\label{fig:proj_d_in_1}
\end{figure}
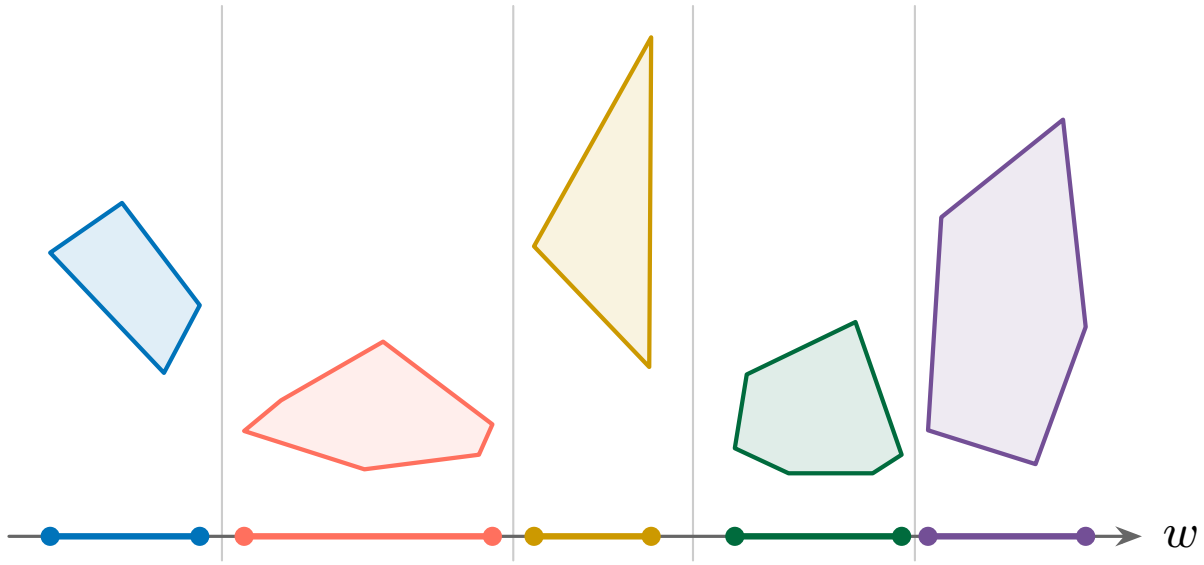

    The $k$-crossing-free partition graphs in dimension $1$ remain present as we increase the dimension. Let $d$ be a positive integer, $S\subset\R^d$ a set with $n$ elements. For a linear functional $w:\R^d\to\R$ such that $w$ is injective on $S$, the image $w(S)$ consists of $n$ distinct points in $\R$. Thus, any partition of $G_k(w(S))$ corresponds to a partition in $G_k(S)$ with separating hyperplanes defined by the levels of $w$. Moreover, edges of $G_k(w(S))$ correspond to edges in $G_k(S)$ and consequently $G_k(S)$ contains a subgraph isomorphic to $G_k(w(S))$, which is a $k$-crossing-free partition graph of a $1$-dimensional set (see Figure \ref{fig:proj_d_in_1}). This is a particular case of the following result relating $k$-crossing-free partition graphs in different dimensions.

	\begin{proposition}\label{prop:projection}
		Let $S \subset \R^d$ be a finite set and $\pi \colon \R^d \to \R^e$ be a linear map injective on $S$. For a partition $\mathcal{Q} = \{Q_1, \dots, Q_k\}$ of $\pi(S)$, let
		\[
		\Phi(\mathcal{Q}) = \{ \pi^{-1}(Q_1) \cap S, \dots, \pi^{-1}(Q_k) \cap S \}.
		\]
		\begin{enumerate}
			\item[(i)] If $\mathcal{Q}$ is a $k$-crossing-free partition, then so is $\Phi(\mathcal{Q})$.
			\item[(ii)] $\Phi$ maps adjacent vertices of $G_k(\pi(S))$ to adjacent vertices of $G_k(S)$.
			\item[(iii)]  If $\pi$ is injective on all of $\R^d$, then $\Phi$ is an isomorphism from $G_k(\pi(S))$ onto $G_k(S)$.
		\end{enumerate}
	\end{proposition}
	
	\begin{proof}
		Recall that $\pi(\conv(X)) = \conv(\pi(X))$ for every $X \subseteq S$, since $\pi$ is linear. If there is $z\in\conv(X)\cap\conv(Y)$, then $\pi(z)\in\conv(\pi(X))\cap\conv(\pi(Y))$, which proves (i). 
		
		Since $\pi$ is injective on $S$, moving one point between two parts of $\mathcal{Q}$ corresponds to	moving its unique preimage in $S$ between the corresponding parts of $\Phi(\mathcal{Q})$, which proves (ii). 
		
		Finally, if $\pi$ is injective on $\R^d$, then $\conv \pi(X) \cap \conv \pi(Y) = \pi(\conv X \cap \conv Y)$. Hence $\mathcal{Q}$ is crossing-free if and only if $\Phi(\mathcal{Q})$ is, and $\Phi$ is a bijection on vertices that preserves adjacency in both directions, which proves (iii).
	\end{proof}
	
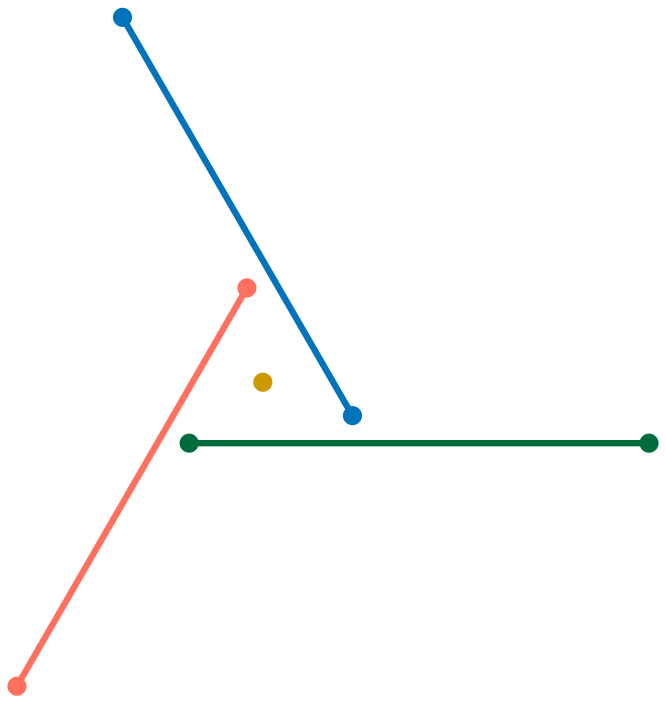
\begin{figure}[H]
\centering
\begin{tikzpicture}[figstyle, scale=.65]
	\foreach \ang/\col in {0/partC, 120/partA, 240/partB}{
		\begin{scope}[rotate=\ang]
			\draw[\col, figseg] (-0.75,-0.62) -- (3.93,-0.62);
			\node[figdot, fill=\col] at (-0.75,-0.62) {};
			\node[figdot, fill=\col] at (3.93,-0.62) {};
		\end{scope}
	}
	\node[figdot, fill=partD] at (0,0) {};
\end{tikzpicture}
\caption{Example of a partition in the plane, for which there is no linear functional preserving it.}
\label{fig:surrounded_plane}
\end{figure}

	Given $S\subset\R^d$, $k$, and $\pi \colon \R^d \to \R^e$ a linear map injective on $S$, when $e<d$ in Proposition \ref{prop:projection}, we can interpret $G_k(\pi(S))$ as a \emph{shadow} subgraph of $G_k(S)$. In fact, for an affine $e$-plane $H$ of $\R^d$, the $k$-crossing-free partitions of $S$ which appear in $G_k(\pi(S))$ are those whose parts do not overlap when projected onto $H$. On the other  hand, even in the plane the graph $G_k(S)$ cannot be fully recovered from its shadow subgraphs. To see this, it is enough to consider a partition $\mathcal{P}$ which has one part surrounded by the others (see Figure \ref{fig:surrounded_plane}).

	It is worth showing that for any set $S=\{s_1,\dots,s_n\}$ and positive integers $e\le d$, we can always construct a linear map $\pi \colon \R^d \to \R^e$ injective on $S$. In fact, for the case $e=1$, we only need to choose $w\in\R^d$ such that $\langle w, s_i\rangle\neq \langle w, s_j\rangle$, for each pair $i\neq j$. This is possible since we only need to avoid a finite set of directions. For the case $e>1$ we proceed by induction. If we have a linearly independent set $W = \{w_1,\dots,w_m\}\subset\R^d$, with $m < e$ and each $\langle w_i, s\rangle$ injective on $S$, then $W$ spans a linear subspace $H_m$ with dimension at most $m$ and therefore has empty interior in $\R^d$. Hence, we can choose a $w\in\R^d\setminus W$, with $\langle w, s\rangle$ injective on $S$ and $W\cup\{w\}$ linearly independent. This since we only need to avoid a finite set of directions and a subspace with empty interior. For $e\ge d$, the standard inclusion $\pi(x)=(x,0)$ works.

    Next, we introduce two useful constructions relating graphs of sets in distinct dimensions. Since the parts of a $k$-crossing-free partition $\mathcal{P} = \{P_1,\dots,P_k\}$ of a finite set $S$ are strictly separated, there exist vectors $u_{ij}\in\R^d$ and numbers $c_{ij}$ such that
    \[
		\langle u_{ij}, x \rangle < c_{ij}, \text{ for all } x\in\conv(P_i)
		\quad\text{and}\quad
		\langle u_{ij}, x \rangle > c_{ij}, \text{ for all } x\in\conv(P_j),
	\]
    for distinct $1\leq i<j\leq k$. As before, we can take $u_{12}$ injective on $S$. Also, notice that there are $N = \binom{k}{2}$ distinct $u_{ij}$. In this way, we can construct a map $\pi_{\mathcal{P}}:\R^d\to\R^N$ such that
    \[\pi_{\mathcal{P}}(x) = (\langle u_{ij}, x \rangle)_{i,j\in [k]},\]
    which is linear and injective on $S$. The latter holds because its first coordinate is injective on $S$. In this case, we say that $\pi_{\mathcal{P}}$ is a \emph{separating} map of $\mathcal{P}$ on $S$, or simply a separating map when the base set and partition are clear. 
    
    For a separating map the partition 
    \[\pi_{\mathcal{P}}(\mathcal{P}) = \{\pi_{\mathcal{P}}(P_1),\dots,\pi_{\mathcal{P}}(P_k)\}\]
    is a $k$-crossing-free partition of $\pi_{\mathcal{P}}(S)$ and $\Phi(\pi_{\mathcal{P}}(\mathcal{P})) = \mathcal{P}$. For this, notice that the coordinate hyperplanes $\{y\in\R^N:\langle u_{ij}, y\rangle = c_{ij}\}$ strictly separate $\conv(\pi_{\mathcal{P}}(P_i))$ and $\conv(\pi_{\mathcal{P}}(P_j))$, for each pair of distinct $i,j\in[k]$.
    
	Now we present the second useful construction. For a linear functional $w:\R^d\to\R$ that is injective on a finite set $S$, we define its \emph{hook partition}
	\[
	\mathcal{R}_w(S) = \bigl\{ \{x_1\}, \dots, \{x_{k-1}\}, \{x_k, \dots, x_n\} \bigr\},
	\]
	where the elements of $S = \{x_1, \dots, x_n\}$ are labeled so that $w(x_1) < \dots < w(x_n)$. This is a $k$-crossing-free partition, since its parts are separated by level sets of $w$. Moreover, if $\pi$ is linear and injective on $S$ and $w = u \circ \pi$ for a linear functional $u$, then $u$ is injective on $\pi(S)$ and $\Phi(\mathcal{R}_u(\pi(S))) = \mathcal{R}_w(S)$.

	To finish this section, we show that, under a mild general position assumption, the clique number of the $k$-crossing-free partition graph coincides with that of the partition graph without geometric constraints. For this, recall that $G_k(S)$ is an induced subgraph of $G(n,k)$. As a consequence, it is enough to bound $\omega(G(n,k))$ from above and to exhibit a large clique in $G_k(S)$.

    Let $\mathcal{P}\mathcal{Q}$ be an edge of $G(n,k)$. Then $\mathcal{Q}$ is obtained from $\mathcal{P}$ by moving one element $x$ from one part to another, that is, $\mathcal{P}-x=\mathcal{Q}-x$. The element $x$ does not form a singleton part of $\mathcal{P}$ or of $\mathcal{Q}$, since otherwise one of them would have $k-1$ parts after deleting $x$ and the other would not. Moreover, $x$ is unique: its parts in $\mathcal{P}$ and $\mathcal{Q}$ have the form $A\cup\{x\}$ and $B\cup\{x\}$ with $A,B$ disjoint and nonempty, so they remain different after deleting any other element. We label the edge $\mathcal{P}\mathcal{Q}$ with $x$.

    Let $\mathcal{P}_1\mathcal{P}_2\mathcal{P}_3$ be a triangle in $G(n,k)$. If two of its edges have the same label $x$, say $\mathcal{P}_1\mathcal{P}_2$ and $\mathcal{P}_1\mathcal{P}_3$, then $\mathcal{P}_2-x=\mathcal{P}_1-x=\mathcal{P}_3-x$, so $\mathcal{P}_2\mathcal{P}_3$ is also labeled $x$. Hence either the three edges have the same label, or they have three distinct labels. We call these \emph{type~$1$} and \emph{type~$2$} triangles, respectively.

    \begin{lemma}\label{lemma:type2}
        Let $\mathcal{P}_1\mathcal{P}_2\mathcal{P}_3$ be a type~$2$ triangle whose edges $\mathcal{P}_1\mathcal{P}_2$, $\mathcal{P}_1\mathcal{P}_3$, $\mathcal{P}_2\mathcal{P}_3$ are labeled $x$, $y$, $z$, respectively. Then there is a partition $\mathcal{P}$ of $S\setminus\{x,y,z\}$ into $k-2$ parts such that
        \[
        \mathcal{P}_1=\mathcal{P}\cup\{\{x,y\},\{z\}\},\qquad
        \mathcal{P}_2=\mathcal{P}\cup\{\{x,z\},\{y\}\},\qquad
        \mathcal{P}_3=\mathcal{P}\cup\{\{y,z\},\{x\}\}.
        \]
    \end{lemma}

    \begin{proof}
    Write $A\cup\{x\}$ and $B\cup\{x\}$ for the parts of $\mathcal{P}_1$ and $\mathcal{P}_2$ containing $x$; here $A,B$ are distinct, hence disjoint, parts of $\mathcal{P}_1-x$. From $\mathcal{P}_1-y=\mathcal{P}_3-y$ and $\mathcal{P}_3-z=\mathcal{P}_2-z$ we get $A\setminus\{y,z\}=B\setminus\{y,z\}$, so both sets are empty and $\{A,B\}=\{\{y\},\{z\}\}$. Since $y$ is moved along $\mathcal{P}_1\mathcal{P}_3$, it is not a singleton part of $\mathcal{P}_1$; therefore $A=\{y\}$ and $B=\{z\}$. This gives the stated form of $\mathcal{P}_1$ and $\mathcal{P}_2$, with $\mathcal{P}=(\mathcal{P}_1-x)\setminus\{\{y\},\{z\}\}$. The same argument applied to $y$ shows that $\mathcal{P}_3$ is obtained from $\mathcal{P}_1$ by moving $y$ into the part $\{z\}$.
    \end{proof}

    As a consequence, we have that in a type~$1$ triangle labeled $x$, the three vertices place $x$ in three different parts of $\mathcal{P}_1-x$; hence type~$1$ triangles exist only if $k\ge 3$. For type~$2$ triangles, $\mathcal{P}$ partitions $n-3$ elements into $k-2$ parts; hence for $k=2$ type~$2$ triangles exist only if $n=3$. Also, each edge $\mathcal{P}_1\mathcal{P}_2$ lies in at most one type~$2$ triangle, because Lemma~\ref{lemma:type2} determines the third vertex from $\mathcal{P}_1$ and $\mathcal{P}_2$.

    \begin{theorem}\label{thm:clique}
If $S\subset\R^d$ is a set of $n$ points with no three collinear, then $\omega(G_k(S))=k$, except when $n=k+1=3$, in which case $G_2(S)\cong K_3$ and $\omega(G_2(S))=3$.
\end{theorem}

\begin{proof}
We start with the case $k=2$. As we saw above, $G(n,2)$ has no triangles when $n\ge 4$, so neither does its induced subgraph $G_2(S)$, and $\omega(G_2(S))\le 2$. If $S=\{x_1,x_2,x_3\}$, the three $2$-partitions $\{\{x_i\},\{x_j,x_l\}\}$ are crossing-free, because no point lies on the segment spanned by the other two. They form a type~$2$ triangle, so $G_2(S)\cong K_3$.

For the case $k\ge 3$ we start with the upper bound. Suppose that $G(n,k)$ contains a clique $K$ with $k+1$ vertices, and fix an edge $\mathcal{P}_1\mathcal{P}_2$ of $K$, labeled $x$. Each of the other $k-1$ vertices of $K$ forms a triangle with $\mathcal{P}_1\mathcal{P}_2$.

If all these triangles were of type~$1$, then every vertex of $K$ would coincide with $\mathcal{P}_1$ after deleting $x$. A vertex of $K$ would then be determined by the part of $\mathcal{P}_1-x$ containing $x$. Since $\mathcal{P}_1-x$ has $k$ parts, this gives $|K|\le k$, a contradiction. So some vertex $\mathcal{P}_4\in K$ forms a type~$2$ triangle with $\mathcal{P}_1\mathcal{P}_2$. By Lemma~\ref{lemma:type2} implications discussed above, and since $k-1\ge 2$, some other vertex $\mathcal{P}_3\in K$ forms a type~$1$ triangle with $\mathcal{P}_1\mathcal{P}_2$.

By Lemma~\ref{lemma:type2}, there are $y,z\in S$ and a partition $\mathcal{P}$ of $S\setminus\{x,y,z\}$ with
\[
\mathcal{P}_1=\mathcal{P}\cup\{\{x,y\},\{z\}\},\qquad
\mathcal{P}_2=\mathcal{P}\cup\{\{x,z\},\{y\}\},\qquad
\mathcal{P}_4=\mathcal{P}\cup\{\{y,z\},\{x\}\}.
\]
Since $\mathcal{P}_3-x=\mathcal{P}_1-x=\mathcal{P}\cup\{\{y\},\{z\}\}$ and $\mathcal{P}_3\ne\mathcal{P}_1,\mathcal{P}_2$, the element $x$ lies in $\mathcal{P}_3$ in a part $C\cup\{x\}$ with $C\in\mathcal{P}$. Thus in $\mathcal{P}_3$ the elements $y$ and $z$ are in different parts and $x$ is not a singleton, while in $\mathcal{P}_4$ the elements $y$ and $z$ share a part and $\{x\}$ is a part. No single deletion removes both differences:
\begin{itemize}
  \item deleting $x$ keeps $y,z$ separated in $\mathcal{P}_3$ and together in $\mathcal{P}_4$;
  \item deleting $y$ or $z$ keeps $x$ together with $C$ in $\mathcal{P}_3$ and alone in $\mathcal{P}_4$;
  \item deleting any other element keeps both differences.
\end{itemize}
Hence $\mathcal{P}_3$ and $\mathcal{P}_4$ are not adjacent, a contradiction. Therefore $\omega(G_k(S))\le\omega(G(n,k))\le k$.

For the lower bound, let $w$ be a linear functional injective on $S$ and consider $\mathcal{R}_w$ its hook partition. For $1\le i\le k-1$, let $\mathcal{R}_i$ be obtained from $\mathcal{R}_w$ by moving $x_k$ into the part $\{x_i\}$. The last part $\{x_{k+1},\dots,x_n\}$ of $\mathcal{R}_i$ is nonempty because $k<n$ and $\mathcal{R}_i$ is crossing-free since the segment $[x_i,x_k]$ contains no other point $x_j$.

In this way, the $k$ partitions $\mathcal{R}_w,\mathcal{R}_1,\dots,\mathcal{R}_{k-1}$ coincide after deleting $x_k$, so they are pairwise adjacent and form a clique of size $k$ in $G_k(S)$.
\end{proof}
    
	\section{The Planar Case}\label{section:dim2}
	
	As we stated in the previous section, connectivity in the plane for $k$-crossing-free partition graphs cannot rely only on their shadow subgraphs. We start our analysis for this case by unraveling the planar properties needed to show that, for any finite set $S\subset\R^2$ and any positive integer $k$, the graph $G_k(S)$ is connected.

    For this, we first present two lemmas which let us find movable points for any partition.
	
	\begin{lemma}\label{lemma:visibility}
		Let $\mathcal{C} = \{C_1,\dots,C_k\}$ be a family of pairwise disjoint compact convex sets in $\R^2$ and $x\in \R^2\setminus \bigcup\mathcal{C}$. If all the elements of $\mathcal{C}$ are contained in a common closed angular sector with apex $x$ and aperture less than $2\pi$, then there is an index $i\in [k]$ such that
		\[\conv(C_i\cup \{x\}) \cap \conv(C_j) = \emptyset,\]
		for all $j\neq i.$
	\end{lemma}
	
	\begin{proof}
		For each point $y\neq x$ of the sector, let $\theta(y)\in[0,\varphi]$ be the
		angle from a fixed bounding ray of the sector to $\overrightarrow{xy}$ measured inside it. Also let $\theta(C)=\{\theta(y):y\in C\}$ and notice that $\theta(C)$ is a closed interval, since $C$ is compact and connected. 
		
		We define a relation $\prec$ as follows. For $i\neq j$, we put $C_i\prec C_j$ if there exist $x_i\in C_i$, $x_j\in C_j$ and $t>1$, such that $x_j - x = t(x_i - x)$. To see that $\prec$ extends to a partial order, it is enough to check that $\prec$ has no directed cycles.
		
		First, we check that $C_i\prec C_j$ and $C_j\prec C_i$ cannot both happen. Let $L$ be a line strictly separating $C_i$ and $C_j$ such that $x\not\in L$. We have that $x$ lies in one open half-plane defined by $L$, say the same one as $C_i$. In this way, each ray starting from $x$ passing through both half-planes must intersect $L$ once, and therefore $C_j\prec C_i$ cannot happen. 
		
		Now, suppose that $\prec$ has a directed cycle. Let $C_1\prec C_2\prec\cdots\prec C_r\prec C_1$ be one of minimal length. Notice that for nonconsecutive sets $C_i$ and $C_j$, there is no ray from $x$ intersecting both, since we picked a cycle of minimal length. Also, $r\ge 3$ by the paragraph above. Let $\theta(C_i)$ be the interval with the smallest right endpoint $b$. We have that 
		\[b\in \theta(C_{i-1})\cap\theta(C_{i+1})\]
		by the minimality of $b$, with indices taken modulo $r$. If $r>3$, $C_{i-1}$ and $C_{i+1}$ have a ray from $x$ intersecting both, which contradicts the choice of a cycle of minimal length. Otherwise, the ray $\overrightarrow{xy}$ witnessing $\theta(y) = b$ intersects $C_1$, $C_2$ and $C_3$. Choose $x_i\in C_i\cap \overrightarrow{xy}$, for each $i\in [3]$. Then there must be $t_1$ and $t_2$ greater than $1$, such that
		\[x_3 - x = t_2(x_2 - x) \text{ and } x_2 - x = t_1(x_1 - x).\]
		Hence
		\[x_3 - x = t_2(x_2 - x) = (t_2 t_1)(x_1 - x),\]
		which implies $C_1\prec C_3$. This leads to a contradiction since $C_1\prec C_3$ and $C_3\prec C_1$ cannot both happen. Therefore $\prec$ has no directed cycles, and its transitive closure is a partial order on $\mathcal{C}$.

		To finish, we see that any $C_i\in\mathcal{C}$ minimal with respect to $\prec$ satisfies that
		\[\conv(C_i\cup \{x\}) \cap C_j = \emptyset,\]
		for any $j\neq i$. Suppose that there exists $j\neq i$ such that $\conv(C_i\cup \{x\}) \cap C_j$ is nonempty, and let $y\in C_j$ be a point of the intersection. We have that $y$ is not an element of $C_i$ and consequently there exists $x_i\in C_i$ such that $y = sx + (1-s)x_i$, with $0< s < 1$. Rearranging, we obtain
		\[x_i - x = \frac{y-sx-(1-s)x}{(1-s)} = \frac{1}{(1-s)}(y-x),\]
        where $\frac{1}{(1-s)}>1$. Therefore $C_j \prec C_i$, which contradicts the minimality of $C_i$.
    \end{proof}
	
	\begin{lemma}\label{lemma:dejar_solo}
		Let $S\subset\R^2$ be a finite set, and let $\mathcal P=\{P_1,\dots,P_k\}$ be a $k$-crossing-free partition of $S$. If $ P_\alpha\in\mathcal{P}$ is a part with $|P_\alpha|>1$ and containing a vertex $x$ of $\conv(S)$, then there exists a movable point $p\in P_\alpha\setminus\{x\}$.
	\end{lemma}
	
	\begin{proof}
		Let $x\in P_\alpha$ be a vertex of $\conv(S)$ and $C_i=\conv(P_i)$, for each $i\in[k]$. Also, let $x,p_1,\ldots,p_m$ be the vertices of $C_\alpha$ listed in clockwise order, with $p_{m+1}=x$. We want to show that one $p_i$ can be moved to another part without creating crossings. Equivalently, that there exists an index $j\neq\alpha$ such that 
        \[\conv(C_j\cup \{p_i\}) \cap \conv(P_l\setminus\{p_i\} )= \emptyset,\]
        for each $l\neq j$.
		
		First notice that, since $x$ is a vertex of $\conv(S)$, the rays $\overrightarrow{p_1x}$ and $\overrightarrow{p_mx}$ do not intersect any set $C_j$ other than $C_\alpha$. By this, for $m=1$, all other convex sets are contained in a closed angular sector with apex $p_1$ and aperture less than $2\pi$. Therefore, by Lemma \ref{lemma:visibility} $p_1$ is movable. Hence, we assume that $m\ge 2$.
		
		For each $i\in[m]$, let $I_i$ and $E_i$ be the closed half-planes determined by the line
		$\ell(p_i,p_{i+1})$, such that $C_\alpha\subseteq I_i$. Let $H$ be the closed half-plane determined by $\ell(x,p_1)$ on the side opposite to $C_\alpha$. For $2\leq i\leq m+1$, let $L_i$ be the ray extending the edge $p_{i-1}p_i$ beyond $p_i$ and
		\[
		K_1=H\cup E_1,
		\qquad
		K_i=E_i\cap I_{i-1}
		\quad\text{with }i\in[m]\setminus\{1\}.
		\]
         Notice that the union of these sets covers the exterior of $C_\alpha$, and consecutive ones share the ray $L_{i+1}$ (see Figure~\ref{fig:cones}). Also, each $K_i$ is a cone, for $i\in[m]\setminus\{1\}$.
		
		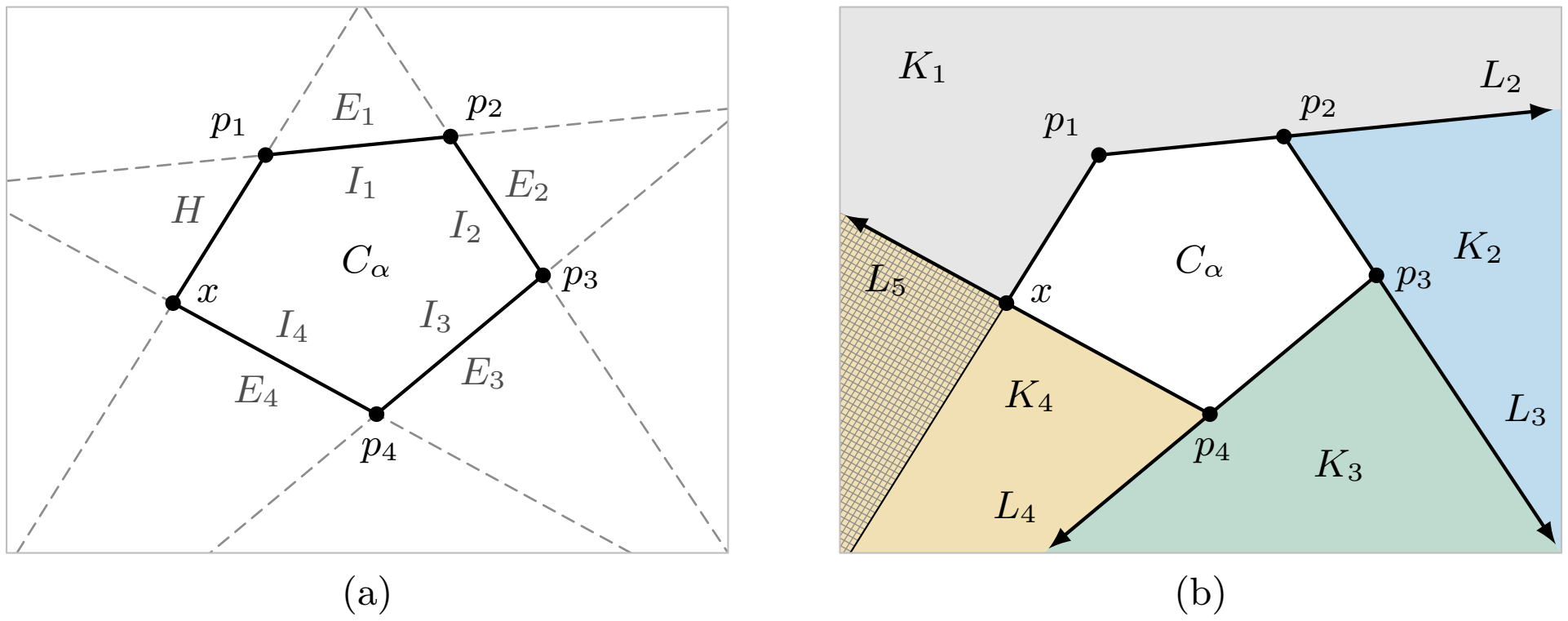
\begin{figure}[H]
			\centering
			
			\def\sepLfive{0.08}
			\def\sepXPone{0.12}
			
			\begin{tikzpicture}[figstyle, scale=0.75]
				\begin{scope}
					\clip (-1.8,-2.7) rectangle (6.0,3.2);
					
					\draw[figaux] (-1.688,-2.700) -- (2.000,3.200);
					\draw[figaux] (-1.800,1.320) -- (6.000,2.100);
					\draw[figaux] (2.067,3.200) -- (6.000,-2.700);
					\draw[figaux] (6.000,1.967) -- (0.400,-2.700);
					\draw[figaux] (4.950,-2.700) -- (-1.800,0.982);
					
					\filldraw[fill=white, draw=black, fighull]
					(0,0) -- (1,1.6) -- (3,1.8) --
					(4,0.3) -- (2.2,-1.2) -- cycle;
					
					\node[figdot] at (0,0) {};
					\node[figdot] at (1,1.6) {};
					\node[figdot] at (3,1.8) {};
					\node[figdot] at (4,0.3) {};
					\node[figdot] at (2.2,-1.2) {};
					
					\node at (0.38,0.10) {$x$};
					\node[above left] at (1,1.6) {$p_1$};
					\node[above right] at (3,1.8) {$p_2$};
					\node at (4.42,0.26) {$p_3$};
					\node at (2.24,-1.60) {$p_4$};
					\node at (2.1,0.45) {$C_\alpha$};
					
					\node[black!70] at (0.161,1.012) {$H$};
					\node[black!70] at (1.960,2.098) {$E_1$};
					\node[black!70] at (2.040,1.302) {$I_1$};
					\node[black!70] at (3.833,1.272) {$E_2$};
					\node[black!70] at (3.167,0.828) {$I_2$};
					\node[black!70] at (3.356,-0.757) {$E_3$};
					\node[black!70] at (2.844,-0.143) {$I_3$};
					\node[black!70] at (0.908,-0.951) {$E_4$};
					\node[black!70] at (1.292,-0.249) {$I_4$};
				\end{scope}
				
				\draw[black!25] (-1.8,-2.7) rectangle (6.0,3.2);
				\node at (2.10,-3.15) {(a)};
			\end{tikzpicture}
			\qquad
			\begin{tikzpicture}[figstyle, scale=0.75]
				\begin{scope}
					\clip (-1.8,-2.7) rectangle (6.0,3.2);
					
					\fill[black!10, even odd rule]
					(-1.800,-2.700) -- (6.000,-2.700) --
					(6.000,3.200) -- (-1.800,3.200) -- cycle
					(-1.688,-2.700) -- (6.000,-2.700) --
					(6.000,2.100) -- (1.000,1.600) -- cycle;
					
					\fill[partA!25]
					(6.000,-2.700) -- (6.000,2.100) --
					(3.000,1.800) -- cycle;
					
					\fill[partC!25]
					(0.400,-2.700) -- (6.000,-2.700) --
					(4.000,0.300) -- cycle;
					
					\fill[partD!30]
					(-1.800,-2.700) -- (0.400,-2.700) --
					(2.200,-1.200) -- (-1.800,0.982) -- cycle;
					
					\pgfmathtruncatemacro{\numLinesLfive}
					{ceil(4.2/\sepLfive)}
					\pgfmathtruncatemacro{\numLinesXPone}
					{ceil(4.2/\sepXPone)}
					
					\begin{scope}
						\clip (0,0) -- (-1.800,0.981818) --
						(-1.800,-2.700) -- (-1.6875,-2.700) -- cycle;
						
						\foreach \k in {0,...,\numLinesLfive}{
							\pgfmathsetmacro{\b}{-\k*\sepLfive}
							\draw[black!45,line width=0.25pt]
							(-3,{\b+1.635}) -- (1,{\b-0.545});
						}
						
						\foreach \k in {0,...,\numLinesXPone}{
							\pgfmathsetmacro{\b}{\k*\sepXPone}
							\draw[black!45,line width=0.25pt]
							(-3,{\b-4.8}) -- (1,{\b+1.6});
						}
					\end{scope}
					
					\draw[thin] (0,0) -- (-1.688,-2.700);
					
					\filldraw[fill=white, draw=black, fighull]
					(0,0) -- (1,1.6) -- (3,1.8) --
					(4,0.3) -- (2.2,-1.2) -- cycle;
					
					\draw[-latex, fighull]
					(3.000,1.800) -- (5.910,2.091);
					\draw[-latex, fighull]
					(4.000,0.300) -- (5.940,-2.610);
					\draw[-latex, fighull]
					(2.200,-1.200) -- (0.454,-2.655);
					\draw[-latex, fighull]
					(0.000,0.000) -- (-1.746,0.952);
					
					\node[figdot] at (0,0) {};
					\node[figdot] at (1,1.6) {};
					\node[figdot] at (3,1.8) {};
					\node[figdot] at (4,0.3) {};
					\node[figdot] at (2.2,-1.2) {};
					
					\node at (0.38,0.10) {$x$};
					\node[above left] at (1,1.6) {$p_1$};
					\node[above right] at (3,1.8) {$p_2$};
					\node at (4.42,0.26) {$p_3$};
					\node at (2.24,-1.60) {$p_4$};
					\node at (2.1,0.45) {$C_\alpha$};
					
					\node at (5.35,2.45) {$L_2$};
					\node at (5.62,-1.15) {$L_3$};
					\node at (0.10,-2.20) {$L_4$};
					\node at (-1.30,0.25) {$L_5$};
					
					\node at (-0.9,2.55) {$K_1$};
					\node at (5.10,0.60) {$K_2$};
					\node at (3.60,-1.75) {$K_3$};
					\node at (0.25,-1.00) {$K_4$};
					
				\end{scope}
				
				\draw[black!25] (-1.8,-2.7) rectangle (6.0,3.2);
				\node at (2.10,-3.15) {(b)};
			\end{tikzpicture}
			
			\caption{Construction of the cones $K_i$ in
				Lemma~\ref{lemma:dejar_solo}: (a) the half-planes;
				(b) the cones; the hatched region is $K_1\cap K_4$.}
			\label{fig:cones}
		\end{figure}
		
		For each $i\in[m]$, consider the nonempty pieces
		$C_j\cap K_i$, with $j\neq\alpha$. These pieces
		are compact and pairwise disjoint.
		We also claim that all these pieces are convex.
		For $i\geq 2$, this is immediate, since both
		$C_j$ and $K_i$ are convex.
		
		In the case $i=1$, although $K_1=H\cup E_1$ is
		not necessarily convex, $C_j\cap K_1$ is convex
		for every $j\neq\alpha$. Let $a,b\in C_j\cap K_1$
		and suppose that some $q\in[a,b]$ does not belong
		to $K_1$. Since $E_1$ is convex, $a$ and $b$
		cannot both belong to $E_1$; say that
		$a\in H\setminus E_1$.
		Since $a,q\notin E_1$, the segment $[a,q]$
		does not meet $E_1$, and since $a\in H$ and
		$q\notin H$, it crosses the boundary of $H$;
		therefore, it crosses it along
		$\overrightarrow{p_1x}$. This is impossible,
		because $[a,q]\subseteq C_j$ and this ray
		does not intersect any convex set other than
		$C_\alpha$.
		
		Since the pieces $C_j\cap K_i$ are convex,
		Lemma~\ref{lemma:visibility} guarantees that whenever
		at least one is nonempty, for a fixed $i$, the apex $p_i$ of $K_i$ can be moved without generating crossings inside $K_i$. We now walk along the vertices $p_i$ in clockwise order, looking for a movable one that does not generate crossings anywhere.
        
        Let $p_s$ be the first of these vertices whose cone contains a piece of a convex set. We call $A_s$ the piece of the form $C_{j_s}\cap K_s$ provided by Lemma~\ref{lemma:visibility}. If this set does not intersect $L_{s+1}$, we stop and $p_s$ can be moved to the corresponding part. Otherwise, we move on to $p_{s+1}$. Since consecutive cones share the ray $L_{s+1}$, the next cone also contains a nonempty piece $C_{j_s}\cap K_{s+1}$. Then, we apply Lemma~\ref{lemma:visibility} to obtain a piece $A_{s+1} = C_{j_{s+1}}\cap K_{s+1}$, which need not belong
		to the previous $C_{j_s}$. 
        
        We continue this process as long as the provided piece $A_i$ intersects the next ray. The procedure terminates at some vertex $p_t$, with $t\leq m$, because $L_{m+1}\subseteq\overrightarrow{p_mx}$ does not intersect any other $C_i$.
		
		By the stopping condition, $A_t$ does not intersect $L_{t+1}$. If $t=1$, or $A_t$ does not intersect $L_t$, then $A_t$ is the whole corresponding set $C_{j_t}$ and this is entirely contained in $K_t$. Then, we can move $p_t$ to the corresponding part. If $t \geq 2$ and $A_t$ intersects $L_t$, we show that $A_{t-1}\subset C_{j_t}$. For this consider the order $\prec_{i}$ of Lemma~\ref{lemma:visibility}, for each $i\in\{s,\dots,t\}$. Since the procedure advanced from $p_{t-1}$, the set $A_{t-1}$ also intersects $L_t$ and therefore $\prec_{t-1}$ and $\prec_t$ must coincide in the order of $A_{t-1}$ and $A_t$. In this way, both are contained in the same $C_{j_t}$.
		
		Repeating the same argument backwards, we obtain a chain of consecutive vertices $p_r,\ldots,p_t$, with $A_r\cup\cdots\cup A_t\subset C_j$. Also, $C_j$ intersects all the rays $L_{r+1},\ldots,L_t$, and if $r\geq2$, then $C_j$ does not intersect $L_r$. In this way $A_r\cup\cdots\cup A_t = C_j$. Moreover, we know that each $p_i$, with $i\in\{r,\dots, t\}$, can be moved to $P_j$ without generating crossings with any $C_l$, other than $C_\alpha$.

        It remains to show that for $i=t$, we have that moving $p_i$ to $P_j$ does not generate crossings with $\conv(P_\alpha\setminus\{p_i\})$. For this, recall that $\conv(C_j\cup \{p_i\})=\bigcup\{[y, p_i]:y\in C_j\}$ and suppose that there is $y\in C_j$, with $[y, p_i]\cap \conv(P_\alpha\setminus\{p_i\})\neq\emptyset$. Hence, $y\in I_{t-1}\cap I_{t}$ and since $C_j$ intersects $L_t$, there is an element $z\in C_j\cap L_t$. Then, the segment $[y,z]\subset C_j$ must intersect $L_{t+1}$ because $y,z\in I_{t-1}$ and lie on opposite sides of the line $\ell(p_t,p_{t+1})$, which contradicts $C_j$ not intersecting $L_{t+1}$. Therefore $p_i$ can be moved to $P_j$ without generating crossings.
	\end{proof}
	
	\begin{theorem}\label{thm:plane_conn}
		If $S\subset\R^2$ is a set with $n$ points, then the graph $G_k(S)$ is connected.
	\end{theorem}
	
	\begin{proof}
        Let $\mathcal{P}\in V(G_k(S))$ and let $w$ be a linear functional injective on $S$. We enumerate the elements in $S$ with respect to $w$ by level, i.e., such that $w(x_i) < w(x_j) $ iff $i<j$.
        
        By repeatedly applying Lemma \ref{lemma:dejar_solo}, we can move from $\mathcal{P} = \mathcal{P}_1$ to a partition $\mathcal{P}_2$ such that $\{x_1\}$ is a part of $\mathcal{P}_2$.

        Next we can repeat this process with $x_2$, since it is minimal in $S\setminus\{x_1\}$. In fact, in the $l$-th step we move to a partition $\mathcal{P}_{l+1}$ such that $\{x_{l_0}\}$ is a part, for any $l_0\leq l$. We follow this process until reaching the hook partition 
        \[\mathcal{R}_w=\{\{x_1\},\dots,\{x_{k-1}\},\{x_k,\dots,x_n\}\},\]
        in the $(k-1)$-th step. 
        
        In this way we construct a path from an arbitrary partition $\mathcal{P}$ to $\mathcal{R}_w$ and therefore $G_k(S)$ is connected.
        
	\end{proof}

    Observe that, in the proof of Theorem \ref{thm:plane_conn}, we explicitly show a path from arbitrary partitions to the hook partition for a fixed direction. Notice that, in each step, we apply Lemma \ref{lemma:dejar_solo} at most $n-k$ times, and we repeat this at most $k-1$ times. This gives us the following bound for the diameter of $G_k(S)$ in the plane.
    
	\begin{corollary}\label{cor:plane_diam}
		If $S\subset\R^2$ is a set with $n$ points, then the diameter of $G_k(S)$ is at
		most $2(k-1)(n-k)$.
	\end{corollary}
	
	The bound of Corollary \ref{cor:plane_diam} is tight up to a factor of two. Indeed, Theorem \ref{thm:plane_conn} and Corollary \ref{cor:plane_diam} do not require general position, and for $n$ collinear points in the plane the	diameter of $G_k(S)$ is $(k-1)(n-k)$, by Corollary \ref{cor:dim1_token}. Even though this bound is $O(n^2)$, we show that if we know that $S$ does not contain three collinear points, then the diameter is bounded by an $O(n)$ function.
	
	\begin{corollary}\label{cor:plane_genpos_diam}
		If $S\subset\R^2$ is a set of size $n$, without three collinear points and $k$ is a positive integer, then the diameter of $G_k(S)$ is at most $6(n-k)$.
	\end{corollary}
    
	\begin{proof}
		As before, let $w$ be a linear functional injective on $S$ and enumerate the elements in $S$ with respect to $w$ by level. As in Theorem \ref{thm:plane_conn} we isolate the element $x_1$ minimal with respect to $w$. This requires at most $n-k$ movements. From here, we try to reach the hook partition $\mathcal{R}_{-w}$ instead of $\mathcal{R}_w$.
		
		Let $P_1$ be the part containing $x_1$ and on the $i$-th step we check if we can add $x_{i+1}$ to $P_1$. Since the elements of $S$ are ordered by level with respect to $w$, the only obstruction would be that $\{x_{i+1}\}$ is a part. In this case, we add $x_{i+1}$ in two moves. Let $x_{j}$ be the point with minimum $w(x_j)$ that belongs to a part having more than one element. Notice that the segment $[x_{i+1},x_j]$ contains no other element of $S$, since $S$ has no three collinear elements. Also, it does not intersect a $\conv(P_i)$ by the minimality of $w(x_j)$. Then we can move $x_j$ to $\{x_{i+1}\}$ and move $x_{i+1}$ to $P_1$ after that. This process takes at most $2(n-k)$ movements to reach $R_{-w}$.
        
        As a consequence, an arbitrary partition needs at most $3(n-k)$ movements to reach $\mathcal{R}_{-w}$. Therefore, the diameter is at most $6(n-k)$.
	\end{proof}

    Returning to the general setting, let $S\subset\R^d$ be a finite set and $k$ a positive integer. We show that all the shadow subgraphs of $G_k(S)$ obtained by linear maps $\pi:\R^d\to \R^2$ are connected and establish bounds on their diameter. By using that, next we show a property relating hook partitions.

    Let $H_k(S)$ be the connected component of $G_k(S)$ which contains a hook partition $\mathcal{R}_w$ of $S$. In the following proposition we see that this subgraph contains all the hook partitions of $S$.

    \begin{proposition}\label{prop:hook_comp}
        If $S\subset\R^d$ is a finite set, then $H_k(S)$ contains all hook partitions. Also, any two hook partitions $\mathcal{R}_w$ and $\mathcal{R}_{w'}$ are at distance at most $2(k-1)(n-k)$.
    \end{proposition}
    \begin{proof}
    Let $w, w'$ be two linear functionals injective on $S$. Also, let $\sigma = (w, w') \colon \R^d \to \R^2$. Then $\sigma$ is injective on $S$, since $w$ is. Let $e_1, e_2$ be the natural projections by coordinate of $\R^2$. We have $w = e_1 \circ \sigma$ and $w' = e_2 \circ \sigma$, so $R_w(S) = \Phi(R_{e_1}(\sigma(S)))$ and $R_{w'}(S) = \Phi(R_{e_2}(\sigma(S)))$. By Theorem \ref{thm:plane_conn}, the graph $G_k(\sigma(S))$ is connected, and by Proposition \ref{prop:projection} a path from $R_{e_1}(\sigma(S))$ to $R_{e_2}(\sigma(S))$ maps to a path from $R_w(S)$ to $R_{w'}(S)$, which has length at most $2(k-1)(n-k)$ by Corollary \ref{cor:plane_diam}.
    \end{proof}

    To finish this section, observe that the results presented so far hold for any number of parts $k$. The next theorem ensures that if we fix the number of parts $k$, then deciding connectivity in all dimensions reduces to deciding it in one specific dimension.
	
	\begin{theorem}\label{thm:reduction}
		Let $N = \binom{k}{2}$. The following statements are equivalent.
		\begin{enumerate}
			\item[(i)] For every $d \ge 1$ and every finite $S \subset \R^d$, the graph $G_k(S)$ is
			connected.
			\item[(ii)] For every finite $T \subset \R^N$, the graph $G_k(T)$ is connected.
		\end{enumerate}
	\end{theorem}
	
	\begin{proof}
		Clearly (i) implies (ii). Assume (ii), and let $S \subset \R^d$ be finite with $|S| = n \ge k+1$.
		
		If $d \le N$, consider the inclusion $\iota \colon \R^d \to \R^N$ such that $\iota(x) = (x, 0)$, which is linear and injective. Then $G_k(S) \cong G_k(\iota(S))$ by Proposition \ref{prop:projection} and the latter graph is connected by (ii).
		
		For the case $d > N$, by Proposition \ref{prop:hook_comp} any two hook partitions are joined by a path. So, it remains to show that there is a path from any partition of $G_k(S)$ to some hook partition.
		
		Let $\mathcal{P} = \{P_1, \dots, P_k\}$ be a vertex of $G_k(S)$ and $\pi = \pi_{\mathcal{P}}$ a separating map of $S$ with directions $u_{ij}$. Recall that $\pi(\mathcal{P}) = \{\pi(P_1), \dots, \pi(P_k)\}$ is a $k$-crossing-free partition of $\pi(S)$, and $\Phi(\pi(\mathcal{P})) = \mathcal{P}$. Let $e_{12}$ be the natural projection in $\R^N$ indexed by the pair $12$. Then $u_{12} = e_{12} \circ \pi$, so	$\Phi(R_{e_{12}}(\pi(S))) = R_{u_{12}}(S)$. By (ii), there is a path from $\pi(\mathcal{P})$ to $R_{e_{12}}(\pi(S))$ in $G_k(\pi(S))$, and Proposition \ref{prop:projection} maps it to a path from $\mathcal{P}$ to $R_{u_{12}}(S)$ in $G_k(S)$.
	\end{proof}
	
	Due to Corollary \ref{cor:dim1_token}, we know that $G_2(S)$ is connected for every finite set $S\subset \R$. Thus, Theorem \ref{thm:reduction} gives us the following.
	
	\begin{corollary}
		Given any finite set $S\subset \mathbb{R}^d$, the graph $G_2(S)$ is connected.   
	\end{corollary}


	\section{Constructions of Isolated Vertices}\label{sec:immovable}
	
	As we have seen before, in dimensions $1$ and $2$ the graph $G_k(S)$ is always connected for every $k$. In this section we will construct families of sets that admit immovable $k$-crossing-free partitions, that is, isolated vertices of their graphs $G_k(S)$.  
	
\subsection{Constructions of Isolated Vertices in $\R^3$}\label{sect_dim3}

In this section, for every $k\geq 6$ we construct a set of points $S\subset\R^3$ and a $k$-crossing-free partition of $S$ in which every point is immovable. As a consequence, we show that there exist point configurations in $\R^3$ whose $k$-crossing-free partition graph $G_k(S)$ is disconnected.

We start with $k$ lines that surround each other. On each line we choose the endpoints of a long segment. We will see that these pairs form a crossing-free immovable partition.

We write each line as $\ell=c+\R u$, with $u\neq0$. If $w$ is not parallel to $u$, we denote by
\[
\mathcal H(\ell,w)=\{x+\lambda w:x\in\ell,\ \lambda>0\}
\]
the open half-plane bounded by $\ell$ that points in the direction $w$. We may always assume that $w\perp u$.

\begin{definition}\label{def:surrounded}
Two lines $\ell$ and $\ell'$ in $\R^3$ are \emph{skew} if they are not contained in a common plane; that is, if they neither intersect nor are parallel. Let $\mathcal L$ be a finite family of pairwise skew lines. We say that $\ell\in\mathcal L$ is \emph{surrounded} if every open half-plane bounded by $\ell$ intersects one of the other lines. The family is \emph{surrounded} if all its lines are surrounded.
\end{definition}

For two skew lines $\ell$ and $\ell'$, let $a\in\ell$ and $b\in\ell'$ be the points where their minimum distance is attained. We denote by
\[\nu(\ell,\ell')=b-a\]
the vector joining these points. This vector is orthogonal to both lines, points from $\ell$ towards $\ell'$, and has positive length.

\begin{lemma}\label{lem:half-plane}
Let $\mathcal L$ be a finite family of pairwise skew lines. A line $\ell=c+\R u$ is surrounded in $\mathcal L$ if and only if, for every $w\neq0$ orthogonal to $u$, there exists $\ell'\in\mathcal L\setminus\{\ell\}$ such that $\langle\nu(\ell,\ell'),w\rangle>0$.
\end{lemma}

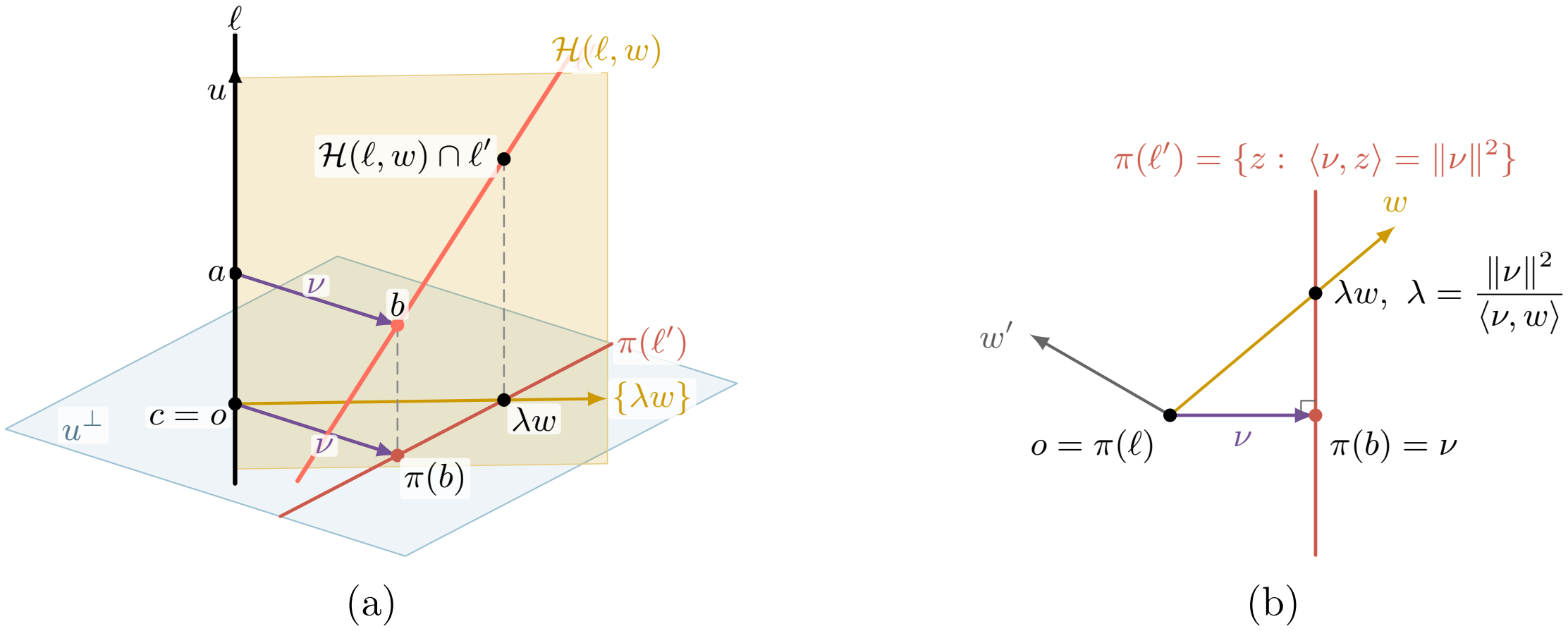
\begin{figure}[H]
	\centering
	\begin{minipage}[b]{0.55\linewidth}\centering
		\begin{tikzpicture}[figstyle, scale=.85,
			lab/.style={inner sep=1pt, fill=white, fill opacity=0.8, text opacity=1, rounded corners=1pt}]
			\path[fill=azulcielo, fill opacity=0.12, draw=azulcielo!70, line width=0.4pt] (-2.534,-0.279) -- (1.879,-1.681) -- (5.542,0.226) -- (1.129,1.628) -- cycle;
			\path[fill=partD, fill opacity=0.18, draw=partD!50, line width=0.3pt] (0.000,-0.719) -- (4.110,-0.661) -- (4.110,3.655) -- (0.000,3.597) -- cycle;
			\draw[partB!80!black, line width=0.9pt] (0.500,-1.243) -- (4.163,0.664);
			\draw[-latex, partD, fighull] (0.000,0.000) -- (4.110,0.058);
			\draw[figaux] (1.793,0.869) -- (1.793,-0.570);
			\draw[figaux] (2.968,2.702) -- (2.968,0.042);
			\draw[-latex, partE, line width=0.9pt] (0.000,0.000) -- (1.793,-0.570);
			\draw[figseg, black] (0.000,-0.879) -- (0.000,4.077);
			\draw[figseg, partB] (0.690,-0.851) -- (3.690,3.828);
			\draw[figseg, black] (0.000,1.439) -- (0.000,0.000);
			\draw[-latex, partE, line width=0.9pt] (0.000,1.439) -- (1.793,0.869);
			\draw[-latex, black, fighull] (0.000,2.798) -- (0.000,3.757);
			\node[figdot] at (0.000,0.000) {};
			\node[figdot] at (0.000,1.439) {};
			\node[figdot, fill=partB] at (1.793,0.869) {};
			\node[figdot, fill=partB!80!black] at (1.793,-0.570) {};
			\node[figdot] at (2.968,0.042) {};
			\node[figdot] at (2.968,2.702) {};
			\node[lab, above] at (0.000,4.077) {$\ell$};
			\node[lab, left] at (-0.040,3.437) {$u$};
			\node[lab, below left, xshift=-1pt] at (0.000,-0.020) {$c=o$};
			\node[lab, left] at (-0.050,1.439) {$a$};
			\node[lab, above] at (1.793,0.919) {$b$};
			\node[lab, right, text=partB] at (3.690,3.828) {$\ell'$};
			\node[lab, above, text=partE] at (0.896,1.174) {$\nu$};
			\node[lab, below, text=partE] at (0.986,-0.333) {$\nu$};
			\node[lab, below right] at (1.813,-0.590) {$\pi(b)$};
			\node[lab, right, text=partB!80!black] at (4.163,0.664) {$\pi(\ell')$};
			\node[lab, right, text=partD] at (4.110,0.058) {$\{\lambda w\}$};
			\node[lab, below right] at (2.998,0.012) {$\lambda w$};
			\node[lab, left] at (2.898,2.732) {$\mathcal H(\ell,w)\cap\ell'$};
			\node[lab, above, text=partD] at (4.110,3.655) {$\mathcal H(\ell,w)$};
			\node[lab, text=azulcielo!70!black] at (-1.674,-0.236) {$u^\perp$};
		\end{tikzpicture}\\[2pt]
		(a)
	\end{minipage}\hfill
	\begin{minipage}[b]{0.43\linewidth}\centering
		\begin{tikzpicture}[figstyle, scale=1.05]
			\draw[partB!80!black, line width=0.9pt] (1.3,-1.25) -- (1.3,2.0);
			\draw[-latex, partD, fighull] (0,0) -- (2.015,1.691);
			\draw[-latex, black!60, fighull] (0,0) -- (-1.256,0.725);
			\draw[-latex, partE, line width=0.9pt] (0,0) -- (1.3,0);
			\draw[black!60, line width=0.4pt] (1.3,0.13) -- (1.17,0.13) -- (1.17,0);
			\node[figdot] at (0,0) {};
			\node[figdot] at (1.300,1.091) {};
			\node[figdot, fill=partB!80!black] at (1.3,0) {};
			\node[below left] at (0,0) {$o=\pi(\ell)$};
			\node[below, text=partE] at (0.65,-0.02) {$\nu$};
			\node[below right] at (1.3,0) {$\pi(b)=\nu$};
			\node[right] at (1.330,1.091) {$\lambda w,\ \lambda=\dfrac{\|\nu\|^2}{\langle\nu,w\rangle}$};
			\node[above, text=partD] at (2.015,1.691) {$w$};
			\node[left, text=black!65] at (-1.256,0.725) {$w'$};
			\node[anchor=south, text=partB!80!black] at (1.3,2.0) {$\pi(\ell')=\{z:\ \langle\nu,z\rangle=\|\nu\|^2\}$};
		\end{tikzpicture}\\[2pt]
		(b)
	\end{minipage}
	\caption{(a) The orthogonal projection $\pi$ onto $u^\perp$, with $c$ as the origin $o$ (the dashed segments are parallel to $u$). The line $\ell$ goes to $o$, the point $b$ goes to $\pi(b)=\nu$, the line $\ell'$ goes to the line $\pi(\ell')$, and the half-plane $\mathcal H(\ell,w)$ goes to the ray $\{\lambda w:\lambda>0\}$. Since $\mathcal H(\ell,w)$ contains all the lines parallel to $u$ through the points of the ray, it meets $\ell'$ on the line parallel to $u$ through the point where the ray meets $\pi(\ell')$. (b) The plane $u^\perp$ seen from the front: $\pi(\ell')$ is the line through $\nu$ orthogonal to $\nu$, that is, $\{z\in u^\perp:\langle\nu,z\rangle=\|\nu\|^2\}$. Since $\langle\nu,w\rangle>0$, the ray in the direction $w$ meets it at $\lambda w$ with $\lambda=\|\nu\|^2/\langle\nu,w\rangle$; since $\langle\nu,w'\rangle<0$, the ray in the direction $w'$ does not meet it.}
	\label{fig:projection}
\end{figure}

\begin{proof}
Since the open half-planes bounded by $\ell$ are the sets $\mathcal H(\ell,w)$ with $w\perp u$, $w\neq0$, it suffices to prove that, for $\ell'=d+\R u'$ in $\mathcal L\setminus\{\ell\}$ and $w\perp u$, $w\neq0$,
\begin{equation}\label{eq:half-plane}
\mathcal H(\ell,w)\cap\ell'\neq\emptyset
\quad\Longleftrightarrow\quad
\langle\nu(\ell,\ell'),w\rangle>0.
\end{equation}
Let $\pi$ be the orthogonal projection onto $u^\perp$ along $u$, taking $c$ as the origin (Figure~\ref{fig:projection}). The whole line $\ell$ collapses to the origin. Since $b=a+\nu$, with $a\in\ell$, and the projection does not change $\nu$ (because $\nu\perp u$), we have $\pi(b)=\nu$, the tip of $\nu$ drawn from the origin. Since also $\nu\perp u'$, the line $\ell'$ projects onto the line through $\nu$ orthogonal to $\nu$:
\[
\pi(\ell')=\{z\in u^\perp:\ \langle\nu,z\rangle=\|\nu\|^2\}.
\]
Furthermore, $\mathcal H(\ell,w)=\pi^{-1}(\{\lambda w:\lambda>0\})$, so $\mathcal H(\ell,w)$ meets $\ell'$ if and only if the ray $\{\lambda w:\lambda>0\}$ meets $\pi(\ell')$, that is, if and only if there is $\lambda>0$ with $\lambda\langle\nu,w\rangle=\|\nu\|^2$. Since $\|\nu\|^2>0$, this happens exactly when $\langle\nu,w\rangle>0$.
\end{proof}

\begin{lemma}\label{lem:extend}
Every surrounded family $\mathcal L$ of lines can be enlarged by a new line in such a way that the resulting family is still surrounded.
\end{lemma}

\begin{proof}
Choose $\ell_1=c_1+\R u_1$ in $\mathcal L$ and write $\mathcal L_1=\mathcal L\setminus\{\ell_1\}$. The idea is to add a line very close to $\ell_1$, but skew to it.

The property of being surrounded is preserved if we move $\ell_1$ slightly and keep the other lines fixed. Indeed, for each unit direction $w\perp u_1$, the previous lemma guarantees
\[
\max_{\ell'\in\mathcal L_1}\langle\nu(\ell_1,\ell'),w\rangle>0.
\]
By continuity and compactness of the circle of directions, these maxima have a positive minimum. The vectors $\nu(\ell,\ell')$ depend continuously on the lines as long as they remain skew; moreover, we can identify continuously the planes orthogonal to directions close to $u_1$. Thus, the same inequality still holds for every line sufficiently close to $\ell_1$. Such a line also remains skew to the lines of $\mathcal L_1$.

Now take $v\neq0$ with $v\perp u_1$ and, for $\varepsilon>0$, define
\[
\ell=\bigl(c_1+\varepsilon(u_1\times v)\bigr)+\R(u_1+\varepsilon v).
\]
The new line is skew to $\ell_1$, because
\[
\bigl\langle\varepsilon(u_1\times v),\,u_1\times(u_1+\varepsilon v)\bigr\rangle=\varepsilon^2\|u_1\times v\|^2>0.
\]
If $\varepsilon$ is sufficiently small, $\ell$ is also skew to all the lines of $\mathcal L_1$ and is surrounded by them. Moreover, adding a line does not make the original lines stop being surrounded, since the half-planes that previously met another line still do. Therefore, $\mathcal L\cup\{\ell\}$ is a surrounded family.
\end{proof}

\begin{lemma}\label{lem:six-lines}
Let $\varphi=(1+\sqrt5)/2$. The following six lines form a surrounded family:
\[
\begin{aligned}
\ell_1&=(1,0,0)+\R(0,1,\varphi),
&\ell_2&=(-1,0,0)+\R(0,1,-\varphi),\\
\ell_3&=(0,0,1)+\R(1,\varphi,0),
&\ell_4&=(0,0,-1)+\R(1,-\varphi,0),\\
\ell_5&=(0,1,0)+\R(\varphi,0,1),
&\ell_6&=(0,-1,0)+\R(-\varphi,0,1).
\end{aligned}
\]
\end{lemma}

\begin{figure}[H]
	\centering
	\begin{minipage}[b]{0.44\linewidth}\centering
		\begin{tikzpicture}[figstyle, scale=1.3]
			\draw[figaux, black!35] (-1.366,-1.042) -- (-0.366,-0.124);
			\draw[figaux, black!35] (-0.366,-0.124) -- (-0.366,1.572);
			\draw[figaux, black!35] (-0.366,-0.124) -- (1.366,-0.654);
			\draw[partD, line width=1pt, dash pattern=on 3.2pt off 2.2pt] (-1.175,0.829) -- (-0.557,-0.299);
			\node[figdot, fill=partD, minimum size=3pt] at (-0.866,0.265) {};
			\draw[partE, line width=1pt, dash pattern=on 3.2pt off 2.2pt] (-0.035,-0.225) -- (0.035,-1.471);
			\node[figdot, fill=partE, minimum size=3pt] at (0.000,-0.848) {};
			\draw[azulcielo, line width=1pt, dash pattern=on 3.2pt off 2.2pt] (-0.366,0.200) -- (1.366,0.718);
			\node[figdot, fill=azulcielo, minimum size=3pt] at (0.500,0.459) {};
			\fill[partA, fill opacity=0.10] (0.366,-1.572) -- (1.366,-0.654) -- (1.366,1.042) -- (0.366,0.124) -- cycle;
			\fill[partB, fill opacity=0.10] (-1.366,0.654) -- (0.366,0.124) -- (1.366,1.042) -- (-0.366,1.572) -- cycle;
			\fill[partC, fill opacity=0.10] (-1.366,-1.042) -- (0.366,-1.572) -- (0.366,0.124) -- (-1.366,0.654) -- cycle;
			\draw[figedge] (-1.366,-1.042) -- (-1.366,0.654);
			\draw[figedge] (-1.366,-1.042) -- (0.366,-1.572);
			\draw[figedge] (-1.366,0.654) -- (-0.366,1.572);
			\draw[figedge] (-1.366,0.654) -- (0.366,0.124);
			\draw[figedge] (-0.366,1.572) -- (1.366,1.042);
			\draw[figedge] (0.366,-1.572) -- (0.366,0.124);
			\draw[figedge] (0.366,-1.572) -- (1.366,-0.654);
			\draw[figedge] (0.366,0.124) -- (1.366,1.042);
			\draw[figedge] (1.366,-0.654) -- (1.366,1.042);
			\draw[figseg, partA] (0.557,-1.397) -- (1.175,0.867);
			\node[figdot, fill=partA] at (0.866,-0.265) {};
			\draw[figseg, partB] (-1.035,0.553) -- (1.035,1.143);
			\node[figdot, fill=partB] at (0.000,0.848) {};
			\draw[figseg, partC] (0.366,-1.248) -- (-1.366,0.330);
			\node[figdot, fill=partC] at (-0.500,-0.459) {};
			\node[text=partA] at (0.486,-1.657) {$\ell_1$};
			\node[text=partD] at (-1.305,1.066) {$\ell_2$};
			\node[text=partB] at (1.295,1.217) {$\ell_3$};
			\node[text=partE] at (-0.050,0.044) {$\ell_4$};
			\node[text=azulcielo] at (1.625,0.795) {$\ell_5$};
			\node[text=partC] at (-1.566,0.512) {$\ell_6$};
		\end{tikzpicture}\\[4pt]
		(a)
	\end{minipage}\hfill
	\begin{minipage}[b]{0.54\linewidth}\centering
		\begin{tikzpicture}[figstyle, scale=1.2]
			\begin{scope}
				\clip (-2.4,-1.6) rectangle (2.1,1.6);
				\draw[figaux] (-2.4,0) -- (2.1,0);
				\draw[figaux] (0,-1.6) -- (0,1.6);
				\fill[black!7] (-0.191,-0.588) -- (1.618,0.000) -- (-0.191,0.588) -- (-0.618,0.000) -- cycle;
				\draw[partD, line width=1.1pt] (-2.000,1.600) -- (-2.000,-1.600);
				\draw[partB, line width=1.1pt] (0.544,1.600) -- (-1.781,-1.600);
				\draw[partE, line width=1.1pt] (-1.781,1.600) -- (0.544,-1.600);
				\draw[azulcielo, line width=1.1pt] (2.100,-0.157) -- (-2.400,1.306);
				\draw[partC, line width=1.1pt] (-2.400,-1.306) -- (2.100,0.157);
				\draw[-latex, partD, line width=0.9pt] (0,0) -- (-2.000,0.000);
				\draw[-latex, partB, line width=0.9pt] (0,0) -- (-0.405,0.294);
				\draw[-latex, partE, line width=0.9pt] (0,0) -- (-0.405,-0.294);
				\draw[-latex, azulcielo, line width=0.9pt] (0,0) -- (0.155,0.476);
				\draw[-latex, partC, line width=0.9pt] (0,0) -- (0.155,-0.476);
				\node[figdot] at (0,0) {};
			\end{scope}
			\draw[black!25, line width=0.3pt] (-2.4,-1.6) rectangle (2.1,1.6);
			\node[anchor=north west] at (0.05,-0.05) {$o$};
			\node[text=black!55, anchor=west] at (2.13,0) {$e$};
			\node[text=black!55, anchor=south] at (0,1.62) {$e'$};
			\node[text=partD, anchor=north] at (-2.000,-1.630) {$\ell_2$};
			\node[text=partB, anchor=south] at (0.544,1.630) {$\ell_3$};
			\node[text=partE, anchor=north] at (0.544,-1.630) {$\ell_4$};
			\node[text=azulcielo, anchor=east] at (-2.430,1.306) {$\ell_5$};
			\node[text=partC, anchor=east] at (-2.430,-1.306) {$\ell_6$};
		\end{tikzpicture}\\[4pt]
		(b)
	\end{minipage}
	\caption{(a) The six lines of Lemma~\ref{lem:six-lines} contain the segments drawn on the faces of the cube $[-1,1]^3$: each lies on a face and passes through its center (marked points). (b) View along $\ell_1$, which projects to the origin $o$; each $\ell_m$ appears as the line with its name, and the arrow of its color is $\nu(\ell_1,\ell_m)$. The arrows of $\ell_3,\ldots,\ell_6$ lie one in each quadrant, so every ray from $o$ crosses one of the lines.}
	\label{fig:six-lines}
\end{figure}
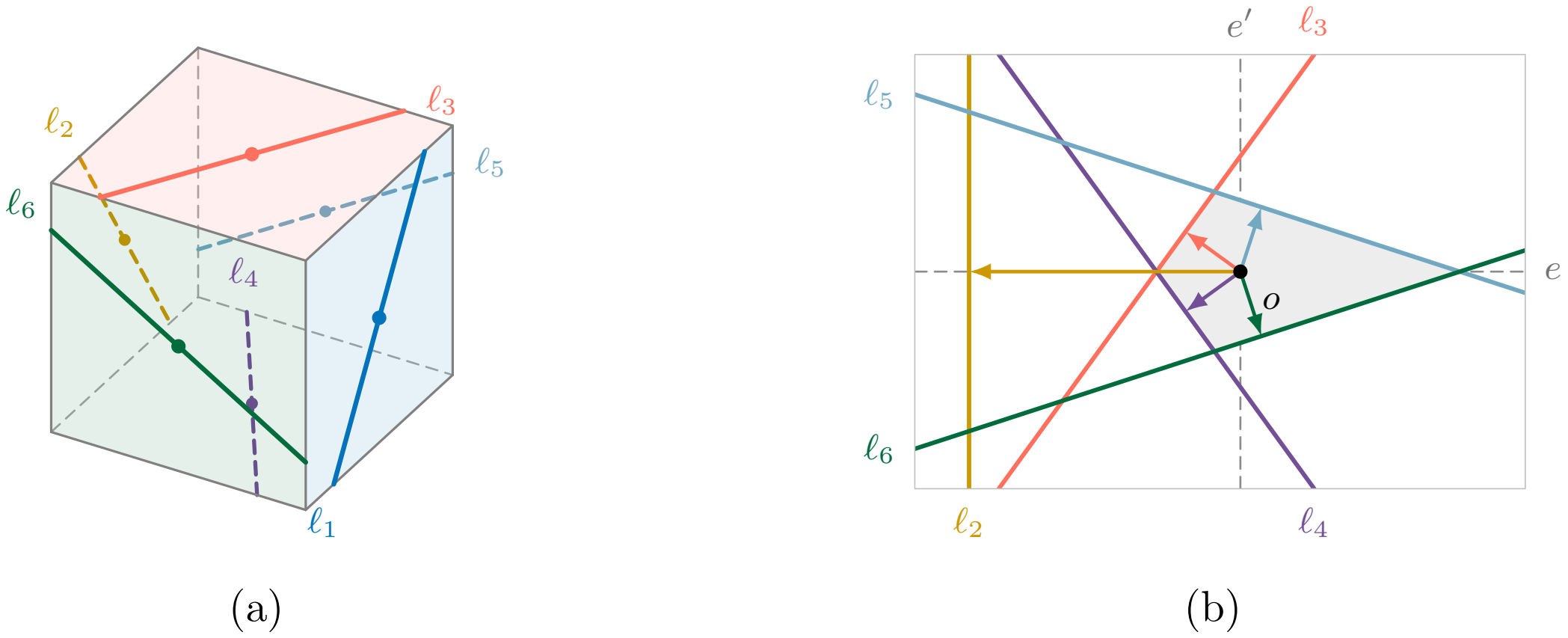

\begin{proof}
The lines are pairwise skew by construction: two lines on opposite faces lie in parallel planes and are not parallel, and two lines on adjacent faces meet the line containing the common edge at distinct points. By symmetry, to prove that the family is surrounded it suffices to prove that $\ell_1$ is surrounded.

Consider the orthogonal projection onto $u_1^\perp$, with $(1,0,0)$ as the origin (Figure~\ref{fig:six-lines}(b)), and the orthogonal basis $e=(1,0,0)$, $e'=(0,\varphi,-1)$ of $u_1^\perp$. As in the proof of Lemma~\ref{lem:half-plane}, the line $\ell_1$ projects to the origin, each half-plane $\mathcal H(\ell_1,w)$ to the ray $\{\lambda w:\lambda>0\}$, and each $\ell_m$ to the line through $\nu(\ell_1,\ell_m)$ orthogonal to this vector. The projections of $\ell_3,\ell_4,\ell_5,\ell_6$ surround the origin, since the vectors
\[
\begin{aligned}
\nu(\ell_1,\ell_3)&=\tfrac14(-\varphi,\,1,\,1-\varphi), &\qquad \nu(\ell_1,\ell_4)&=\tfrac14(-\varphi,\,-1,\,\varphi-1),\\
\nu(\ell_1,\ell_5)&=\tfrac14(\varphi-1,\,\varphi,\,-1), &\qquad \nu(\ell_1,\ell_6)&=\tfrac14(\varphi-1,\,-\varphi,\,1)
\end{aligned}
\]
lie one in each open quadrant determined by $e$ and $e'$: their inner products with $e$ and with $e'$ have signs $(-,+)$, $(-,-)$, $(+,+)$ and $(+,-)$. Thus, every $w\neq0$ in $u_1^\perp$ lies in the closure of some quadrant, and if $\nu=\nu(\ell_1,\ell_m)$ is the vector lying in that quadrant, then $\langle\nu,w\rangle>0$. By Lemma~\ref{lem:half-plane}, the half-plane $\mathcal H(\ell_1,w)$ meets $\ell_m$. Therefore, $\ell_1$ is surrounded.
\end{proof}

\begin{lemma}\label{lem:long-segments}
Let $\{\ell_1,\ldots,\ell_k\}$ be a surrounded family, with $\ell_i=c_i+\R u_i$ and $\|u_i\|=1$, and let
\[
s_i=[c_i-Lu_i,\,c_i+Lu_i].
\]
For $L$ sufficiently large, the partition whose parts are the pairs of endpoints of the $s_i$ is crossing-free and all its points are immovable.
\end{lemma}

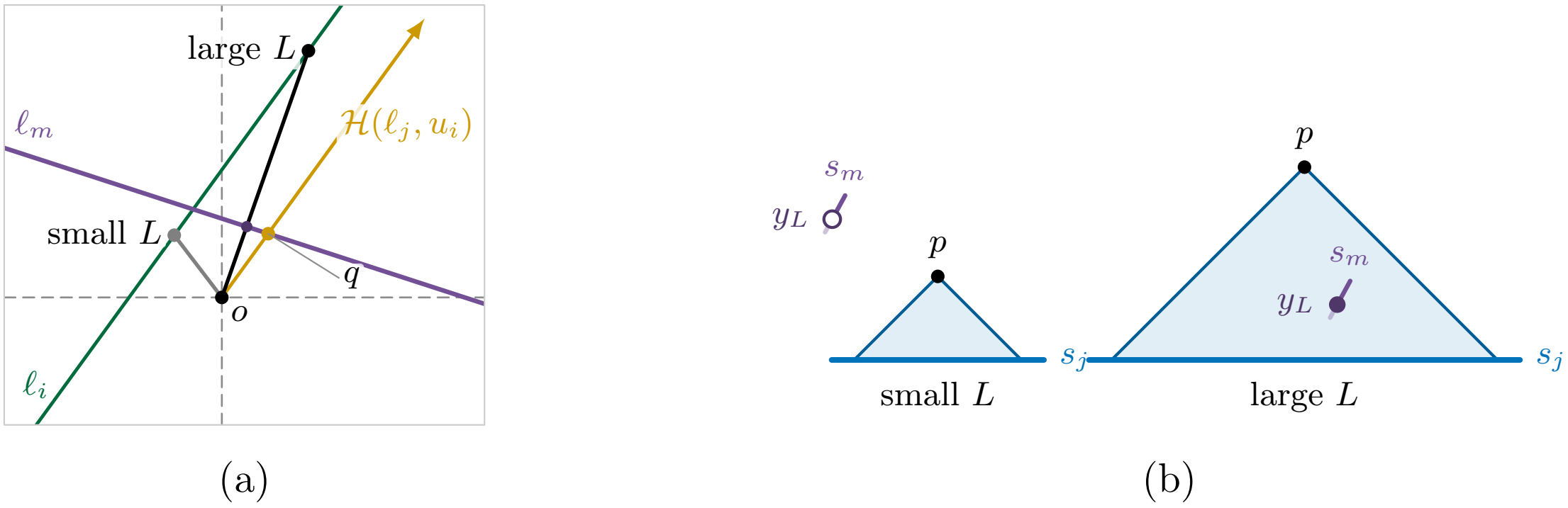
\begin{figure}[H]
	\centering
	\begin{minipage}[b]{0.40\linewidth}\centering
		\begin{tikzpicture}[figstyle, scale=1.4,
			lab/.style={inner sep=1pt, fill=white, fill opacity=0.8, text opacity=1, rounded corners=1pt}]
			\begin{scope}
				\clip (-1.45,-0.85) rectangle (1.75,1.95);
				\draw[figaux] (-1.45,0) -- (1.75,0);
				\draw[figaux] (0,-0.85) -- (0,1.95);
				\draw[partC, line width=0.9pt] (-1.236,-0.850) -- (0.799,1.950);
				\draw[partE, figseg] (-1.450,0.997) -- (1.750,-0.043);
				\draw[-latex, partD, line width=0.9pt] (0,0) -- (1.352,1.861);
				\draw[black!50, line width=1pt] (0,0) -- (-0.317,0.415);
				\draw[black, line width=1pt] (0,0) -- (0.577,1.645);
				\node[figdot, fill=black!50] at (-0.317,0.415) {};
				\node[figdot] at (0.577,1.645) {};
				\node[figdot, fill=partE!70!black, minimum size=3pt] at (0.166,0.472) {};
				\node[figdot, fill=partD] at (0.309,0.425) {};
				\node[figdot] at (0,0) {};
			\end{scope}
			\draw[black!20] (-1.45,-0.85) rectangle (1.75,1.95);
			\node[inner sep=1pt, anchor=north west] at (0.03,-0.03) {$o$};
			\node[lab, text=partC, anchor=east] at (-1.12,-0.58) {$\ell_i$};
			\node[lab, text=partE, anchor=south west] at (-1.410,1.037) {$\ell_m$};
			\node[lab, text=partD, anchor=east] at (1.71,1.15) {$\mathcal H(\ell_j,u_i)$};
			\draw[black!45, line width=0.4pt] (0.309,0.425) -- (0.78,0.13);
			\node[lab, anchor=west] at (0.78,0.13) {$q$};
			\node[lab, anchor=east] at (-0.367,0.435) {small $L$};
			\node[lab, anchor=east] at (0.527,1.645) {large $L$};
		\end{tikzpicture}\\[4pt]
		(a)
	\end{minipage}\hfill
	\begin{minipage}[b]{0.56\linewidth}\centering
		\begin{tikzpicture}[figstyle, scale=0.6]
			\fill[partA, fill opacity=0.12] (-1.3,0) -- (1.3,0) -- (0,1.3) -- cycle;
			\draw[partA!80!black, fighull] (-1.3,0) -- (0,1.3) -- (1.3,0);
			\draw[partA, line width=1.5pt] (-1.65,0) -- (1.65,0);
			\draw[partE, figseg, opacity=0.35] (-1.752,1.987) -- (-1.641,2.190);
			\draw[partE, figseg] (-1.641,2.190) -- (-1.440,2.559);
			\node[circle, draw=partE!70!black, fill=white, line width=0.8pt, inner sep=0pt, minimum size=4.4pt] at (-1.641,2.190) {};
			\node[figdot] at (0,1.3) {};
			\node[anchor=south] at (0,1.36) {$p$};
			\node[text=partE!70!black, anchor=east] at (-1.761,2.190) {$y_L$};
			\node[text=partE, anchor=south] at (-1.440,2.579) {$s_m$};
			\node[text=partA, anchor=west] at (1.67,0) {$s_j$};
			\node[anchor=north] at (0,-0.12) {small $L$};
			\begin{scope}[xshift=5.7cm]
				\fill[partA, fill opacity=0.12] (-3.0,0) -- (3.0,0) -- (0,3.0) -- cycle;
				\draw[partA!80!black, fighull] (-3.0,0) -- (0,3.0) -- (3.0,0);
				\draw[partA, line width=1.5pt] (-3.35,0) -- (3.35,0);
				\draw[partE, figseg, opacity=0.35] (0.399,0.658) -- (0.510,0.861);
				\draw[partE, figseg] (0.510,0.861) -- (0.711,1.229);
				\node[figdot, fill=partE!70!black, minimum size=4.4pt] at (0.510,0.861) {};
				\node[figdot] at (0,3.0) {};
				\node[anchor=south] at (0,3.06) {$p$};
				\node[text=partE!70!black, anchor=east] at (0.390,0.861) {$y_L$};
				\node[text=partE, anchor=south] at (0.711,1.249) {$s_m$};
				\node[text=partA, anchor=west] at (3.37,0) {$s_j$};
				\node[anchor=north] at (0,-0.12) {large $L$};
			\end{scope}
		\end{tikzpicture}\\[4pt]
		(b)
	\end{minipage}
	\caption{Illustration of Lemma~\ref{lem:long-segments}. (a) View along $\ell_j$, with $c_j$ as the origin $o$. The triangle $T_L=\conv(\{p\}\cup s_j)$ projects onto the segment joining $o$ to the projection of $p$, and as $L$ grows this segment approaches the ray that represents the half-plane $\mathcal H(\ell_j,u_i)$. Since $\ell_m$ meets this half-plane at a point $q$, for $L$ sufficiently large it also meets $T_L$. (b) In the plane of the triangle. When $L$ is small, the intersection point $y_L$ of $s_m$ with the plane lies outside the triangle; when $L$ is large, it lies in its interior. Therefore, if we try to move $p$ to the part corresponding to $s_j$, a crossing with $s_m$ appears.}
	\label{fig:long-segments}
\end{figure}

\begin{proof}
The segments are disjoint because the lines are pairwise skew.

Fix an endpoint $p=c_i+Lu_i$ of $s_i$ (reversing the direction of $u_i$ if necessary) and consider the triangle
\[
T_L=\conv(\{p\}\cup s_j), \qquad j\neq i.
\]

As $L$ grows, the base of the triangle extends in both directions of $\ell_j$, while $p$ moves away in the direction $u_i$. Thus, $T_L$ locally approaches the half-plane $\mathcal H(\ell_j,u_i)$.

Since $\ell_j$ is surrounded, some line $\ell_m$ crosses this half-plane. This line cannot be $\ell_i$, since $\ell_i$ is parallel to the plane of the half-plane and skew to $\ell_j$.

The intersection is transversal, since otherwise $\ell_m$ and $\ell_j$ would be coplanar. By continuity, for $L$ sufficiently large, $\ell_m$ also crosses the relative interior of $T_L$.

Moreover, since the intersection point converges to a fixed point of $\ell_m$, it lies in the relative interior of $s_m$ for $L$ sufficiently large (Figure~\ref{fig:long-segments}).

Therefore, moving $p$ to the part corresponding to $s_j$ produces a crossing with $s_m$. Since there are only finitely many possible moves, we can choose a single $L$ sufficiently large to block all of them.
\end{proof}

\begin{theorem}\label{thm:immovable-construction}
For every integer $k\geq 6$ there exists a set $S\subset\R^3$ of $2k$ points in general position with a $k$-crossing-free partition into pairs in which every point is immovable. Consequently, $G_k(S)$ has an isolated vertex and is disconnected.
\end{theorem}

\begin{proof}
By Lemmas~\ref{lem:six-lines} and~\ref{lem:extend}, there exists a surrounded family of $k$ lines. Lemma~\ref{lem:long-segments} guarantees that the endpoints of sufficiently long segments on these lines form a crossing-free partition in which every point is immovable.

Since the segments are at positive distance and the crossings that block the moves are transversal (see the proof of Lemma~\ref{lem:long-segments}), we can slightly perturb the points to obtain a configuration in general position without losing any of these properties.

On the other hand, $S$ has a hook partition (Section~\ref{section:crossing_free}), which is another $k$-crossing-free partition of $S$, different from the partition into pairs because it has singleton parts. Thus, $G_k(S)$ has an isolated vertex and at least one other vertex, so it is disconnected.
\end{proof}
	\subsection{Constructions of Isolated Vertices in Higher Dimensions}\label{sect_dim_ge4}
	
	Crossing-freeness and the moves of $G_k(S)$ depend only on the convex hulls of the parts, and these do not change if we regard $\R^3$ as a subspace of $\R^d$. Hence the sets of Section~\ref{sect_dim3} also give isolated vertices of $G_k(S)$ in every dimension $d\geq3$. For $d\geq4$, however, these sets are not in general position, since they lie in a $3$-dimensional affine subspace, and a crossing inside this subspace may disappear after a small perturbation in $\R^d$; for instance, a segment and a triangle in general position in $\R^4$ do not intersect.
	
\begin{figure}[ht]
		\centering
		\begin{minipage}[b]{0.53\linewidth}\centering
			\begin{tikzpicture}[figstyle,x={(1.05cm,0cm)},y={(0.5cm,0.33cm)},z={(0cm,2.2cm)}]
				\filldraw[fill=black!6, draw=black!30, line width=0.4pt] (-0.4,-0.4,0)--(3.9,-0.4,0)--(3.9,1.8,0)--(-0.4,1.8,0)--cycle;
				\fill[partB, opacity=0.08] (3.5,0.2,0)--(2.6,1.5,0)--(2.6,1.5,1)--(3.5,0.2,1)--cycle;
				\fill[partB, opacity=0.08] (2.6,1.5,0)--(2.3,0,0)--(2.3,0,1)--(2.6,1.5,1)--cycle;
				\draw[partB, line width=0.6pt, densely dashed] (2.3,0,0)--(2.6,1.5,0)--(3.5,0.2,0) (2.6,1.5,0)--(2.6,1.5,1);
				\node[figdot, fill=partB!60, minimum size=3pt] at (2.6,1.5,0) {};
				\fill[partA, opacity=0.2] (0,0,0)--(1.2,0.6,0)--(1.2,0.6,1)--(0,0,1)--cycle;
				\fill[partB, opacity=0.2] (2.3,0,0)--(3.5,0.2,0)--(3.5,0.2,1)--(2.3,0,1)--cycle;
				\filldraw[fill=black!4, fill opacity=0.5, draw=black!30, line width=0.4pt] (-0.4,-0.4,1)--(3.9,-0.4,1)--(3.9,1.8,1)--(-0.4,1.8,1)--cycle;
				\fill[partB, opacity=0.25] (2.3,0,1)--(3.5,0.2,1)--(2.6,1.5,1)--cycle;
				\draw[partA, fighull] (0,0,0)--(1.2,0.6,0)--(1.2,0.6,1)--(0,0,1)--cycle;
				\draw[partB, fighull] (2.3,0,1)--(3.5,0.2,1)--(2.6,1.5,1)--cycle
					(2.3,0,0)--(3.5,0.2,0) (2.3,0,0)--(2.3,0,1) (3.5,0.2,0)--(3.5,0.2,1);
				\foreach \z in {0,1}{
					\node[figdot,fill=partA] at (0,0,\z) {}; \node[figdot,fill=partA] at (1.2,0.6,\z) {};
					\node[figdot,fill=partB] at (2.3,0,\z) {}; \node[figdot,fill=partB] at (3.5,0.2,\z) {};}
				\node[figdot,fill=partB] at (2.6,1.5,1) {};
				\node[anchor=west] at (3.95,0.7,0) {$S\times\{0\}$};
				\node[anchor=west] at (3.95,0.7,1) {$S\times\{1\}$};
			\end{tikzpicture}\\[4pt]
			(a)
		\end{minipage}\hfill
		\begin{minipage}[b]{0.43\linewidth}\centering
			\begin{tikzpicture}[figstyle,scale=1.05]
				\draw[black!30, line width=0.4pt] (-0.25,0)--(3.35,0) (-0.25,1.6)--(3.35,1.6);
				\node[anchor=east] at (-0.3,0) {$\tau=0$};
				\node[anchor=east] at (-0.3,1.6) {$1$};
				\filldraw[fill=partA, fill opacity=0.15, draw=partA, fighull] (0.4,0)--(2.0,0)--(2.3,1.6)--(0.7,1.6)--cycle;
				\filldraw[fill=partB, fill opacity=0.15, draw=partB, fighull] (1.2,0)--(2.8,0)--(3.0,1.6)--(1.5,1.6)--cycle;
				\foreach \x in {0.4,2.0} \node[figdot,fill=partA] at (\x,0) {};
				\foreach \x in {1.2,2.8} \node[figdot,fill=partB] at (\x,0) {};
				\foreach \x in {0.7,2.3} \node[figdot,fill=partA] at (\x,1.6) {};
				\foreach \x in {1.5,3.0} \node[figdot,fill=partB] at (\x,1.6) {};
				\node[text=partA, anchor=east] at (0.5,1.05) {$\widehat A$};
				\node[text=partB, anchor=west] at (2.95,0.45) {$\widehat B$};
				\draw[figaux, black!60] (1.75,-0.45)--(0.95,2.05) node[above, black] {$w\neq0$};
				\draw[figaux, black!60] (-0.25,0.8)--(3.35,0.8) node[right, black] {$w=0$};
			\end{tikzpicture}\\[4pt]
			(b)
		\end{minipage}
		\caption{The lifting, drawn schematically in low dimension. (a) The set $\widetilde S=S\times\{0,1\}$ for $d=2$, and the convex hulls $\conv(P_i)\times[0,1]$ of the lifted parts. (b) The claim in the proof of Proposition~\ref{prop:gp-lifting}, with $\R^d$ drawn as a line and $\tau=0$: the parts $\widehat A$ (blue) and $\widehat B$ (red) alternate at height $\tau$, and both have points at heights $0$ and $1$, so neither a nonhorizontal hyperplane ($w\neq0$) nor a horizontal one ($w=0$) weakly separates them.}
		\label{fig:lifting}
	\end{figure}
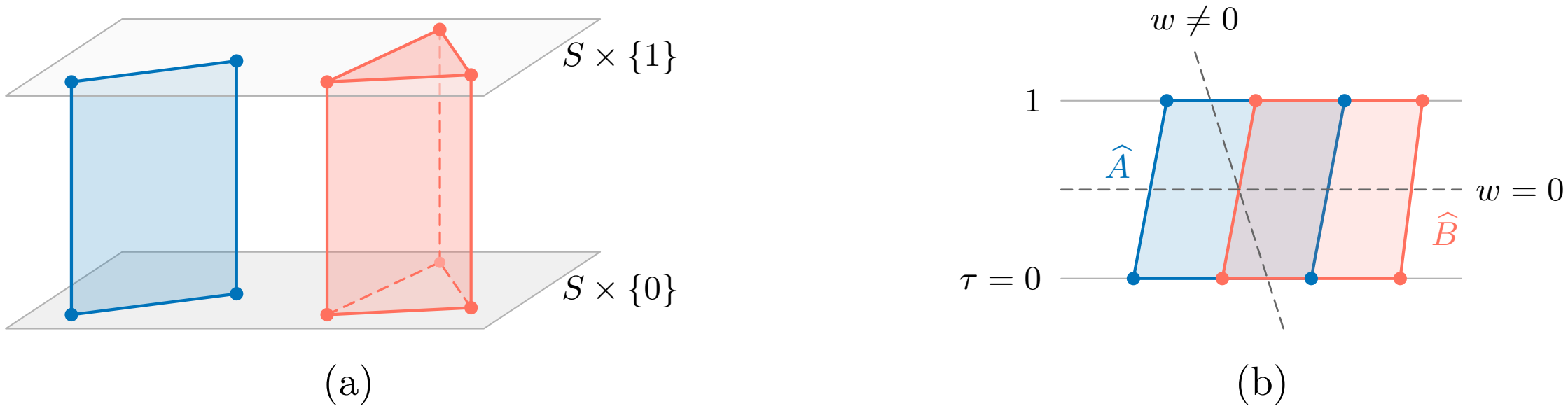

	To raise the dimension while keeping general position, we double the set: we place two copies of $S$ at heights $0$ and $1$ in $\R^{d+1}$ and replace each part by its two copies (Figure~\ref{fig:lifting}). The new partition is again crossing-free, and every move creates a crossing that survives a small perturbation. To make this precise we use the following notion.
	
	\begin{definition}\label{def:stable}
		Two finite sets $A,B\subset\R^d$ are \emph{weakly separated} if some hyperplane has $A$ on one of its closed sides and $B$ on the other, that is, if there are a nonzero vector $u$ and $c\in\R$ such that $\langle u,a\rangle\leq c\leq\langle u,b\rangle$ for all $a\in A$ and $b\in B$. Otherwise, we say that $A$ and $B$ \emph{cross stably}.
	\end{definition}
	
	\begin{figure}[ht]
		\centering
		\begin{tikzpicture}[figstyle,scale=1.1]
			\begin{scope}
				\draw[figaux] (-0.5,0)--(2.5,0) node[right,black] {$H$};
				\draw[partB,figseg] (0,0)--(2,0);
				\draw[partA,figseg] (1,0)--(1,1.4);
				\foreach \p in {(0,0),(2,0)} \node[figdot,fill=partB] at \p {};
				\foreach \p in {(1,0),(1,1.4)} \node[figdot,fill=partA] at \p {};
				\node[partA] at (1.3,1.1) {$A$};
				\node[partB] at (0.3,-0.3) {$B$};
				\node at (1,-0.85) {(a)};
			\end{scope}
			\begin{scope}[xshift=4.6cm]
				\draw[partA,figseg] (0,0.1)--(2,1.4);
				\draw[partB,figseg] (0,1.4)--(2,0.1);
				\foreach \p in {(0,0.1),(2,1.4)} \node[figdot,fill=partA] at \p {};
				\foreach \p in {(0,1.4),(2,0.1)} \node[figdot,fill=partB] at \p {};
				\node[partA] at (2.3,1.4) {$A$};
				\node[partB] at (2.3,0.1) {$B$};
				\node at (1,-0.85) {(b)};
			\end{scope}
		\end{tikzpicture}
		\caption{(a) The line $H$ weakly separates $A$ and $B$, although their convex hulls intersect; moving the endpoint of $A$ on $H$ slightly makes the convex hulls disjoint. (b) $A$ and $B$ cross stably: no line weakly separates them.}
		\label{fig:stable}
	\end{figure}
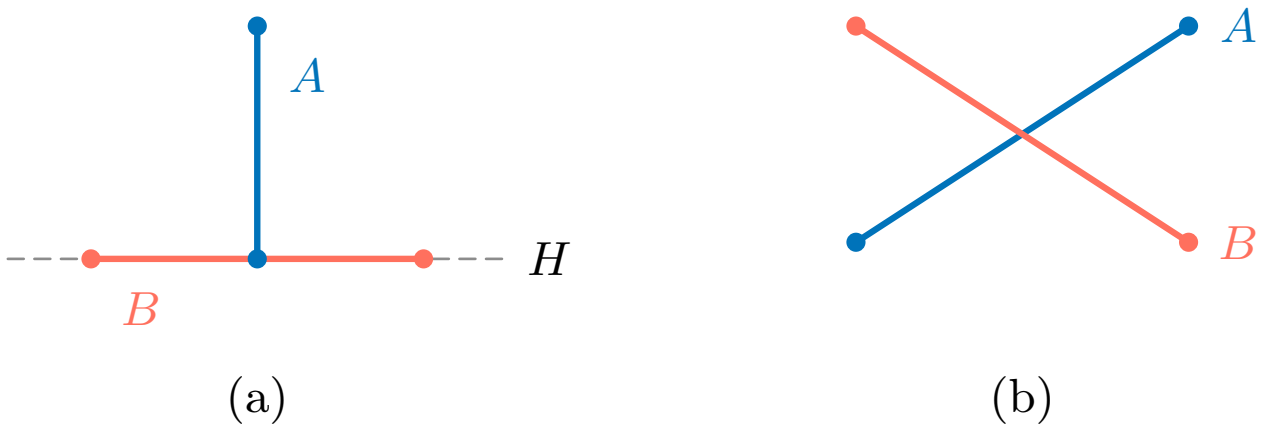
	
	Disjoint convex hulls can be strictly separated, so two sets that cross stably have intersecting convex hulls. The converse is false: in Figure~\ref{fig:stable}(a) the convex hulls intersect, but the crossing disappears after an arbitrarily small perturbation. The next lemma shows that this cannot happen in general position, and that stable crossings, as well as disjoint convex hulls, survive small perturbations.
	
	\begin{lemma}\label{lem:stable}
		Let $A,B\subset\R^d$ be disjoint finite sets.
		\begin{enumerate}
			\item[(i)] If $A\cup B$ is in general position and $\conv(A)\cap\conv(B)\neq\emptyset$, then $A$ and $B$ cross stably.
			\item[(ii)] If $\conv(A)\cap\conv(B)=\emptyset$, or if $A$ and $B$ cross stably, then the same holds after moving every point of $A\cup B$ by a sufficiently small amount.
		\end{enumerate}
	\end{lemma}
	
\begin{proof}
(i) Suppose that a hyperplane $H$ weakly separates $A$ and $B$. Since their convex hulls intersect,
\[
\conv(A\cap H)\cap\conv(B\cap H)\ne\emptyset.
\]
Since $A$ and $B$ are disjoint, this implies that the points of $(A\cup B)\cap H$ are affinely dependent, contradicting general position.

(ii) Disjoint convex hulls remain disjoint under sufficiently small perturbations, since they are compact and have positive distance.

Now suppose that $A$ and $B$ cross stably but arbitrarily small perturbations admit weakly separating hyperplanes. By compactness, a subsequence of these hyperplanes converges to a hyperplane weakly separating $A$ and $B$, a contradiction.
\end{proof}
	
	\begin{proposition}[Lifting]\label{prop:gp-lifting}
		Let $S\subset\R^d$ be a finite set in general position, and let $\mathcal P=\{P_1,\ldots,P_k\}$ be an isolated vertex of $G_k(S)$ whose parts all have at least two points. Then there is a set $S'\subset\R^{d+1}$ of $2|S|$ points in general position such that $G_k(S')$ has an isolated vertex whose parts all have at least two points.
	\end{proposition}
	
	\begin{proof}
		Let $\widetilde S=S\times\{0,1\}$ and $\widetilde P_i=P_i\times\{0,1\}$; we call the last coordinate the \emph{height}. The convex hull of $\widetilde P_i$ is the prism $\conv(P_i)\times[0,1]$, and these prisms are pairwise disjoint, so $\widetilde{\mathcal P}=\{\widetilde P_1,\ldots,\widetilde P_k\}$ is crossing-free (Figure~\ref{fig:lifting}(a)).
		
		Now consider a move of a point $(p,\tau)$ from $\widetilde P_r$ to another part $\widetilde P_i$. At height $\tau$ this is the move of $p$ from $P_r$ to $P_i$ in $\mathcal P$, which is blocked, since $\mathcal P$ is isolated: it creates two parts $A$ and $B$ of $S$ with intersecting convex hulls, and they cross stably by Lemma~\ref{lem:stable}(i). After the move in $\widetilde{\mathcal P}$, the corresponding parts $\widehat A$ and $\widehat B$ contain $A\times\{\tau\}$ and $B\times\{\tau\}$, and both have points at heights $0$ and $1$ (for the part that lost $(p,\tau)$, take $(q,0)$ and $(q,1)$ with $q\in P_r\setminus\{p\}$, which exists because $|P_r|\geq2$).
		
		The sets $\widehat A$ and $\widehat B$ cross stably (Figure~\ref{fig:lifting}(b)). Indeed, let $H=\{(x,t):\langle w,x\rangle+st=c\}$ be a hyperplane that weakly separates them. If $w\neq0$, then the trace of $H$ at height $\tau$, $\{x\in\R^d:\langle w,x\rangle=c-s\tau\}$, weakly separates $A$ and $B$, which is impossible. If $w=0$, then $H$ is horizontal, and a horizontal hyperplane cannot weakly separate two sets that both have points at heights $0$ and $1$.
		
		Thus $\widetilde{\mathcal P}$ is crossing-free and every move creates two parts that cross stably. There are finitely many parts and moves, so by Lemma~\ref{lem:stable}(ii) both facts survive when every point of $\widetilde S$ is moved by a sufficiently small amount; since sets in general position are dense, we can choose such a perturbation $S'$ in general position. The corresponding partition of $S'$ is crossing-free and all its points are immovable, so it is an isolated vertex of $G_k(S')$. Its parts have $2|P_i|\geq4$ points.
	\end{proof}
	
	\begin{corollary}\label{cor:gp-all-d}
		For every $k\geq6$ and every $d\geq3$, there is a finite set $S_d\subset\R^d$ in general position such that $G_k(S_d)$ has an isolated vertex.
	\end{corollary}
	
	\begin{proof}
		For $d=3$, Theorem~\ref{thm:immovable-construction} gives such a set, with an isolated vertex whose parts are pairs. Since the conclusion of Proposition~\ref{prop:gp-lifting} again satisfies its hypotheses, we can apply it $d-3$ times to reach $\R^d$.
	\end{proof}
	

\subsection{Recognizing Immovable Points}
	
	We now study algorithmic aspects of determining whether a point $p\in S$ is immovable.

\begin{proposition}
Let $d\geq 3$ be fixed, let $S\subseteq\mathbb R^d$
be a set of $n$ points, and let
$\mathcal P=\{P_1,\ldots,P_k\}$ be a
$k$-crossing-free partition of $S$.
Given a point $p\in P_l$, one can decide whether
$p$ is immovable in time
\[
O\left(
n^{\lfloor d/2\rfloor^2+\varepsilon}
+k^2\log n
\right),
\]
for any $\varepsilon>0$.
\end{proposition}

\begin{proof}
If $|P_l|=1$, then $p$ is immovable. Hence, we may assume that $|P_l|\geq 2$. For each $i\in[k]$, let $s_i=|P_i|,\qquad
C_i=\operatorname{conv}(P_i)$,
and define
\[
C_i'=\operatorname{conv}(P_i\cup\{p\}),
\qquad i\neq l,
\]
and
\[
C_l^-=\operatorname{conv}(P_l\setminus\{p\}).
\]

Since $\mathcal P$ is crossing-free, moving $p$
from $P_l$ to $P_i$ yields a crossing-free
partition if and only if $C_i'\cap C_j=\emptyset$ for every $j\notin\{i,l\}$, and $C_i'\cap C_l^-=\emptyset$. Thus, deciding whether $p$ is immovable reduces to testing intersections between these convex polytopes.

Let $a=\lfloor d/2\rfloor$.
By the Upper Bound Theorem, the combinatorial
complexity of the convex hull of $m$ points in
$\mathbb R^d$ is $O(m^a)$ (see for example \cite{Mat02}).
Hence,
\[
|C_i|=O(s_i^a),\qquad
|C_i'|=O((s_i+1)^a), \qquad |C_l^-|=O((s_l-1)^a),
\]
where $|C|$ denotes the number of faces of all dimensions of the polytope $C$. 
By a result of Chazelle \cite{Cha93},
the convex hull of $m$ points in $\mathbb R^d$,
for any fixed dimension $d\geq 2$, can be computed
deterministically in time
\[
O\left(m\log m+m^{a}\right).
\]
Since $|P_i|=s_i$ and $\sum_{i=1}^k s_i=n$,
all the convex hulls $C_i$, $C_i'$ and $C_l^-$
can be computed in total time
\[
O\left(
\sum_{i=1}^k
\left(s_i\log s_i+s_i^{a}\right)
\right)=O\left(n\log n+n^{a}\right).
\]

We now use the result of Barba and Langerman \cite{BL14}, which states that, in any fixed
dimension $d$, the intersection of two convex polyhedra $A$ and $B$ can be tested in time
\[
O(\log |A|+\log |B|),
\]
after preprocessing each polyhedron in time $O(|A|^{a+\eta})$, for any $\eta>0$. Taking $\eta=\varepsilon/a$, the preprocessing
time for each of the polytopes associated with
$P_i$ is bounded by
\[
O\left(s_i^{a^2+\varepsilon}\right).
\]
Since $\sum_{i=1}^k s_i=n$, the total
preprocessing time is therefore
\[
O\left(
\sum_{i=1}^k s_i^{a^2+\varepsilon}
\right)
=
O\left(n^{a^2+\varepsilon}\right).
\]

For each $i\neq l$, we perform at most $k-1$
intersection tests to determine whether $p$
can be moved to $P_i$.
Since the combinatorial complexity of each
polytope is polynomial in $n$, every
intersection test takes $O(\log n)$ time. There are at most $(k-1)^2$ such tests, and
hence the total query time is $O(k^2\log n)$. Combining the time required to compute the convex hulls, the preprocessing time, and
the query time, we obtain
\[
O\left(
n\log n+n^a+
n^{a^2+\varepsilon}
+k^2\log n
\right)
=
O\left(
n^{a^2+\varepsilon}
+k^2\log n
\right),
\]
as claimed.
\end{proof}

It is worth noticing that, in dimension three,
the bound in the previous proposition can be
considerably improved.
Indeed, the combinatorial complexity of the
convex hull of $m$ points in $\mathbb R^3$
is $O(m)$, and such a convex hull can be
computed in $O(m\log m)$ time. Moreover, in dimension three, the algorithm of Barba and Langerman \cite{BL14} requires only linear preprocessing time and space, while preserving the logarithmic query time.
Thus, the total time required to compute and preprocess all the convex hulls in the proof
above is $O(n\log n)$. Consequently, for $S\subseteq\mathbb R^3$,
one can decide whether a point $p$ is immovable
in time
\[
O(n\log n+k^2\log n).
\]
    
	\section{Radial $k$-Partitions}\label{sec:radial}

    In this section we study a particular case of $k$-crossing-free partitions. More specifically, we focus on partitions such that the separating planes can be chosen such that they intersect on a fixed point $p$. 
    
    Let $S \subset \R^d$, $p \in \R^d$ and let $\mathcal{P} = \{P_1, \dots, P_k\}$ be a $k$-crossing-free partition of $S$. We say that $\mathcal{P}$ is a \emph{radial $k$-partition} of $S$ with \emph{radial point} $p$, if for every pair of distinct indices $i, j \in [k]$, there exists a hyperplane $H$ passing through $p$ that strictly separates $\conv(P_i)$ and $\conv(P_j)$. As in Section \ref{sec:radial}, in this setting we define our object of study. 

    \begin{definition}\label{def:radial}
		 Let d,k and n be positive numbers and let $S\subset\R^d$ a finite set. The \emph{radial $k$-partitions graph} is subgraph $G_k(S,p)$ of $G_k(S)$, induced by all radial $k$-partitions of $S$ with radial point $p$. Also, we denote by $G_k^{\circ}(S)$ the subgraph of $G_k(S)$ induced by all radial $k$-partitions of $S$, that is, by 
	\[\bigcup_{p \in \R^d} V(G_k(S,p)).\] 

	\end{definition}

    In the following we show that the connectivity of $k$-crossing-free partition graphs is closely related to the radial ones. We start by showing that, for a fixed $k$, any $k$-crossing-free partition is a radial one in sufficiently high dimensions.  

    \begin{theorem}\label{thm:radialHighDim}
		Let $N = \binom{k}{2}$ and $d \ge N$. If $S \subset \R^d$ is finite, then every $k$-crossing-free partition of $S$ is a radial $k$-partition for some radial point $p \in \R^d$.
	\end{theorem}
	
	\begin{proof}
		Let $\mathcal{P} = \{P_1, \dots, P_k\}$ be a $k$-crossing-free partition of $S$ and $\pi_{\mathcal{P}}:\R^d\to\R^N$ a separating map of $S$. Recall that a separating map is constructed with $N$ vectors $u_{ij}$ and numbers $c_{ij}$. Since $d\ge N$, these vectors can be chosen linearly independent in the same way we already checked in Section~\ref{section:crossing_free}. Then the linear system
		\[
		\langle u_{ij}, p \rangle = c_{ij}, \qquad 1 \le i < j \le k,
		\]
		has a solution $p \in \R^d$. For each pair $i < j$, the hyperplane $\{ x : \langle u_{ij}, x \rangle = c_{ij} \}$ passes through $p$ and strictly separates $\conv(P_i)$ and $\conv(P_j)$. Therefore $\mathcal{P}$ is a radial $k$-partition with radial point $p$.
	\end{proof}
	
    As a direct consequence of Theorems \ref{thm:reduction} and \ref{thm:radialHighDim}, we get the next result.
	
	\begin{theorem}\label{thm:radialGeneral}
		Let $N = \binom{k}{2}$. The following statements are equivalent.
		\begin{enumerate}
			\item[(i)] For every $d \ge 1$ and every finite $S \subset \R^d$, the graph $G_k(S)$ is
			connected.
			\item[(ii)] For every finite $T \subset \R^N$, the graph $G_k^{\circ}(T)$ is connected.
		\end{enumerate}
	\end{theorem}

    Theorem \ref{thm:radialGeneral} can be interpreted as follows. For a fixed $k$ and sufficiently large dimension $d$, we have enough freedom to place the separating planes such that both definitions are equivalent.
    \medskip

    Since the radial $k$-partitions depends on the chosen radial point, it is good to know under which conditions the graph $G_k(S,p)$ is nonempty. The following proposition give us a necessary condition for this.

    \begin{proposition}\label{prop:nonempty}
		Let $p \in \R^d \setminus S$, and let $m$ be the number of distinct open rays from $p$
		that contain points of $S$. If $2 \le k \le m$, then $G_k(S,p) \neq \emptyset$.
	\end{proposition}
	\begin{proof}
		Let $\rho(s) = (s-p)/\|s-p\|$ be the radial projection of $s \in S$ onto the unit sphere $\mathbb{S}^{d-1}$, and let $u_1, \dots, u_m$ be distinct points of $\rho(S)$ corresponding to the $m$ different rays. For sites $c_1, \dots, c_k \in \R^d$, consider their Voronoi diagram on $\mathbb{S}^{d-1}$ with respect to the inner product: the cell of $c_i$ consists of the points $x \in \mathbb{S}^{d-1}$ with $\langle x, c_i \rangle \ge \langle x, c_j \rangle$ for all $j \neq i$. The cells of $c_i$ and $c_j$ lie on opposite sides of  the great circle
		\[
		\{ x \in \mathbb{S}^d : \langle x, c_i - c_j \rangle = 0 \},
		\]
		which is the intersection of $\mathbb{S}^{d-1}$ with a plane through the origin.
		
		Fix a vector $a \in \R^d$ with $\langle u_r, a \rangle \neq 0$ for all $r \in [m]$. It exists because it only has to avoid finitely many planes. Now, for $t > 0$ let
		\[
		c_i = u_i + i\,t\,a, \qquad i \in [k].
		\]
		For $r \in [m]$ and $i \neq j$,
		\[
		\langle u_r, c_i - c_j \rangle
		= \langle u_r, u_i - u_j \rangle + (i-j)\,t\,\langle u_r, a \rangle
		\]
		is an affine function of $t$ with nonzero slope, so it vanishes for at most one value of $t$. Moreover, $\langle u_i, c_i - c_j \rangle \to 1 - \langle u_i, u_j \rangle > 0$ as $t \to 0$. Hence we can choose $t > 0$ small enough for all $r \in [m]$ and $i \neq j$, such that
		\[
		\langle u_i, c_i - c_j \rangle > 0
		\quad\text{and}\quad
		\langle u_r, c_i - c_j \rangle \neq 0 .
		\]
		In particular $c_i \neq c_j$ for $i \neq j$. Then every point of $\rho(S)$ lies in the interior of exactly one cell, and the cell of $c_i$ contains $u_i$. Let
		\[
		P_i = \{ s \in S : \rho(s) \text{ lies in the cell of } c_i \}, \qquad i \in [k].
		\]
		Notice that these sets are nonempty and partition $S$.
		
		Let $i \neq j$ and $w = c_i - c_j \neq 0$. For $s \in S$ we have $\langle s - p, w \rangle = \|s - p\| \, \langle \rho(s), w \rangle$, so $\langle s - p, w \rangle > 0$ for $s \in P_i$ and $\langle s - p, w \rangle < 0$ for $s \in P_j$. Hence the plane through $p$ with normal $w$ strictly separates $P_i$ and $P_j$, and consequently $\conv(P_i)$ and $\conv(P_j)$. Therefore $\mathcal{P} = \{P_1, \dots, P_k\}$ is a crossing-free, radial $k$-partition with radial point $p$.
	\end{proof}

    Given a set $S\subset\R^d$, we say that a point $x \in \R^3$ is \emph{generic} if it lies on no line $\ell(a,b)$ with $a, b \in S$ distinct. If $x$ is generic, then $x \notin S$, and the $n$ points of $S$ lie on $n$ distinct rays from $x$. Since $k < n$, Proposition~\ref{prop:nonempty} gives $G_k(S,x) \neq \emptyset$. 
    \medskip
    
    Although Corollary \ref{cor:gp-all-d} and Theorem \ref{thm:radialGeneral} imply that we cannot expect connectivity for radial $k$-partitions in general, the rest of the section focuses on showing that, unlike $k$-crossing-free partition graphs, radial $k$-partition graphs are always connected for generic radial points on dimension $3$. For this, we introduce a way of ``projecting'' different from the linear one used in previous sections. 
    \smallskip
    
    Let $\mathcal{P}$ be a radial $k$-partition of $S$ with a radial point $p$, and let $\mathbb S^{d-1}$ be a sphere centered at $p$. Let $\rho \colon \R^d\setminus\{p\} \to \mathbb S^{d-1}$ be the natural projection of $S$ onto $\mathbb S^{d-1}$. Since any pair of parts can be separated by a hyperplane passing through $p$, the image $\rho(\mathcal{P})$ is a $k$-crossing-free partition of $\rho(S)$ on $\mathbb S^{d-1}$ in the standard spherical geometry of $\mathbb S^{d-1}$. Conversely, if $\mathcal{P}$ is a partition of $S\subset\R^{d}$ such that its projection on a sphere centered at some point $p$ is a $k$-crossing-free partition in such a way that different parts of the partition are contained in different open hemispheres, then $\mathcal{P}$ is a radial $k$-partition of $S$ with radial point $p$. 
	
	\begin{figure}[h!]
		\centering
		\scalebox{1}{\input{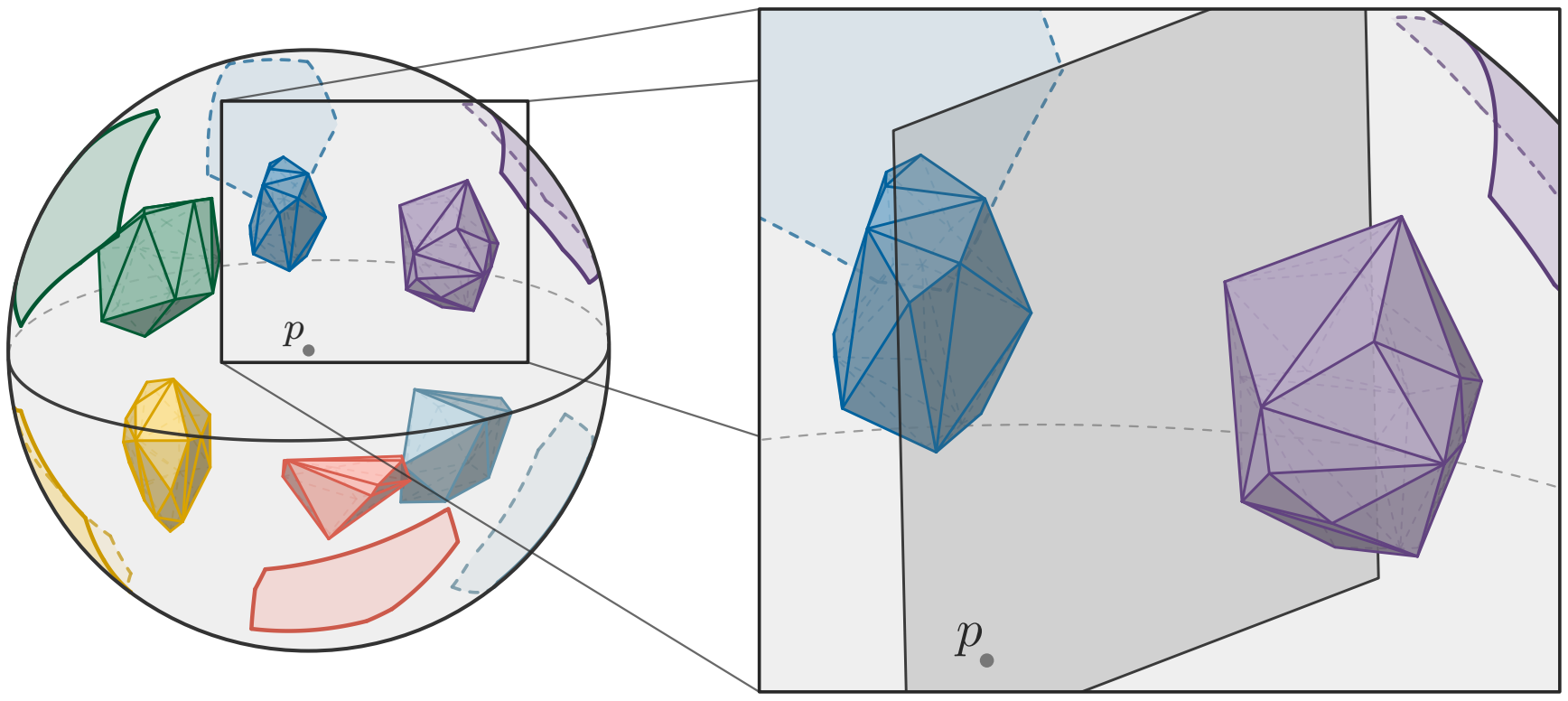}}
		\caption{Projection of a radial partition $\mathcal{P}$ in $\R^3$ onto the sphere $\mathbb{S}^2$. The separating planes contain the radial point $p$. This is exemplified in the zoomed-in square.}
		\label{someshadows}
	\end{figure}
	
    As a consequence, for a fixed generic point $p \in \R^d \setminus S$, it suffices to work with point sets on the sphere $\mathbb{S}^{d-1}$ centered at $p$ with the additional condition that each part lies in an open hemisphere of $\mathbb{S}^{d-1}$. Then, from now on, when we refer to $k$-crossing-free partitions of sets in $\mathbb{S}^{d-1}$, we only consider spheres centered in generic points with respect to that set and parts satisfying that condition.
	
    Consider a $k$-crossing-free partition $\mathcal{P} = \{P_1,\dots,P_k\}$ of $S\subset \mathbb{S}^d$, an hyperplane $H$ passing through the center of $S$ and an open hemisphere $H^+ \subset \mathbb{S}^{d}$ delimited by $H$. Let $\Pi\cong \R^{d}$ be the affine hyperplane tangent to $\mathbb{S}^d$ parallel to $H$. Observe that if $\varphi \colon H^+ \to \Pi$ is the central projection, it will map  $H^+$ bijectively onto $\Pi$, sending great-circle arcs to segments and spherical convex hulls to convex hulls. Next, we list some useful conditions that are met for all $P_i\in \mathcal{P}$:
	\begin{enumerate}
		\item[(i)] $x\in\conv(P_i)\cap H^+$ is a vertex $\iff$ $\varphi(x)\in\varphi(\conv(P_i)\cap H^+)$ is a vertex.
		\item[(ii)] $\conv(P_i)\subset H^+$ $\iff$ $\varphi(\conv(P_i)\cap H^+) = \conv(\varphi(P_i))$.
		\item[(iii)] $\varphi(\conv(P_i)\cap H^+)$ contains no lines.
	\end{enumerate}
	It is worth recalling that we are only considering parts contained in open hemispheres for the spherical setting. This implies that there is no $\conv(P_i)$ containing two antipodal points and therefore (iii) is satisfied.
	\medskip

    With the projections $\Pi$ and $\varphi$ established, we are ready to start our connectivity proof for dimension $3$. The general strategy is to carry our partitions through these projections and use some planar facts to manipulate them while always maintaining the radial $k$-partition condition on the domain.
    
    To start, for a finite set $S\subset \R^d$ write $\dist(x, S) = \min\{\lVert x-c\rVert:c\in \conv(S)\}$, for all $x\in\R^d$. 
	
	\begin{lemma}\label{lemma:maxDist}
		If $y\in\R^d\setminus\conv(S)$ and $z\in \conv(S\cup\{y\})$ is a point distinct from $y$, then $\dist(z, S) < \dist(y, S)$.
	\end{lemma}
	\begin{proof}
		Since $\conv(S)$ is compact and $y \notin \conv(S)$, there is a point $c_y \in \conv(S)$ with $0<\lVert y - c_y \rVert = \dist(y, S)$. On the other hand, as $z \in \conv(S \cup \{y\})$, we can write $z = \mu y + (1-\mu)c$ with $c\in\conv(S)$ and $0\le\mu\le 1$. Moreover $\mu < 1$, since $z \neq y$. Now consider the point $w = \mu c_y + (1-\mu) c\in\conv(S)$. Subtracting and taking norms we obtain
		\[
		z - w = \bigl(\mu y + (1-\mu) c\bigr) - \bigl(\mu c_y + (1-\mu) c\bigr)
		= \mu\,(y - c_y),
		\]
		\[
		\lVert z - w \rVert = \mu\, \lVert y - c_y \rVert = \mu\, \dist(y, S).
		\]
		Therefore $\dist(z, S) \le \lVert z - w \rVert = \mu\, \dist(y, S) < \dist(y, S)$, since $\mu < 1$ and $\dist(y, S) > 0$.
	\end{proof}

    \begin{lemma}\label{lemma:plumpS2}
		Let $S \subset \mathbb{S}^2$, and let $\mathcal{P} = \{P_1, \dots, P_k\}$ be a $k$-crossing-free partition of $S$. If $H^+$ is an open hemisphere containing $P_1$ with $H^+ \cap (S \setminus P_1) \neq \emptyset$, then there exists $x \in H^+ \cap (S \setminus P_1)$ such that
		\[
		\conv(P_1 \cup \{x\}) \cap \conv(P_i \setminus \{x\}) = \emptyset
		\]
		for all $i \in [k] \setminus \{1\}$.
	\end{lemma}
	
	\begin{proof}
		As before, let $\varphi \colon H^+ \to \Pi$ be the central projection onto an affine plane tangent to $\mathbb{S}^2$ parallel to the delimiter hyperplane $H$ of $H^+$. Write $C_i = \conv(P_i)$ and $M = \{ m \in [k] \setminus \{1\} : P_m \cap H^+ \neq \emptyset \}$. The set $M$ is nonempty, since $H^+ \cap (S \setminus P_1) \neq \emptyset$. Also let $C_1' = \varphi(C_1)$ and $D_m = \varphi(C_m \cap H^+)$ for all $m \in M$.
		
		For $y \in \Pi$, let $R(y) = \conv(C_1' \cup \{y\})$. Since $C_1'$ is compact and the sets $D_m$ are closed and disjoint from it, the minimum
		\[
		d = \min_{m \in M} \operatorname{dist}(D_m, C_1') > 0
		\]
		is attained at some $y_0 \in D_l$. By Lemma \ref{lemma:maxDist}, $R(y_0) \cap D_l = \{y_0\}$ and $R(y_0) \cap D_m = \emptyset$ for every $m \in M \setminus \{l\}$. If $y_0$ is a vertex of $D_l$, we are done by taking $x = \varphi^{-1}(y_0)$. Otherwise, $y_0$ lies in the relative interior of an edge $E$ of $D_l$. By (iii), $D_l$ is not an unbounded line, so $E$ is a segment or a ray. In either case, $E$ has an endpoint $u$, which is a vertex of $D_l$.
		
		Let $c_0 \in C_1'$ be the point nearest to $y_0$. Since $\dist$ restricted to $E$ attains its minimum at the relative interior point $y_0$, the line $L$ containing $E$ is orthogonal to $[y_0, c_0]$. Hence $C_1'$ lies in the open half-plane $L^+$ bounded by $L$ that contains $c_0$ (see Figure \ref{fig:lemmaPlump}).
		
		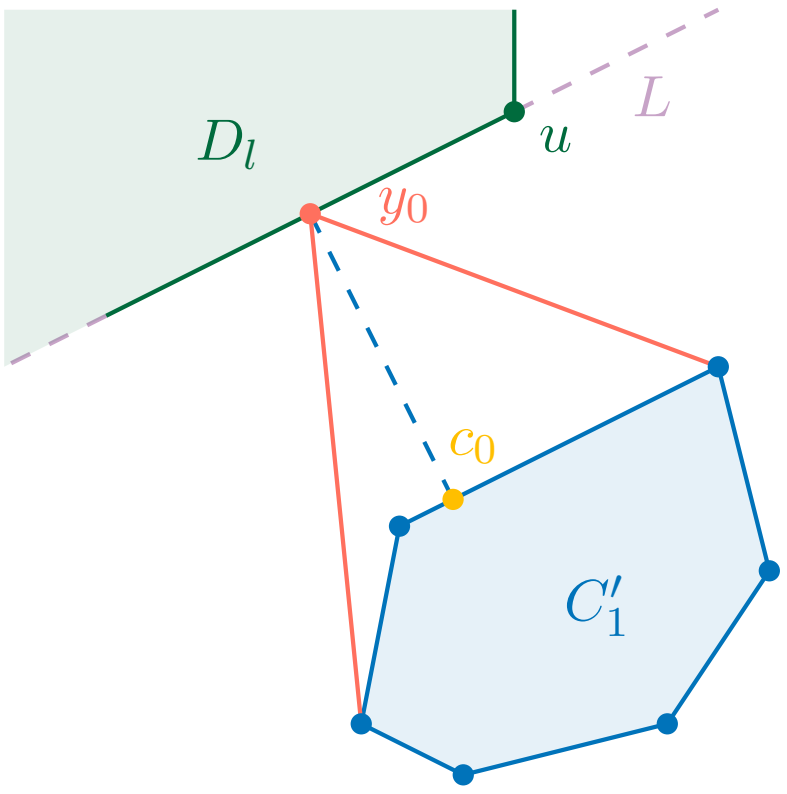
\begin{figure}[H]
			\centering
			\begin{tikzpicture}[x=.6pt, y=.6pt,
				pen/.style={line width=0.8pt},
				ipedash/.style={dash pattern=on 4pt off 4pt},
				lbl/.style={inner sep=0pt, anchor=base west, font=\normalsize}]
				
				\def\mk#1#2{\fill[#1] #2 circle[radius=2pt];}
				
				\draw[lila, pen, ipedash] (160,672) -- (128,656);
				\draw[lila, pen, ipedash] (288,736) -- (352,768);
				
				\mk{azulobscuro}{(272,528)}
				\mk{azulobscuro}{(336,544)}
				\mk{azulobscuro}{(368,592)}
				
				\draw[azulobscuro, pen, ipedash] (224,704) -- (268.8,614.4);
				\draw[coral, pen] (224,704) -- (352,656);
				\mk{azulobscuro}{(352,656)}
				
				\path[draw=azulobscuro, pen, fill=azulobscuro, fill opacity=0.1]
				(352,656) -- (252,606) -- (240,544) -- (272,528)
				-- (336,544) -- (368,592) -- (352,656);
				\mk{azulobscuro}{(252,606)}
				
				\draw[coral, pen] (224,704) -- (240,544);
				\mk{azulobscuro}{(240,544)}
				\mk{oro}{(268.8,614.4)}
				
				\node[lbl, text=coral]       at (244.7798,704.1494)  {$y_0$};
				\node[lbl, text=verdebosque] at (295.35372,723.4873) {$u$};
				\node[lbl, text=oro]   at (266.9567,628.4314)  {$c_0$};
				\node[lbl, text=azulobscuro]    at (303.272,576.5036)   {$C'_1$};
				\node[lbl, text=verdebosque] at (187.6243,720.96876) {$D_l$};
				
				\mk{verdebosque}{(288,736)}
				
				\node[lbl, text=lila] at (324.73622,734.61882) {$L$};
				
				\fill[verdebosque, fill opacity=0.1] (128,656) -- (288,736) -- (288,768) -- (128,768) -- cycle;
				\draw[verdebosque, pen] (160,672) -- (288,736);
				\draw[verdebosque, pen] (288,736) -- (288,768);
				
				\mk{coral}{(224,704)}
			\end{tikzpicture}
			\caption{Choice of $y_0$ in the proof of Lemma \ref{lemma:plumpS2}. In fact, the two necessary conditions for this selection are $y_0$ being on an edge of some $D_l$ and $R(y_0)\cap D_m = \emptyset$ for any $m\in M\setminus\{l\}$.}
			\label{fig:lemmaPlump}
		\end{figure}
		
		For $t \in [0,1]$, let $y_t = (1-t)y_0 + tu$ and $R_t = R(y_t)$. Since $R_t \setminus \{y_t\} \subset L^+$, we have $R_t \cap D_l = \{y_t\}$ for every $t \in [0,1]$. Let
		\[
		T = \{t \in [0,1] : R_t \cap D_m \neq \emptyset \text{ for some } m \in M \setminus \{l\}\}.
		\]
		Since the map $t \mapsto \operatorname{dist}(R_t, D_m)$ is continuous, $T$ is closed. Moreover, $0 \notin T$, because $R(y_0) \cap D_m = \emptyset$ for every $m \in M \setminus \{l\}$.
		
		If $T = \emptyset$, then $R(u) \cap D_l = \{u\}$ and $R(u) \cap D_m = \emptyset$ for every $m \in M \setminus \{l\}$, and we are done by taking $x = \varphi^{-1}(u)$.
		
		Otherwise, let $t^* = \min T > 0$, $y = y_{t^*}$, and $R = R_{t^*}$. Let $a, b \in C_1'$ be the points where the supporting lines of $R$ through $y$ touch $C_1'$, so that $R = C_1' \cup \conv\{a, b, y\}$.
		
		Notice that $D_m \cap \operatorname{int}(R) = \emptyset$ for every $m \in M$. Indeed, if $z \in D_m \cap \operatorname{int}(R)$, then there is $t_0<t^*$ with $R_{t_0}$ containing $z$ in its boundary, contradicting the minimality of $t^{*}$. Hence every point where $R$ meets some $D_m$ lies on $[a,y]$ or $[b,y]$, but not both. Without loss of generality, we assume that there is a point in $[a,y]$.
		
		Let $x'$ be the point of $[a,y] \cap \left( \bigcup_{m \in M} D_m \right)$ closest to $a$ and $i \in M$ be such that $x' \in D_i$. Then $x'$ is a vertex of $D_i$, since $D_m \cap \operatorname{int}(R) = \emptyset$ for every $m \in M$. Also, we have that $R(x') \subseteq R$.
		
		Finally, we show that $R(x') \cap D_i = \{x'\}$ and $R(x') \cap D_m = \emptyset$ for every $m \in M\setminus \{i\}$. Let $m \in M$, and suppose that $z \in R(x') \cap D_m$ is a point distinct from $x'$. If $z \in [a, x']$, this contradicts the choice of $x'$ as the point closest to $a$. If $z\in R(x')\setminus[a,x']$, this contradicts that $z\not\in [b,y]$ or $z\not\in\operatorname{int}(R)$. Therefore, we can take $x = \varphi^{-1}(x')$ as the desired point.
	\end{proof}
	
	Since an edge of our graph $G_k(S, p)$ corresponds to moving a point from one part to another, transitioning between vertices can be viewed as enlarging one part while reducing another, while maintaining the required intersection conditions. Suppose $S \subset \mathbb{S}^2$ and $\mathcal{P} = \{P_1, \dots, P_k\}$ is a $k$-crossing-free partition of $S$. Let $H^+$ be an open hemisphere containing $P_1$, and assume there exist other parts $P_i \neq P_1$ such that $\vert{}P_i\vert{} > 1$ and $P_i \cap H^+ \neq \emptyset$. We refer to the following result as the ``corruption lemma'' because it ensures that $P_1$ can always be enlarged while preserving the $k$-crossing-free partition property, either by taking an available point from one of these parts or by sending some of the obstructing singleton parts to take the point and after that, take a point from them. This is done to keep the number of parts.
	
\begin{figure}[H]
		\centering
		\begin{tikzpicture}[x=.6pt, y=.6pt,scale=.9, transform shape,
			pen/.style={line width=0.8pt},
			lbl/.style={inner sep=0pt, anchor=base west, font=\normalsize}]
			
			\def\mk#1#2{\fill[#1] #2 circle[radius=2pt];}
			
			\mk{azulobscuro}{(96,544)}
			\mk{azulobscuro}{(160,528)}
			\mk{azulobscuro}{(80,624)}
			\node[lbl, text=azulobscuro] at (130,580) {$C'_1$};
			\node[lbl, text=azulobscuro] at (116.707,662.299) {$a$};
			\node[lbl, text=azulobscuro] at (214.476,564.419) {$b$};
			\path[fill=azulobscuro, fill opacity=0.1, draw=azulobscuro, pen] (96,544) -- (160,528) -- (208,560) -- (192,624) -- (128,656) -- (80,624) -- cycle;
			\path[fill=verdebosque, fill opacity=0.1] (192,768) -- (208,704) -- (272,672) -- (320,704) -- (320,768) -- cycle;
			\path[draw=verdebosque, pen] (192,768) -- (208,704) -- (272,672) -- (320,704);
			\mk{verdebosque}{(272,672)}
			\path[draw=coral, pen] (208,704) -- (128,656);
			\path[draw=coral, pen] (208,704) -- (208,560);
			\mk{oro}{(160,656)}
			\mk{oro}{(176,672)}
			\path[draw=oro, pen] (160,656) -- (208,704);
			\mk{verdebosque}{(208,704)}
			\mk{azulobscuro}{(208,560)}
			\node[lbl, text=oro] at (170,648) {$\{y_1\}$};
			\node[lbl, text=oro] at (140,690.137) {$\{y_2\}$};
			\node[lbl, text=verdebosque] at (190,710.881) {$y$};
			\node[lbl, text=verdebosque] at (250,720) {$D_i$};
			\path[draw=oro, pen] (192,624) -- (160,656) -- (128,656);
			\mk{azulobscuro}{(128,656)}
			\mk{azulobscuro}{(192,624)}
			
			\begin{scope}[shift={(255,0)}]
				\mk{azulobscuro}{(96,544)}
				\mk{azulobscuro}{(160,528)}
				\mk{azulobscuro}{(80,624)}
				\node[lbl, text=azulobscuro] at (130,580) {$C'_1$};
				\node[lbl, text=azulobscuro] at (116.707,662.299) {$a$};
				\node[lbl, text=azulobscuro] at (214.476,564.419) {$b$};
				\path[fill=azulobscuro, fill opacity=0.1, draw=azulobscuro, pen] (96,544) -- (160,528) -- (208,560) -- (192,624) -- (128,656) -- (80,624) -- cycle;
				\path[fill=verdebosque, fill opacity=0.1] (192,768) -- (272,672) -- (320,704) -- (320,768) -- cycle;
				\path[draw=verdebosque, pen] (192,768) -- (272,672) -- (320,704);
				\mk{verdebosque}{(272,672)}
				\mk{oro}{(160,656)}
				\mk{oro}{(176,672)}
                \mk{oro}{(208,704)}
				\path[draw=oro, pen] (176,672) -- (208,704);
				\mk{oro}{(208,704)}
				\mk{azulobscuro}{(208,560)}
				\node[lbl, text=oro] at (170,648) {$\{y_1\}$};
				\node[lbl, text=oro] at (140,690.137) {$\{y_2\}$};
				\node[lbl, text=oro] at (190,710.881) {$y$};
				\node[lbl, text=verdebosque] at (250,720) {$D_i$};
				\mk{azulobscuro}{(128,656)}
				\mk{azulobscuro}{(192,624)}
			\end{scope}
			
			\begin{scope}[shift={(200,0)}]   
				\mk{azulobscuro}{(400,544)}
				\mk{azulobscuro}{(464,528)}
				\mk{azulobscuro}{(384,624)}
				\node[lbl, text=azulobscuro] at (410,580) {$C'_1\cup\{y_1\}$};
				\node[lbl, text=azulobscuro] at (420.707,662.299) {$a$};
				\node[lbl, text=azulobscuro] at (518.476,564.419) {$b$};
				\mk{verdebosque}{(576,672)}
				\mk{azulobscuro}{(464,656)}
				\mk{oro}{(480,672)}
				\mk{oro}{(512,704)}
				\mk{azulobscuro}{(512,560)}
				\node[lbl, text=azulobscuro] at (474.14,652) {$y_1$};
				\node[lbl, text=oro] at (488.034,668.381) {$\{y_2\}$};
				\node[lbl, text=oro] at (496.812,715) {$\{y\}$};
				\node[lbl, text=verdebosque] at (550,720) {$D_i\setminus \{y\}$};
				\mk{azulobscuro}{(432,656)}
				\mk{azulobscuro}{(496,624)}
				\path[fill=azulobscuro, fill opacity=0.1, draw=azulobscuro, pen] (464,656) -- (432,656) -- (384,624) -- (400,544) -- (464,528) -- (512,560) -- (496,624) -- cycle;
				\path[fill=verdebosque, fill opacity=0.1] (624,768) -- (624,704) -- (576,672) -- (512,768) -- cycle;
				\path[draw=verdebosque, pen] (624,704) -- (576,672) -- (512,768);
			\end{scope}
		\end{tikzpicture}
		\caption{Lemma \ref{lemma:corrupS2} example. Here, we first add $y=y_3$ to $\{y_2\}$, then add $y_2$ to $\{y_1\}$ and finally $y_1$ to $C'_1$. All changes are made without generating new crossings.}
		  \label{Figure:corruption}
	\end{figure}
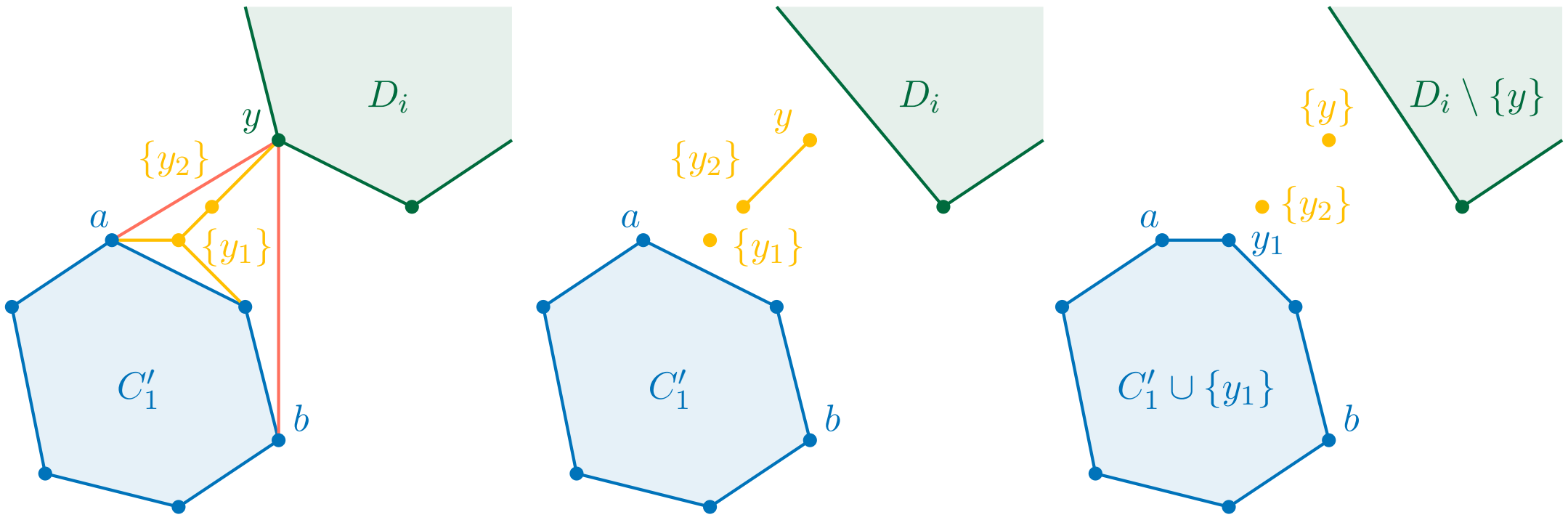

	\begin{lemma}\label{lemma:corrupS2}
		Let $S\subset \mathbb{S}^2$, $n = |S|$ and $\mathcal{P} = \{P_1,\dots,P_k\}$ a $k$-crossing-free partition of $S$. If $H^+$ is an open hemisphere containing $P_1$ and $H^+ \cap P_j \neq \emptyset$, for some $|P_j| > 1$, then there exists an element $x\in H^+\cap (S\setminus P_1)$ and a $\mathcal{P}\mathcal{Q}$-path, with $\mathcal{Q} = \{Q_1,\dots,Q_k\}$, such that $Q_1 = P_1\cup \{x\}$.
	\end{lemma}
	\begin{proof}
		As in Lemma \ref{lemma:plumpS2}, we work with the central projection $\varphi:H^+\to\Pi$. Write $C_i=\conv(P_i)$ and $M=\{m\in [k]\setminus\{1\}:P_m\cap H^+\neq\emptyset\}$. $M$ is nonempty by hypothesis. Also, let $C_1'=\varphi(C_1)$ and $D_m=\varphi(C_m\cap H^+)$ for all $m\in M$.
		
		Let $I = \{i \in M : |P_i| > 1\}$ and $J = \{j \in M : |P_j| = 1\}$. Again, $I\neq\emptyset$ by hypothesis. Applying Lemma \ref{lemma:plumpS2} to $S' = P_1 \cup \left( \bigcup_{i \in I} P_i \right)$ and partition $\mathcal{P}' = \{P_1\} \cup \{P_i:i \in I\}$, we obtain a point $x' \in S'$ such that
		\[
		\conv(P_1 \cup \{x'\}) \cap \conv(P_i \setminus \{x'\}) = \emptyset
		\]
		for all $i \in I$. Let $y = \varphi(x')$, $R = \conv(C_1' \cup \{y\})$ and consider $a,b\in C_1'$ the points where the supporting lines of $R$ through $y$ touch $C_1'$. If $R\cap D_j=\emptyset$, for all $j\in J$, we construct $\mathcal{Q}$ simply by taking $x = x'$ and moving it to $P_1$, completing the proof.
		
		Assume now that $R \cap D_j \not=\emptyset$ for some $j\in J$ (see Figure \ref{Figure:corruption}).  Apply Lemma \ref{lemma:plumpS2} to $S' = P_1 \cup \left( \bigcup_{j \in J} P_j\cap \varphi^{-1}(R)\right)$ and partition $\mathcal{P}' = \{P_1\} \cup \{P_j:P_j\cap\varphi^{-1}(R)\neq\emptyset \text{ and } j \in J\}$ to get an element $x_1\in S'$ such that
		\[
		\conv(P_1 \cup \{x_1\}) \cap \conv(P_j \setminus \{x_1\}) = \emptyset.
		\]
		Let $y_1=\varphi(x_1)$ and $R_1 = \conv(C_1'\cup\{y_1\})$. Since $R_1\subset R$, we have that $R_1\cap D_m=\emptyset$ for all $m$, except for the $D_m$ which only contains $y_1$. Consider the segment $[y_1,y]$ and the elements (if any) $y_1,\dots,y_m = y$ of $[y_1,y]\cap \varphi(S)$ ordered from $y_1$ to $y$.
		
		To finish, for each $i \in [m-1]$ we construct $\mathcal{P}_{i+1}$ by moving $\varphi^{-1}(y_{m-i+1})$ from its current part to the part consisting of $\varphi^{-1}(y_{m-i})$. Notice that at each step we do not generate new intersections, since all changes occur inside $\varphi^{-1}(R)$. Finally, taking $x =\varphi^{-1}(y_1)$ and moving it to $P_1$ yields the required partition $\mathcal{Q} = \mathcal{P}_{m+1}$.
	\end{proof}
	
    It is worth noting that the proofs of Lemmas \ref{lemma:plumpS2} and \ref{lemma:corrupS2} rely on planar arguments, and consequently, their planar counterparts hold for $k$-crossing-free partitions. Moreover, both results remain valid if we relax the definition of $k$-crossing-free partitions to allow the closed sets to be unbounded (even if they contain lines), as long as we ask for the sets to be polygonal and with all their edges having an endpoint. In addition, the planar version of Lemma \ref{lemma:corrupS2} plays a complementary role to Lemma \ref{lemma:dejar_solo}: repeatedly applying this lemma to a fixed part $P_i$ yields a $k$-crossing-free partition where $|P_j| = 1$ for all $j \neq i$. 
	
	\begin{theorem}\label{thm:radialKfixedPoint}
		If $S\subset \R^3$ and $p\in\R^3$ a generic point, then $G_k(S,p)$ is connected.
	\end{theorem}
	\begin{proof}
		As previously established, we assume without loss of generality that $S \subset \mathbb S^2$ and consider its $k$-crossing-free partitions under the geometry of $\mathbb S^2$. For each great circle $H$, let $v_{H}$ and $-v_{H}$ be its respective direction vectors and let $Z = \{v_{H}\in \mathbb{S}^2: H\cap S\neq\emptyset\}$.
		
		Let $\mathcal{P}$ be a $k$-crossing-free partition of $S$, and fix two distinct indices $\alpha, \beta \in [k]$. Since $Z$ is a finite union of great circles, we can choose $v_{H_1}\in \mathbb{S}^2\setminus Z$ and its associated great circle $H_1$, such that it strictly separates $\operatorname{conv}(P_\alpha)$ and $\conv(P_\beta)$. Then we can build a path from $\mathcal{P}$ to a partition $\mathcal{P}_2$ satisfying $|P_\gamma| = 1$, for all $\gamma \in [k] \setminus \{\alpha, \beta\}$, by repeatedly applying Lemma \ref{lemma:corrupS2}. 
		
		Let $v_{H_2}\in \mathbb{S}^2\setminus Z$ and let $H_2$ be its respective great circle. Since $H_2$ does not contain elements of $S$, we can fix an index $\gamma \in [k]$ such that $P_\gamma\in \mathcal{P}_2$ is contained in one open hemisphere $H_2^+$ bounded by $H_2$. Again, by repeatedly applying Lemma \ref{lemma:corrupS2} we get a partition $\mathcal{P}_3$ such that $\conv(P_i)\cap H_2=\emptyset$, for all $i\in [k]$.
		
		At this point, $\mathcal{P}_3$ can be treated as two partitions, each on one side of $H_2$. Moreover, after applying the central projection $\varphi$ on one side, we get that each $\varphi(\conv(P_i))$ is compact. Then we can apply Theorem \ref{thm:plane_conn} to reach any partition on each side. As a consequence, given any partition $\mathcal{P}_4$ such that none of its parts intersects $H_2$, we have a path from $\mathcal{P}_3$ to $\mathcal{P}_4$.
		
		Therefore $G_k(S,p)$ is connected, since we exhibit a path from $\mathcal{P}$ to a fixed partition $\mathcal{P}_4$.
	\end{proof}
	
	Next, we establish that $G_k^{\circ}(S)$ is always connected for $d=3$, despite each $G_k(S,p)$ is always connected for generic points only. For this, we show a lemma on radial $k$-partitions for any dimension $d$. This one relates radial $k$-partitions with distinct radial points, which let us only consider generic radial points.
	
	\begin{lemma}\label{lemma:open}
		For every $p \in \R^d$ there is $\varepsilon > 0$ such that
		$V(G_k(S,p)) \subseteq V(G_k(S,q))$ for every $q \in B_\varepsilon(p)$.
	\end{lemma}
	
	\begin{proof}
		Let $\mathcal{P}$ be a radial $k$-partition with radial point $p$, and let $i \neq j$. There is a unit vector $u$ such that $\langle u, x - p \rangle > 0$ for $x \in \conv(P_i)$ and $\langle u, x - p \rangle < 0$ for $x \in \conv(P_j)$. Since these hulls are compact, there is $\eta_{ij} > 0$ with $\langle u, x - p \rangle \ge \eta_{ij}$ on $\conv(P_i)$ and $\langle u, x - p \rangle \le -\eta_{ij}$ on $\conv(P_j)$. If $\lVert q - p \rVert < \eta_{ij}$, then
		\[
		\langle u, x - q \rangle = \langle u, x - p \rangle - \langle u, q - p \rangle,
		\]
		which is positive on $\conv(P_i)$ and negative on $\conv(P_j)$. So the plane through $q$ with normal $u$ strictly separates $\conv(P_i)$ and $\conv(P_j)$. Let $\varepsilon_{\mathcal{P}}$ be the minimum of the $\eta_{ij}$ over all pairs. If $G_k(S,p) = \emptyset$, there is nothing to prove. Otherwise, $G_k(S,p)$ has finitely many vertices, and $\varepsilon = \min_{\mathcal{P} \in V(G_k(S,p))} \varepsilon_{\mathcal{P}} > 0$ works.
	\end{proof}
	
	The following theorem relies on, given two partitions $\mathcal{P}$ and $\mathcal{Q}$, constructing a $(\mathcal{P}\mathcal{Q})$-path passing through vertices in the graphs of generic points.

	\begin{theorem}\label{thm:radialConnectedness}
		If $S \subset \R^3$, then $G_k^{\circ}(S)$ is connected.
	\end{theorem}
	
	\begin{proof}
		
		Let $\mathcal{P} \in V(G_k(S,p))$ and $\mathcal{Q} \in V(G_k(S,q))$ for some $p, q \in \R^3$. By Lemma~\ref{lemma:open}, there are $\varepsilon_p, \varepsilon_q > 0$ such that $\mathcal{P} \in V(G_k(S,x))$ for every $x \in B_{\varepsilon_p}(p)$, and $\mathcal{Q} \in V(G_k(S,x))$ for every $x \in B_{\varepsilon_q}(q)$. Since a finite union of lines and planes has empty interior, we may choose a generic point $p' \in B_{\varepsilon_p}(p)$. On the other hand, for each line $\ell = \ell(a,b)$, a segment $[p', x]$ can meet $\ell$ only if $x$ lies in the plane $\operatorname{aff}(\ell \cup \{p'\})$. Then, we can choose a generic point $q' \in B_{\varepsilon_q}(q)$ outside these finitely many planes. Moreover, every point of $[p', q']$ is generic.
		
		Let $\gamma(t) = (1-t)p' + tq'$ for $t \in [0,1]$. For each $t \in [0,1]$, Lemma~\ref{lemma:open} gives $\varepsilon_t > 0$ such that $V(G_k(S,\gamma(t))) \subseteq V(G_k(S,x))$ for every $x \in B_{\varepsilon_t}(\gamma(t))$. Notice that the sets 
		\[ U_t = \gamma^{-1}\bigl(B_{\varepsilon_t}(\gamma(t))\bigr)\]
		form an open cover of the compact interval $[0,1]$. Now, let $\delta > 0$ be a Lebesgue number of this cover, and choose $0 = s_1 < \dots < s_N = 1$ with $s_j - s_{j-1} < \delta$ for all $j \in [N]\setminus\{1\}$. Then each interval $[s_{j-1}, s_j]$ is contained in some $U_{t_j}$. Since $\gamma(t_j)$ is a generic point, we may choose
		$\mathcal{Q}_j \in V(G_k(S,\gamma(t_j)))$ and by the choice of $\varepsilon_{t_j}$,
		\[
		\mathcal{Q}_j \in V(G_k(S,\gamma(s_{j-1}))) \cap V(G_k(S,\gamma(s_j))),
		\]
		for each $j\in[N]\setminus\{1\}$.
		
		To construct the path, put $\mathcal{Q}_1 = \mathcal{P}$ and $\mathcal{Q}_{N+1} = \mathcal{Q}$. In this way, for every $j \in [N]$, both $\mathcal{Q}_j$ and $\mathcal{Q}_{j+1}$ are vertices of $G_k(S,\gamma(s_j))$. It remains to construct paths joining each pair $(\mathcal{Q}_j,\mathcal{Q}_{j+1})$, with $j\in [N]$, and these are guaranteed by Theorem~\ref{thm:radialKfixedPoint}.
	\end{proof}
	
	It is worth pointing out some observations arising from the proof of Theorem \ref{thm:radialConnectedness}. First, notice that the segment $[p', q']$ could be any closed arc of generic points. Second, the proof only uses $d=3$ for building path sections inside each subgraph with fixed radial point. In fact, for any dimension, if we could construct a closed arc from $p'$ to $q'$ of generic points such that each $G_k(S, \gamma(s_j))$ is connected, then we would have that $G_k^{\circ}(S)$ is connected. From this, we can see that disconnectedness for these graphs rests on the graphs with fixed radial points only.
    \medskip	

   As a direct consequence of the results of this section, $3$-crossing-free partition graphs are connected in any dimension. In fact, we know by Theorem \ref{thm:radialHighDim} that every partition of $G_3(S)$ is a radial partition, and then by Theorem \ref{thm:radialConnectedness} we also know that $G_3(S) = G_3^{\circ}(S)$ is connected. Therefore, by Theorem \ref{thm:radialGeneral}, we obtain the following corollary.
	
	\begin{corollary}\label{cor:3parts-Rd}
		For every finite $S \subset \R^d$, the graph $G_3(S)$ is connected.
	\end{corollary}

\section{Conclusions}\label{Sec_6}

    In this paper we introduced the $k$-crossing-free partition graph $G_k(S)$ of a finite set $S\subset\mathbb{R}^d$. Its vertices are the partitions of $S$ into $k$ parts with pairwise disjoint convex hulls, and two partitions are adjacent when one is obtained from the other by moving a single point. Although we determined the clique number of $G_k(S)$ for point sets with no three collinear points, our main interest was connectivity: whether any crossing-free partition can be transformed into any other by moving one point at a time, without ever creating a crossing.

    In low dimensions the answer is always positive. For collinear points, $G_k(S)$ is isomorphic to the token graph $F_{k-1}(P_{n-1})$ of a path. Hence it is a connected bipartite graph, and its order, size and diameter are known exactly. In the plane, $G_k(S)$ is connected for every finite set $S$ and every $k$. The proof is constructive: it gives a path to a hook partition and the bound $2(k-1)(n-k)$ on the diameter. This bound improves to $6(n-k)$ when no three points are collinear and to $4(n-k)$ for points in convex position.

    We related graphs in different dimensions through linear projections. Every graph $G_k(\pi(S))$ obtained from a linear map $\pi$ that is injective on $S$ embeds into $G_k(S)$, and all hook partitions of $S$ lie in a single connected component. As a consequence, for a fixed number of parts $k$, the connectivity of $G_k(S)$ for all finite sets in all dimensions is decided in dimension $N=\binom{k}{2}$.
    
    Radial partitions, whose separating hyperplanes can be taken through a common point, are surprisingly related to the general setting and give a second tool for establishing connectivity. For $d\ge N = \binom{k}{2}$, any crossing-free partition is radial. This allows us to determine the connectivity of $G_k(S)$ in any dimension, by deciding connectivity on radial partition graphs in dimension $N$. For $d=3$ the graphs $G_k(S,p)$, with $p$ generic, and $G_k^\circ(S)$ are connected for every $k$.
    The picture changes from dimension three on. We showed that for $k=2,3$ connectivity of $G_k(S)$ is guaranteed and we conjecture that, for $k = 4, 5$, $G_k(S)$ is always connected. For every $k\ge 6$ and every $d\ge 3$, we constructed sets in general position with a $k$-crossing-free partition in which no point can be moved. Such a partition is an isolated vertex, so $G_k(S)$ is disconnected. Thus, for $d\ge3$, connectivity holds for $k\le 3$ and fails for $k\ge 6$.
    
    Regarding the size of point sets having an immovable partition, the constructions we provided need exactly $n=2k\cdot2^{d-3}=k\cdot2^{d-2}$ points. This is tight for $d=3$, since each part needs at least two points. We wonder if it is possible to construct immovable partitions with fewer points for $d>3$.

    The connectivity map for the radial setting is not that clear. As a consequence of the immovable constructions, we know that for any $k\ge6$ and $d=\binom{k}{2}$, there is a set $S$ such that $G^{\circ}_k(S)$ has an immovable partition and therefore is disconnected. Despite this, we do not even know if this is the case for $k'>k$ in dimension $N$.

    Next, we list some open questions on connectivity for crossing-free partition graphs.

 \begin{itemize}
 
    \item In what cases is $G_k(S)$ always connected for $d\ge3$ and $|S|<2^{d-2}\cdot 3 -1$?
    \item What is the minimum $k$ that guarantees the existence of an immovable partition for $d\ge3$?
    \item  Do disconnected graphs $G_k(S)$ without immovable partitions exist?
\end{itemize}

    We also list some open questions on connectivity in the radial setting.

\begin{itemize}
    \item For what values of $d<15$ is $G^{\circ}_k(S)$ always connected?
    \item What is the minimum value of $k$ that guarantees the connectivity of $G^{\circ}_k(S)$?
    \item Is the connectivity property of all $G^{\circ}_k(S)$ monotone with respect to $k$?
\end{itemize}

    \section*{Acknowledgments}
 
This paper was partially supported by the Swiss National Science Foundation (SPIRIT) project "Tverberg’s Theorem and its relatives – new structural and computational approaches" and partially supported by UNAM-DGAPA-PAPIIT IN109826 and 37-IN112124 grants. The second author received financial support from the UNAM-DGAPA Postdoctoral Fellowship Program.

\bigskip
\textbf{Declaration of AI usage:}
\begin{table}[h!]
    \centering
    \begin{tabular}{lc}
    \hline
        Activity & AI used \\
    \hline
        Asking the research questions & No \\
        Coming up with the approach & No \\
        Proof development & Yes (Lemma~\ref{lem:long-segments} only) \\
        Writing and exposition & Yes \\
        Checking for mistakes & Yes \\
        Images & No \\
    \hline
    \end{tabular}
    \caption{Activities involving AI assistance.}
    \label{tab:AI}
\end{table}

This project began in 2024 and ended in November 2026.
ChatGPT was used to assist in the development of the proof 
of Lemma~\ref{lem:long-segments}, to simplify the exposition 
of our construction, and to check the manuscript for 
potential errors. All other proofs were developed independently 
of AI. The authors have reviewed the AI-assisted content 
and assume full responsibility for all the results 
presented in this work.

	\bibliographystyle{alpha} \bibliography{References_partition}
	

\appendix
\section{Planar Point Sets in Convex Position}
	
	In the plane, we denote by $\Gamma(n)$ any point set in convex position. In this case, the combinatorial structure of $\Gamma(n)$ depends on the cyclic order of the points. As a consequence, we can obtain some further properties for $G_k(\Gamma(n))$. Moreover, we obtain better results than those of Corollaries \ref{cor:plane_genpos_diam} and \ref{cor:plane_diam}, regarding the diameter of $G_k(\Gamma(n))$.
    
    We label the elements of $\Gamma(n)$ by $1,\dots,n$, in clockwise order. For a set
	$X\subseteq\Gamma(n)$ with at least one point, the \emph{gaps} of $X$ are the
	sets of all points lying strictly between two cyclically consecutive points
	$x,x'$ of $X$; we call $x$ and $x'$ the \emph{endpoints} of the gap. Thus, note that if
	$|X|=1$, the only gap of $X$ is $\Gamma(n)\setminus X$, and, in general, a set of cyclically consecutive points that avoids $X$ lies in a single gap of $X$. The
	gaps describe crossings: two disjoint sets $X,Y\subseteq\Gamma(n)$ have
	disjoint convex hulls if and only if $Y$ lies in a single gap of $X$. Indeed,
	if $Y$ meets two gaps of $X$, then some $x,x'\in X$ and $y,y'\in Y$ alternate
	around $\Gamma(n)$, and the segments $[x,x']$ and $[y,y']$ cross; conversely,
	if $Y$ lies in the gap with endpoints $x,x'$, then the line $\ell(x,x')$ has
	$Y$ on one open side and $X$ on the other closed side (the case $|X|=1$ is
	clear).
	
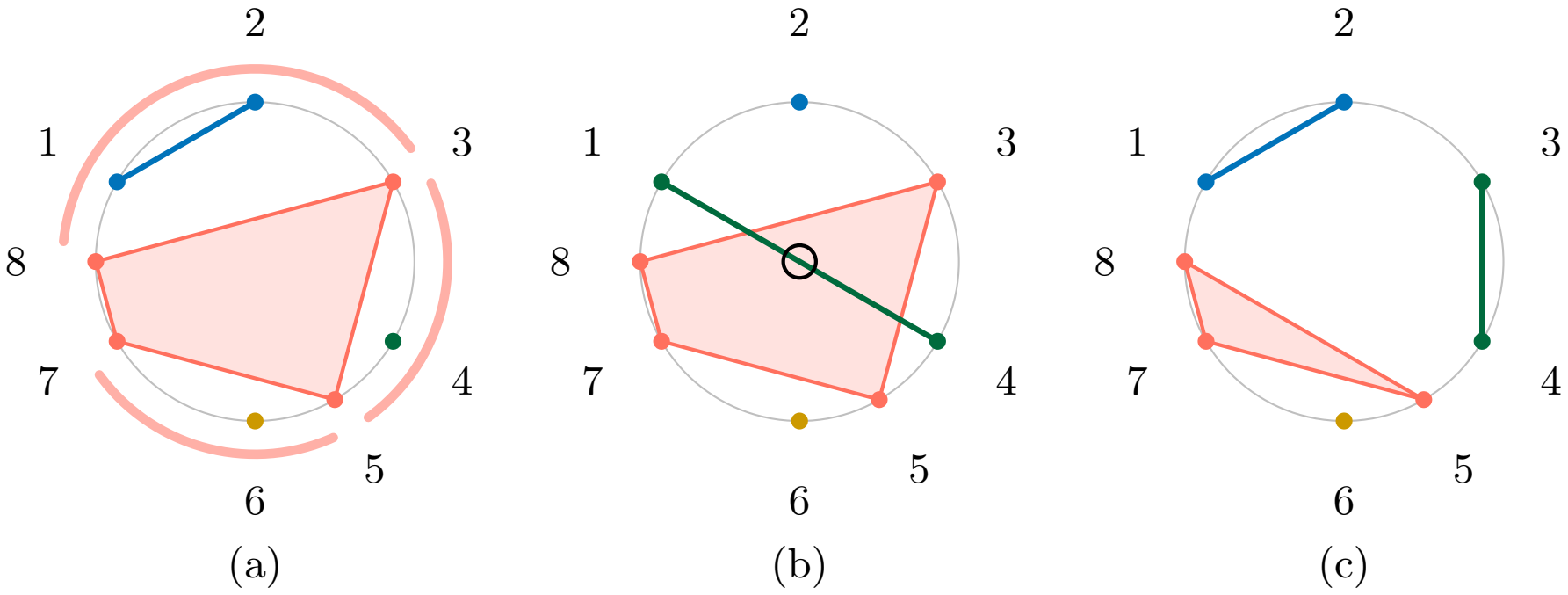
\begin{figure}[h!]
		\centering
		\begin{tikzpicture}[figstyle]
			\begin{scope}
				\draw[black!25] (0,0) circle (1.2);
				\draw[partB!55, line width=2pt] (24:1.45) arc[start angle=24, end angle=-54, radius=1.45];
				\draw[partB!55, line width=2pt] (-66:1.45) arc[start angle=-66, end angle=-144, radius=1.45];
				\draw[partB!55, line width=2pt] (174:1.45) arc[start angle=174, end angle=36, radius=1.45];
				\filldraw[fill=partB!20, draw=partB, fighull] (30:1.2) -- (-60:1.2) -- (210:1.2) -- (180:1.2) -- cycle;
				\draw[partA, figseg] (150:1.2) -- (90:1.2);
				\node[figdot, fill=partA] at (150:1.2) {}; \node[figdot, fill=partA] at (90:1.2) {};
				\foreach \a in {30,-60,210,180} \node[figdot, fill=partB] at (\a:1.2) {};
				\node[figdot, fill=partC] at (-30:1.2) {};
				\node[figdot, fill=partD] at (-90:1.2) {};
				\foreach \i/\a in {1/150,2/90,3/30,4/-30,5/-60,6/-90,7/210,8/180} \node at (\a:1.8) {$\i$};
				\node at (0,-2.3) {(a)};
			\end{scope}
			\begin{scope}[xshift=4.1cm]
				\draw[black!25] (0,0) circle (1.2);
				\filldraw[fill=partB!20, draw=partB, fighull] (30:1.2) -- (-60:1.2) -- (210:1.2) -- (180:1.2) -- cycle;
				\draw[partC, figseg] (150:1.2) -- (-30:1.2);
				\node[figdot, fill=partC] at (150:1.2) {}; \node[figdot, fill=partC] at (-30:1.2) {};
				\node[figdot, fill=partA] at (90:1.2) {};
				\foreach \a in {30,-60,210,180} \node[figdot, fill=partB] at (\a:1.2) {};
				\node[figdot, fill=partD] at (-90:1.2) {};
				\draw[thick] (0,0) circle (3.5pt);
				\foreach \i/\a in {1/150,2/90,3/30,4/-30,5/-60,6/-90,7/210,8/180} \node at (\a:1.8) {$\i$};
				\node at (0,-2.3) {(b)};
			\end{scope}
			\begin{scope}[xshift=8.2cm]
				\draw[black!25] (0,0) circle (1.2);
				\filldraw[fill=partB!20, draw=partB, fighull] (-60:1.2) -- (210:1.2) -- (180:1.2) -- cycle;
				\draw[partA, figseg] (150:1.2) -- (90:1.2);
				\draw[partC, figseg] (30:1.2) -- (-30:1.2);
				\node[figdot, fill=partA] at (150:1.2) {}; \node[figdot, fill=partA] at (90:1.2) {};
				\node[figdot, fill=partC] at (30:1.2) {}; \node[figdot, fill=partC] at (-30:1.2) {};
				\foreach \a in {-60,210,180} \node[figdot, fill=partB] at (\a:1.2) {};
				\node[figdot, fill=partD] at (-90:1.2) {};
				\foreach \i/\a in {1/150,2/90,3/30,4/-30,5/-60,6/-90,7/210,8/180} \node at (\a:1.8) {$\i$};
				\node at (0,-2.3) {(c)};
			\end{scope}
		\end{tikzpicture}
		\caption{The partition $\{\{1,2\},\{3,5,7,8\},\{4\},\{6\}\}$ of $\Gamma(8)$:
			(a) the gaps of $\{3,5,7,8\}$; (b) moving $1$ to $\{4\}$ creates a crossing;
			(c) moving $3$ to $\{4\}$ is allowed.}
		\label{fig:gaps}
	\end{figure}

	Let $\mathcal P=\{P_1,\dots,P_k\}$ be a $k$-crossing-free partition of $\Gamma(n)$. By the above discussion, each part lies in a single gap of every other part. We say that a part
	$P_i$, with $|P_i|\geq 2$, \emph{separates} two other parts $P_j$ and $P_r$ if they lie in different gaps
	of $P_i$; we also say that $P_j$ and $P_r$ are
	\emph{unseparated} if no part separates them. Now, for any part $P_i$, let $s(P_i)$ be the number of parts $P_j\neq P_i$ such that $P_i$ and $P_j$ are unseparated. For example, in Figure~\ref{fig:gaps}(a), the part $\{3,5,7,8\}$ separates $\{1,2\}$ from $\{4\}$ and $\{6\}$, so $s(\{1,2\})=1$ and $s(\{3,5,7,8\})=3$.
	
	The next proposition establishes exactly which moves are allowed.
	
	\begin{proposition}\label{prop:convex_moves}
		Let $\mathcal P=\{P_1,\dots,P_k\}$ be a
		$k$-crossing-free partition of $\Gamma(n)$, and let
		$P_i,P_j\in\mathcal P$ be distinct parts with
		$|P_i|\geq 2$. A point $p\in P_i$ can be moved to
		$P_j$ if and only if $P_i$ and $P_j$ are unseparated
		and $p$ is an endpoint of the gap of $P_i$ containing $P_j$. Consequently,
		\[
		\deg(\mathcal P)=
		2\sum_{\substack{P_i\in\mathcal P\\ |P_i|\geq 2}}
		s(P_i).
		\]
		
	\end{proposition}
	
	\begin{proof}
		Let $p\in P_i$, and consider the partition obtained
		by replacing $P_i$ and $P_j$ with
		$P_i\setminus\{p\}$ and $P_j\cup\{p\}$,
		respectively. Since removing $p$ can only shrink the convex hull
		of $P_i$, the resulting partition is crossing-free
		precisely when $p$ and $P_j$ lie in the same gap of every part in
		$\mathcal P\setminus\{P_i,P_j\}$, as well as in the
		same gap of $P_i\setminus\{p\}$. Considering this condition, removing $p$ merges the two gaps of $P_i$ adjacent to $p$ into a single gap containing $p$. Thus, $p$ and
		$P_j$ lie in the same gap of
		$P_i\setminus\{p\}$ if and only if $p$ is an endpoint of the gap of $P_i$ containing $P_j$. Now assume that this condition holds, and denote by $g$ the gap of $P_i$ containing $P_j$.
		Let $P_r\in\mathcal P\setminus\{P_i,P_j\}$, and let $g'$ be the gap of $P_i$ containing $P_r$. Since $P_r\subseteq g'$, the cyclic interval
		$\Gamma(n)\setminus g'$ avoids $P_r$ and is therefore contained in a single gap of $P_r$.
		In particular, this gap contains $P_i$ and $p$. If $g'\neq g$, then $P_j$ also lies in this gap,
		so $P_r$ does not separate $P_i$ and $P_j$, and the move introduces no crossing with $P_r$. If $g'=g$, then $p$ and $P_i$ lie in the same gap of $P_r$. Consequently, $p$ and $P_j$
		lie in the same gap of $P_r$ if and only if $P_r$ does not separate $P_i$ and $P_j$. Therefore, the move is valid if and only if $p$ is an endpoint of the gap of $P_i$ containing $P_j$ and no other part separates
		$P_i$ and $P_j$.
		
		Finally, for each part $P_i$ with at least two points, every part $P_j$ unseparated from $P_i$
		determines exactly two possible moves: one for each endpoint of the gap of $P_i$ containing
		$P_j$. These moves yield distinct neighboring
		partitions, while points belonging to singleton
		parts cannot be moved. Hence
		\[
		\deg(\mathcal P)=
		2\sum_{\substack{P_i\in\mathcal P\\ |P_i|\geq 2}}
		s(P_i)
		\]		
        as claimed.
	\end{proof}


    \medskip
	
	The following lemma describes a way to find unseparated parts.

\begin{lemma}\label{lemma:closest}
Let $\mathcal P=\{P_1,\ldots,P_k\}$ be a
$k$-crossing-free partition of $\Gamma(n)$,
and let $P_j\in\mathcal P$.
Suppose that there exists a part distinct from
$P_j$ with at least two points.
Among all such parts, choose $P_i$ so that
the gap of $P_i$ containing $P_j$ has minimum
cardinality. Then $P_i$ and $P_j$ are unseparated.
\end{lemma}

\begin{proof}
Let $g_i$ be the gap of $P_i$ containing $P_j$.
Suppose, for a contradiction, that there exists
a part $P_r\in\mathcal P\setminus\{P_i,P_j\}$
that separates $P_i$ and $P_j$. Let $g_r$ be the gap of $P_r$ containing $P_j$,
and let $x$ and $y$ be its endpoints. Since $P_i$ and $P_j$ lie in different gaps
of $P_r$, the set $g_r\cup\{x,y\}$ consists of cyclically consecutive points
and is disjoint from $P_i$, and therefore, it is contained in a single gap of $P_i$, which must be $g_i$, since $P_j\subseteq g_r$. It follows that $g_r\subsetneq g_i$. Since $r\neq j$ and $|P_r|\geq 2$,
this contradicts the minimality of $|g_i|$. Hence, $P_i$ and $P_j$ are unseparated.
\end{proof}

Using the results above, we can derive some extra properties of the graph $G_k(\Gamma(n))$.

\begin{theorem}\label{thm:degrees}
The minimum and maximum degrees of $G_k(\Gamma(n))$
are
\[
\delta(G_k(\Gamma(n)))=2(k-1)
\qquad\text{and}\qquad
\Delta(G_k(\Gamma(n)))=
2(k-1)\cdot \min\{k,n-k\}.
\]
Moreover, every vertex of $G_k(\Gamma(n))$ has even degree, and $G_k(\Gamma(n))$ is Eulerian.
\end{theorem}

\begin{proof}
Let $\mathcal P=\{P_1,\ldots,P_k\}$ be a vertex
of $G_k(\Gamma(n))$, and let $t$ be the number
of parts of $\mathcal P$ with at least two points.
Since each element of $\mathcal{P}$ has at least one point and $
\sum_{i=1}^k (|P_i|-1)=n-k$, we have $1\leq t\leq\min\{k,n-k\}$.
Moreover, since $s(P_i)\leq k-1$ for every
$i\in[k]$, by Proposition~\ref{prop:convex_moves} we have
\begin{equation}\label{eq_degre_conv}
\deg(\mathcal P)
\leq 2(k-1)t
\leq 2(k-1)\min\{k,n-k\}. 
\end{equation}

We now show the minimum degree formula. If $t=1$, the unique part with at least two
points is unseparated from every other part,
since singleton parts do not separate any
two parts. Hence, $\deg(\mathcal P)=2(k-1)$. If $t\geq 2$, by Lemma~\ref{lemma:closest},
for every $j\in[k]$ there exists an index
$i_j\neq j$ such that $P_{i_j}$ and $P_j$ are unseparated and $|P_{i_j}|\geq 2$.
Then,  by Proposition~\ref{prop:convex_moves}, we have 
\[
\deg(\mathcal P)\geq 2k>2(k-1),
\]
which implies the formula for the minimum degree.

Now we establish the result for the maximum degree formula. To do this, it remains to show that the upper bound of (\ref{eq_degre_conv}) is attained. Consider partitions into intervals, that is,
sets of cyclically consecutive points.
Since each interval has only one nonempty gap,
no part separates any two other parts. Consequently, $
\deg(\mathcal P)=2(k-1)t$. If $n\geq 2k$, take a partition into $k$
intervals, each with at least two points.
Otherwise, take a partition into $n-k$
intervals of two points and $2k-n$ singleton
parts. In both cases,
$t=\min\{k,n-k\}$, which proves the formula
for the maximum degree. 

Finally, by Proposition~\ref{prop:convex_moves},
every vertex of $G_k(\Gamma(n))$ has degree
\[
		\deg(\mathcal P)=
		2\sum_{\substack{P_i\in\mathcal P\\ |P_i|\geq 2}}
		s(P_i),
		\]
which is even. Thus, since by Theorem~\ref{thm:plane_conn} the graph $G_k(\Gamma(n))$ is connected, we conclude that $G_k(\Gamma(n))$ is Eulerian.
\end{proof}

Note that the proof of Theorem \ref{thm:degrees}
also characterizes the vertices of minimum degree:
a vertex $\mathcal P$ of $G_k(\Gamma(n))$ has
degree $2(k-1)$ if and only if exactly one of
its parts has at least two points.
Since any choice of $k-1$ points as singleton
parts determines a unique $k$-crossing-free
partition of $\Gamma(n)$ of this form, the
number of vertices of minimum degree in
$G_k(\Gamma(n))$ is exactly $\binom{n}{k-1}$. For every $T\subset \Gamma(n)$ with $k-1$ elements, we associate the partition
\[
\mathcal R_T=
\{\Gamma(n)\setminus T\}
\cup\{\{y\}:y\in T\}.
\]
Note that each such partition is a vertex of minimum degree in $G_k(\Gamma(n))$.

\medskip
    
We now focus on the diameter of $G_k(\Gamma(n))$. To do this, we establish the following two lemmas, which provide upper bounds
on the distance from an arbitrary vertex to a
vertex of minimum degree, and on the distance
between two vertices of minimum degree,
respectively.

\begin{lemma}\label{lem:distance_min_degree}
Let $\mathcal P=\{P_1,\ldots,P_k\}$ be a
$k$-crossing-free partition of $\Gamma(n)$. For every $P_i\in\mathcal P$, there exists a
partition $\mathcal R_T$, for some $T\subset \Gamma(n)$ with $|T|=k-1$ and
$P_i\subseteq\Gamma(n)\setminus T$, such that
\[
\operatorname{dist}(\mathcal P,\mathcal R_T)
\leq n-k+1-|P_i|.
\]
\end{lemma}

\begin{proof}
If every part distinct from $P_i$ is a singleton,
then $\mathcal P$ is already a partition of
the desired form. Otherwise, by Lemma~\ref{lemma:closest},
there exists a part $P_j$, with $j\neq i$ and
$|P_j|\geq 2$, such that $P_i$ and $P_j$ are
unseparated. By
Proposition~\ref{prop:convex_moves},
an endpoint of the gap of $P_j$ containing
$P_i$ can be moved to $P_i$. By repeating this argument with the resulting
partitions, we increase the cardinality of
the part containing $P_i$ by one at each step,
until all the remaining parts are singletons.
The resulting partition is of the form
$\mathcal R_T$, for some $T\subset \Gamma(n)$ with $|T|=k-1$ and $P_i\subseteq\Gamma(n)\setminus T$. Since its unique nonsingleton part has
$n-k+1$ points, the number of moves performed
is exactly $n-k+1-|P_i|$. Therefore, 
\[
\operatorname{dist}(\mathcal P,\mathcal R_T)
\leq n-k+1-|P_i|,
\]
as claimed.
\end{proof}


\begin{lemma}\label{lem:distance_between_min_degree}
Let $T,T'\subset\Gamma(n)$ be two subsets of $k-1$ points, and let $\mathcal R_T$ and $\mathcal R_{T'}$ be two vertices of minimum degree in
$G_k(\Gamma(n))$.
If 
\begin{equation}\label{eq_condition}
    (\Gamma(n)\setminus T)
\cap(\Gamma(n)\setminus T')\neq\emptyset,
\end{equation}
then
\[
\operatorname{dist}(\mathcal R_T,\mathcal R_{T'})
\leq 2(n-k).
\]
\end{lemma}

\begin{proof}
Let $x\in\Gamma(n)\setminus T$ and $y\in T$.
Suppose that $x$ is an endpoint of the gap of
$\Gamma(n)\setminus T$ containing $y$. Since $\Gamma(n)\setminus T$ is the only
nonsingleton part of $\mathcal R_T$,
by Proposition~\ref{prop:convex_moves}, we can move $x$ to $\{y\}$.
We may then move $y$ to the part
$(\Gamma(n)\setminus T)\setminus\{x\}$,
obtaining, in two moves, the crossing-free partition  $\mathcal R_{(T\setminus\{y\})\cup\{x\}}$, since
all the remaining parts are singletons.

Now, suppose that (\ref{eq_condition}) holds. By cyclically relabeling the points of
$\Gamma(n)$, we may assume that 
\[
n\in(\Gamma(n)\setminus T)
\cap(\Gamma(n)\setminus T').
\]
Let $m=n-k+1$, and write $
\Gamma(n)\setminus T=\{u_1,\ldots,u_m\}$, $\Gamma(n)\setminus T'=\{v_1,\ldots,v_m\}$, where
$u_1<\cdots<u_m=n$, $v_1<\cdots<v_m=n$. We replace $u_i$ by $v_i$ whenever $u_i\neq v_i$.
First, we move the replacements for which
$u_i<v_i$, in decreasing order of the indices.
Then, we move those for which $u_i>v_i$,
in increasing order.

In the first stage, when replacing $u_i$ by
$v_i$, every point of the current nonsingleton
part with index smaller than $i$ is smaller
than $u_i$, while every point with index greater
than $i$ is greater than $v_i$.
Indeed, for every $j>i$, the point occupying
the $j$-th position is either $v_j$ or $u_j$,
with $u_j\geq v_j>v_i$. Hence no point of the current nonsingleton
part lies strictly between $u_i$ and $v_i$,
and the replacement can be performed in two
moves as described above. The argument for the second stage is analogous.
Therefore,
\[
\operatorname{dist}(\mathcal R_T,\mathcal R_{T'})
\leq
2|\{i\in[m]:u_i\neq v_i\}|.
\]
Since $u_m=v_m=n$, at most $m-1$ replacements
are needed. Consequently,
\[
\operatorname{dist}(\mathcal R_T,\mathcal R_{T'})
\leq 2(m-1)=2(n-k),
\]
as claimed.
\end{proof}

We now obtain upper and lower bounds for the diameter.

\begin{theorem}\label{thm:diameter_convex_position}
The diameter of $G_k(\Gamma(n))$ satisfies
\[
\operatorname{diam}(G_k(\Gamma(n)))
\leq
4(n-k)+1-\left\lceil\frac{n}{k}\right\rceil.
\]
Moreover,
\[
\operatorname{diam}(G_k(\Gamma(n)))
\geq
\begin{cases}
\min\{n-2,2(n-k)\}, & \text{if } 2k\geq n,\\[2mm]
k\left\lfloor\dfrac{n}{2k}\right\rfloor,
& \text{if } 2k<n.
\end{cases}
\]
\end{theorem}

\begin{proof}
First we show the upper bound. Let $\mathcal P=\{P_1,\ldots,P_k\}$ and
$\mathcal Q=\{Q_1,\ldots,Q_k\}$ be two vertices
of $G_k(\Gamma(n))$.
Choose a part $P_i$ of maximum cardinality
in $\mathcal P$, and let $x\in P_i$.
Let $Q_j$ be the part of $\mathcal Q$
containing $x$. By Lemma~\ref{lem:distance_min_degree},
there exist partitions $\mathcal R_T$ and
$\mathcal R_{T'}$ such that
\[
P_i\subseteq\Gamma(n)\setminus T,
\qquad
Q_j\subseteq\Gamma(n)\setminus T',
\]
and
\[
\operatorname{dist}(\mathcal P,\mathcal R_T)
\leq n-k+1-|P_i|,
\]
\[
\operatorname{dist}(\mathcal Q,\mathcal R_{T'})
\leq n-k+1-|Q_j|.
\]
Since $
x\in(\Gamma(n)\setminus T)
\cap(\Gamma(n)\setminus T')$,  by Lemma~\ref{lem:distance_between_min_degree},
we have $\operatorname{dist}(\mathcal R_T,\mathcal R_{T'})
\leq 2(n-k)$. Therefore, by the triangle inequality,
\begin{align*}
\operatorname{dist}(\mathcal P,\mathcal Q)
&\leq
\operatorname{dist}(\mathcal P,\mathcal R_T)
+\operatorname{dist}(\mathcal R_T,\mathcal R_{T'})
+\operatorname{dist}(\mathcal R_{T'},\mathcal Q)\\
&\leq
(n-k+1-|P_i|)+2(n-k)+(n-k+1-|Q_j|)\\
&=4(n-k)+2-|P_i|-|Q_j|.
\end{align*}

Since $|P_i|\geq\lceil n/k\rceil$ and
$|Q_j|\geq 1$, we conclude that
\[
\operatorname{dist}(\mathcal P,\mathcal Q)
\leq
4(n-k)+1-\left\lceil\frac{n}{k}\right\rceil.
\]

\medskip

Now we show the lower bound. To do this, first observe that along any path from $\mathcal P$ to
$\mathcal Q$, we can follow the evolution
of each part of $\mathcal P$.
This induces a permutation $\sigma\in S_k$
such that every point of $P_i$ that is never
moved belongs to $Q_{\sigma(i)}$. Thus, every such path has length
at least
\[
n-\sum_{i=1}^k|P_i\cap Q_{\sigma(i)}|,
\]
and hence
\begin{equation}\label{eq:partition_distance_lower_bound}
\operatorname{dist}(\mathcal P,\mathcal Q)
\geq
n-\max_{\sigma\in S_k}
\sum_{i=1}^k|P_i\cap Q_{\sigma(i)}|.
\end{equation}

Now suppose that $2k\geq n$, and let
$t=n-k$.
Consider two partitions
$\mathcal P=\{P_1,\ldots,P_k\}$ and
$\mathcal Q=\{Q_1,\ldots,Q_k\}$ with only one nonsingleton part. Their unique nonsingleton parts are, respectively,
\[
P_1=\{1,\ldots,t+1\}
\]
and
\[
Q_1=
\begin{cases}
\{t+2,\ldots,2t+2\}, & \text{if } 2t+2\leq n,\\
\{n-t,\ldots,n\}, & \text{otherwise}.
\end{cases}
\]
For every permutation $\sigma\in S_k$,
at most two points of $P_1\cup Q_1$ belong
to an intersection $P_i\cap Q_{\sigma(i)}$.
Indeed, if $\sigma(1)=1$, such points belong
to $P_1\cap Q_1$, which has cardinality at
most two, since $2t\leq n$. Otherwise, $P_1$ is matched with a singleton
part of $\mathcal Q$, and $Q_1$ is matched
with a singleton part of $\mathcal P$.
Each of these intersections contains at most
one point, while all the remaining intersections
are disjoint from $P_1\cup Q_1$. Therefore,
\[
\sum_{i=1}^k|P_i\cap Q_{\sigma(i)}|
\leq 2+n-|P_1\cup Q_1|.
\]
By \eqref{eq:partition_distance_lower_bound},
we obtain
\[
\operatorname{dist}(\mathcal P,\mathcal Q)
\geq |P_1\cup Q_1|-2
=\min\{n-2,2(n-k)\}.
\]

Suppose now that $2k<n$, and let $q=\left\lfloor\frac{n}{k}\right\rfloor$, $r=\left\lfloor\frac{q}{2}\right\rfloor
=\left\lfloor\frac{n}{2k}\right\rfloor$. Assume that $\mathcal P=\{P_1,\ldots,P_k\}$ is a
partition of $\Gamma(n)$ into $k$ intervals,
indexed in clockwise order, each having
$q$ or $q+1$ points. Let $\rho$ be the cyclic shift of $\Gamma(n)$
by $r$ positions, and let
$\mathcal Q=\{Q_1,\ldots,Q_k\}$,
where $Q_i=\rho(P_i)$ for every $i\in[k]$. Since $2r\leq q$, each part $P_i$ intersects
exactly two parts of $\mathcal Q$, namely
$Q_i$ and $Q_{i-1}$, with indices taken
modulo $k$. Moreover, we have
\[
|P_i\cap Q_i|=|P_i|-r,
\qquad
|P_i\cap Q_{i-1}|=r.
\]
Since $r\leq |P_i|-r$, for every permutation
$\sigma\in S_k$ we have
\[
|P_i\cap Q_{\sigma(i)}|\leq |P_i|-r.
\]
Therefore,
\[
\sum_{i=1}^k|P_i\cap Q_{\sigma(i)}|
\leq
\sum_{i=1}^k(|P_i|-r)=n-kr.
\]

Finally, by \eqref{eq:partition_distance_lower_bound}, we conclude that
\[
\operatorname{dist}(\mathcal P,\mathcal Q)
\geq kr
=k\left\lfloor\frac{n}{2k}\right\rfloor,
\]
which completes the proof.
\end{proof}

Observe that Theorem \ref{thm:diameter_convex_position} provides a better upper bound for the diameter of $G_k(\Gamma(n))$ than that of Corollary \ref{cor:plane_diam}. Also note that such theorem provides a uniform lower bound on the diameter
in terms of $n-k$.
Indeed, if $2k<n$ and
$r=\lfloor n/(2k)\rfloor$, then $r\geq 1$ and $n-k<k(2r+1)\leq 3kr$. Consequently,
\[
k\left\lfloor\frac{n}{2k}\right\rfloor
>\frac{n-k}{3}.
\]
Combining this inequality with the bounds in Theorem \ref{thm:diameter_convex_position}, we have
\[
\frac{n-k}{3}
\leq \operatorname{diam}(G_k(\Gamma(n)))
\leq 4(n-k),
\]
and in particular
\[
\operatorname{diam}(G_k(\Gamma(n)))
=\Theta(n-k).
\]

\end{document}